\documentclass[11pt, twoside]{amsart}

\title[Restriction functors and abelian envelopes for cobordism categories]{Restriction functors and abelian envelopes\\ for cobordism categories}

\author{Johannes Flake}
\address{Mathematical Institute, University of Bonn,
Endenicher Allee 60, 53115 Bonn, Germany}
\email{flake@math.uni-bonn.de}

\author{Robert Laugwitz}
\address{School of Mathematical Sciences,
University of Nottingham, University Park, Nottingham, NG7 2RD, UK}
\email{robert.laugwitz@nottingham.ac.uk}

\author{Sebastian Posur}
\address{University of Münster,
Fachbereich Mathematik und Informatik,
Einsteinstraße 62,
48149 Münster,
Germany}
\email{sebastian.posur@uni-muenster.de}

\usepackage[english]{babel}
\usepackage{import}
\usepackage{amsmath,amsfonts,amsthm,amssymb}

\usepackage[alphabetic,abbrev,nobysame]{amsrefs} 
\renewcommand\MR[1]{}

\usepackage{url}
\usepackage{fancyhdr}
\usepackage{graphicx}
\usepackage{microtype}
\usepackage{wrapfig, caption}
\usepackage[
colorlinks=true,
linkcolor=black, %
anchorcolor=black,%
citecolor=black, %
urlcolor=black, %
]{hyperref}
\usepackage{zref-clever} \newcommand\Cref[1]{\zcref[S]{#1}}
\usepackage{xcolor}
\usepackage{geometry}
\usepackage{tikz}
\usetikzlibrary{cd,calc}
\usepackage[all,cmtip]{xy}
\usepackage{dutchcal} %
\usetikzlibrary{arrows}

\makeatletter
\newcommand{\superimpose}[2]{%
  {\ooalign{$#1\@firstoftwo#2$\cr\hfil$#1\@secondoftwo#2$\hfil\cr}}}
\makeatother

\newcommand\sfO{\mathsf{O}}
\newcommand\Sp{\mathsf{Sp}}

\newcommand\proj{\operatorname{proj}}

\newcommand{\coev}{\operatorname{coev}}

\newcommand{\ev}{\operatorname{ev}}

\newcommand{\End}{\operatorname{End}}
\newcommand\tspan{\operatorname{span}}

\newcommand{\gr}{\operatorname{gr}}

\newcommand{\Hom}{\operatorname{Hom}}

\newcommand{\wordlength}{\operatorname{wlength}}

\newcommand{\one}{\mathbf{1}}

\newcommand{\OSp}{\mathsf{OSp}}

\newcommand{\Res}{\operatorname{Res}}

\newcommand{\Rep}{\operatorname{Rep}}

\newcommand{\uRep}{\underline{\operatorname{Rep}}\,}

\newcommand{\Spec}{\operatorname{Spec}}

\newcommand\Ten{\operatorname{Ten}}

\newcommand{\tr}{\operatorname{tr}}

\newcommand{\rad}{\operatorname{rad}}

\newcommand{\Kar}{\operatorname{Kar}}

\newcommand{\mC}{\mathbb{C}}

\newcommand{\cA}{\mathcal{A}}
\newcommand{\cC}{\mathcal{C}}
\newcommand{\cD}{\mathcal{D}}
\newcommand{\cB}{\mathcal{B}}
\newcommand{\cE}{\mathcal{E}}
\newcommand{\cF}{\mathcal{F}}
\newcommand{\cI}{\mathcal{I}}

\newcommand{\cT}{\mathcal{T}}

\newcommand{\cU}{\mathcal{U}}

\newcommand{\cN}{\mathcal{N}}

\newcommand{\cR}{\mathcal{R}}

\newcommand{\cH}{\mathcal{H}}
\newcommand{\cO}{\mathcal{O}}
\newcommand{\cS}{\mathcal{S}}

\newcommand\hidden[1]{}

\newcommand\RepSt{\uRep \mathsf{S}_t}
\newcommand\RepOt{\uRep \mathsf{O}_t}

\newcommand\ZZ{\mathbb{Z}} %
\newcommand\kk{\Bbbk} %

\newcommand\id{{\operatorname{id}}}
\newcommand\Id{\operatorname{Id}}
\newcommand\s\sigma
\newcommand\p\pi

\renewcommand\o\otimes

\newcommand\h{V_n}

\newcommand\im{\operatorname{im}}

\newcommand\imfaithful{\mathrm{im}_2}
\newcommand\imfull{\mathrm{im}_1}

\newcommand\PSh{\operatorname{PSh}}
\newcommand\Ind{\operatorname{Ind}}
\newcommand\chark{\operatorname{char}}

\renewcommand\l\lambda

\renewcommand\o{\otimes}
\newcommand\x\times
\newcommand\tto\twoheadrightarrow

\newcommand\NN{\mathbb{N}}
\newcommand\QQ{\mathbb{Q}}

\newcommand{\upp}{\operatorname{up}}
\newcommand{\low}{\operatorname{lo}}
\newcommand\ol[1]{\overline{#1}}

\numberwithin{equation}{section}

\newcommand\newtheoremx[3]{%
\AddToHook{env/#1/begin}{
\zcsetup{countertype={#2=#1}}}
\newtheorem{#1}[#2]{#3}
}

\newtheorem{introtheorem}{Theorem}

\zcsetup{countertype={introtheorem=theorem}}

\newtheorem{theorem}{Theorem}[section]
\newtheoremx{claim}{theorem}{Claim}
\newtheoremx{proposition}{theorem}{Proposition}
\newtheoremx{corollary}{theorem}{Corollary}
\newtheoremx{lemma}{theorem}{Lemma}
\newtheoremx{conjecture}{theorem}{Conjecture}
\newtheoremx{fact}{theorem}{Fact}
\newtheorem*{theorem*}{Theorem}

\theoremstyle{definition}
\newtheoremx{definition}{theorem}{Definition}
\newtheoremx{notation}{theorem}{Notation}
\newtheoremx{setting}{theorem}{Setting}
\newtheoremx{assumption}{theorem}{Assumption}
\newtheoremx{construction}{theorem}{Construction}
\newtheorem*{question*}{Question}

\theoremstyle{remark}
\newtheoremx{example}{theorem}{Example}
\newtheoremx{remark}{theorem}{Remark}
\newtheoremx{exercise}{theorem}{Exercise}
\newtheoremx{warning}{theorem}{Warning}
\newtheoremx{question}{theorem}{Question}

\renewcommand\:{\colon}

\newcommand\Cps{\cC^{\text{ps}}}
\newcommand\Cob{\mathcal{Cob}}
\newcommand\FCob{\cF\text{-}\Cob}
\newcommand\HCob{\cH\text{-}\Cob}
\newcommand\OCob{\cO\text{-}\Cob}
\newcommand\OpCob{\cO'\text{-}\Cob}
\newcommand\HCobex{\cH\text{-}\mathcal{Cobex}}
\newcommand\Vect{\operatorname{Vect}}
\newcommand\RepHt{\uRep\mathsf{H}_t}

\newcommand\tF{\tilde\cF}
\newcommand\tS{\tilde\cS}

\newcommand\Rmon{\mathcal{RMon}}
\newcommand\Cat{\mathcal{Cat}}
\renewcommand\Ten{\mathcal{Ten}}

\newcommand\kspan{\operatorname{span}}

\newcommand\lcm{\operatorname{lcm}}
\newcommand\Cb{\mathrm{Cob}}
\newcommand\Cbex{\mathrm{Cobex}}

\newcommand\F{\mathbb{F}}
\newcommand\CC{\mathbb{C}}

\newcommand\tand{\text{and}}
\newcommand\tforall{\text{for all }}

\renewcommand\hat\widehat
\renewcommand\tilde\widetilde

\newcommand\ti[1]{\widetilde{#1}}
\newcommand\colim{\operatorname{colim}}

\tikzset{
    partition/.style={
      scale=0.4,
      yscale=-1,
      baseline={([yshift=-0.5ex]current bounding box.center)}
    }
}

\tikzset{
    bend/.cd,
    0/.style={},
    1/.style={bend right},
    -1/.style={bend left}
}
\newcommand\makePartPt[1]{({Mod(#1,10)},{(#1-Mod(#1,10))*.1})}
\newcommand\makePartLn[2]{%
\pgfmathtruncatemacro\bend{%
(int(#1/10)==int(#2/10)) ?
(#1<10 ? 1 : -1)*(#1>#2 ? 1 : -1)
: 0%
}
\draw[draw=black,line width=0.5pt,line cap=round] ({mod(#1,10)},{int(#1/10}) to[bend/\bend] ({mod(#2,10)},{int(#2/10)});
}
\newcommand\tp[1] {%
~\tikz[partition] {
\draw[white,opacity=0] (1,0)--(1,1); % fix alignment for partition with 1 pt
\def\j{0}
\foreach \i [remember=\i as \j] in {#1} {
  \ifnum \i>0
    \ifnum \j>0
      \makePartLn{\i}{\j};
    \fi
  \fi
} %foreach
\foreach \i [remember=\i as \j] in {#1} {
  \ifnum \i>0
    \draw[draw=none,fill=black] \makePartPt\i circle (4pt);
  \fi
} %foreach
}~}

\newcommand\pmorph[3]{\Big(#1\Big)^{#2}_{#3}}
\newcommand\listorempty[1]{\def\temp{#1}\ifx\temp\empty \emptyset \else (#1) \fi}

\newcommand\cross{\tp{1,12,0,2,11}}
\renewcommand\bar{\tp{1,11}}
\newcommand\tpcup{\tp{1,2}}
\newcommand\tpcap{\tp{11,12}}

\newcommand\jxbar{%
\draw (\thejxx*\w+0.5*\w,-\thejxy*\h) -- (\thejxx*\w+0.5*\w,-\thejxy*\h-\h);%
\stepcounter{jxx};%
}
\newcommand\jxplaceholder{%
\draw[draw=white] (\thejxx*\w+0.5*\w,-\thejxy*\h) -- (\thejxx*\w+0.5*\w,-\thejxy*\h-\h);%
}

\newcommand\jxdots[1][2]{%
\jxplaceholder
\node[anchor=north west,minimum height={\h}, minimum width={#1*\w},align=center,inner sep=0pt,font=\normalsize] at (\thejxx*\w,-\thejxy*\h) {$\cdots$};%
\addtocounter{jxx}{#1};
}

\newcommand\jxrepeat[1]{%
\jxplaceholder
\node[anchor=north west,minimum height={\h}, minimum width={1*\w},align=center,inner sep=0pt,font=\scriptsize] at (\thejxx*\w,-\thejxy*\h) {${}^{(#1)}$};%
\addtocounter{jxx}{1};
}
\newcommand\jxlabel[1]{%
\jxplaceholder
\node[anchor=north west,minimum height={\h}, minimum width={1*\w},align=center,inner sep=0pt,font=\scriptsize] at (\thejxx*\w,-\thejxy*\h) {#1};%
\addtocounter{jxx}{1};
}

\newcommand\jxblankline{%
\jxplaceholder
\node[anchor=north west,minimum height={\h}, minimum width={1*\w},align=center,inner sep=0pt,font=\normalsize] at (\thejxx*\w,-\thejxy*\h) {~};%
\jxnewline
}

\newcommand\jxcap{%
\jxplaceholder
\draw (\thejxx*\w+0.5*\w,-\thejxy*\h-\h) to[out=90,in=90] (\thejxx*\w+1.5*\w,-\thejxy*\h-\h);%
\addtocounter{jxx}{2};%
}
\newcommand\jxcup{%
\jxplaceholder
\draw (\thejxx*\w+0.5*\w,-\thejxy*\h) to[out=-90,in=-90] (\thejxx*\w+1.5*\w,-\thejxy*\h);%
\addtocounter{jxx}{2};%
}

\newcommand\jxudash{%
\jxplaceholder
\draw (\thejxx*\w+0.5*\w,-\thejxy*\h-\h) -- ++(0,0.4*\h) coordinate(c);
\draw[fill] (c) circle (0.06*\h);
\addtocounter{jxx}{1};%
}
\newcommand\jxldash{%
\jxplaceholder
\draw (\thejxx*\w+0.5*\w,-\thejxy*\h) -- ++(0,-0.4*\h) coordinate(c);
\draw[fill] (c) circle (0.06*\h);
\addtocounter{jxx}{1};%
}

\newcommand\jxforkdown{%
\draw (\thejxx*\w+0.5*\w,-\thejxy*\h-\h) to[out=90,in=90] (\thejxx*\w+1.5*\w,-\thejxy*\h-\h);%
\draw (\thejxx*\w+0.5*\w,-\thejxy*\h-\h) -- (\thejxx*\w+0.5*\w,-\thejxy*\h);%
\addtocounter{jxx}{2};%
}
\newcommand\jxfork{%
\draw (\thejxx*\w+0.5*\w,-\thejxy*\h) to[out=-90,in=-90] (\thejxx*\w+1.5*\w,-\thejxy*\h);%
\draw (\thejxx*\w+0.5*\w,-\thejxy*\h) -- (\thejxx*\w+0.5*\w,-\thejxy*\h-\h);%
\addtocounter{jxx}{2};%
}

\newcommand\jxpoints[3]{
\foreach \i in {1,...,#1} {
  \draw[fill] (\i*\w+0.5*\w,-\thejxy*\h) circle (0.1*\h);
}
\foreach \i in {1,...,#3} {
  \draw[fill] ({(#1+#2+\i)*\w+0.5*\w},-\thejxy*\h) circle (0.1*\h);
}
}

\newcommand\jxnewline{\stepcounter{jxy}; \setcounter{jxx}{1}; }
\newcommand\jxspace[1]{\addtocounter{jxx}{#1}}

\newcommand\jxbox[2]{%
\node[anchor=north west,minimum height={\h}, minimum width={#1*\w},align=center,inner sep=0pt,draw=black,font=\small] at (\thejxx*\w,-\thejxy*\h) {#2};%
\addtocounter{jxx}{#1};
}

\newcounter{jxx}
\newcounter{jxy}

\newcommand\stringdiag[1]{
~\tikz[remember picture, looseness=2.5, baseline={([yshift=-0.5ex]current bounding box.center)}]\bgroup
\renewcommand{\\}\jxnewline
\def\w{10pt}
\def\h{14pt}
\setcounter{jxx}{1}
\setcounter{jxy}{1}
#1 
\egroup~
}
\usepackage{tikz}

\newcommand\jtqftpt[1]{
\pgfmathsetmacro\x{mod(#1,10)}
\pgfmathsetmacro\y{1-2*div(#1,10)}
\coordinate (n-#1-1) at (\x*\w+\r*\y*\w,\y*\h);
\coordinate (n-#1-2) at (\x*\w-\r*\y*\w,\y*\h);
\draw (n-#1-2) to[out=90,in=90] (n-#1-1) (n-#1-2);
\pgfmathsetmacro\sign{#1 < 10 ? 1 : -1}
\pgfmathtruncatemacro\txt{#1 < 10 ? #1 : (#1-10)}
\pgfmathsetmacro\suff{#1 < 10 ? "" : "'"}
\node at (\x*\w,\y*\h+\sign*\doff) {\txt\suff};
}

\newcommand\jtqfthandle[2]{
\bgroup
\def\x{#1*\w}\def\y{#2*\h}\def\ww{0.33cm}\def\hh{0.12cm}\def\ang{80}
\def\arcA{(\x,\y) to[out=\ang,in=180-\ang] (\x+\ww,\y)}
\def\arcB{(\x,\y+\hh) to[out=-\ang,in=-180+\ang] (\x+\ww,\y+\hh) -- (\x+.5*\ww,\y+3*\hh) -- cycle}
\begin{scope}[looseness=1.1]
\begin{scope}
\clip \arcA; \draw[fill=white] \arcB; 
\end{scope}
\draw \arcA;
\end{scope}
\egroup
}

\newcommand\jtqft[2]{ \bgroup
\def\w{0.8cm} \def\h{0.6cm}
\def\r{0.33} \def\doff{0.35cm} 
\def\loocirc{0.6} \def\looshape{0.9}
\tikz[remember picture,looseness=\loocirc,line width=0.8pt,font={\sffamily\small},baseline=0]{
\foreach \i [remember=\i as \ii (initially 0)] in {#1,0} {
\ifnum\i>0 \jtqftpt{\i}; \fi
\ifnum\ii=0
   \global\edef\jtqftstart{\i}
   \global\edef\jtqftpath{(n-\i-1)}
\else\ifnum\i=0
   \pgfmathsetmacro\dout{\ii<10 ? -90 : 90}
   \pgfmathsetmacro\din{\jtqftstart<10 ? -90 : 90}
   \pgfmathsetmacro\dloo{\ii==\jtqftstart ? 3*\looshape :((\ii<10) == (\i<10) ? 1.3*\looshape : \looshape)}
   \global\edef\jtqftpath{\jtqftpath to[out=\dout,in=\din,looseness=\dloo] (n-\jtqftstart-2) to[out=-90,in=-90] (n-\jtqftstart-1)}
   \draw[fill=white,fill opacity=0.9] \jtqftpath;
\else
   \pgfmathsetmacro\dout{\ii<10 ? -90 : 90}
   \pgfmathsetmacro\din{\i<10 ? -90 : 90}
   \pgfmathsetmacro\dloo{(\ii<10) == (\i<10) ? 1.3*\looshape : \looshape}
   \global\edef\jtqftpath{\jtqftpath to[out=\dout,in=\din,looseness=\dloo] (n-\i-2) to[out=-90,in=-90] (n-\i-1)}
\fi\fi } % foreach 
#2
} % tikz
\egroup }

\begin{document}

\begin{abstract} We systematically study restriction functors and (local) abelian envelopes for categories based on cobordisms or partitions. To this end, we define suitable restriction functors for a general class of such categories, including most of Deligne's interpolation categories and Khovanov--Sazdanovic's cobordism categories. We show directly that some of these functors admit adjoint (induction) functors, after reducing this question to a combinatorial problem. This implies the existence of abelian envelopes in a uniform way. We also show that some of the considered families of categories have only local abelian envelopes, namely at least one for each element of the base field. This includes certain Frobenius Brauer categories studied by Samchuck-Schnarch and Savage.

\end{abstract}

\maketitle

\section{Introduction}

Restriction and induction are among the most important techniques in representation theory. Abstractly, they can be viewed as pairs of adjoint functors, for instance, between categories of representations of finite or algebraic groups. Typically, restriction is even a monoidal functor, i.e., it preserves tensor products, which induces an interesting additional structure also on the adjoint induction functor, and a projection formula of the form
$$
\Ind(X)\o Y \cong \Ind(X\o \Res(Y))
$$
holds. In such a situation, many questions on representations can be answered using the pair of functors.

Our goal in this paper is to develop a theory of induction and restriction for tensor categories that are not necessarily categories of representations of groups or similar. This is not only motivated by a transfer of ideas and results from classical representation theory to such tensor categories, but also by recently established connections of monoidal adjunctions to monoidal centers \cite{FLP2} and abelian envelopes \cite{AbEnv1}. 

Such tensor categories that are not categories of representations have been at the focus of increased research activities recently. Roughly speaking, they can be divided into two classes: first, diagrammatically or topologically defined tensor categories, including Deligne's interpolation categories \cite{Del}, Khovanov--Sazdanovic's cobordism categories \cites{KS,KOK}, and various variations \cites{FM,EAH-glt,Heidersdorf-Tyriard}; and second, more algebraically defined tensor categories, including Knop's tensor envelopes \cite{Knop} and Harman--Snowden's tensor categories from pro-oligomorphic groups \cite{HS}. While there is a theory of restriction and induction for pro-oligomorphic categories, we argue that restriction and induction are understood well only for a few diagrammatic examples, namely Deligne's interpolation category $\uRep S_t$ for the symmetric groups and variations of it (\cite{complex-rank-1}*{Section~2.3}, \cite{Mori}*{Section~4.4}, \cite{HK}*{Section~1.4}, \cite{FHH}).

\medskip

Indeed, our starting points are restriction functors of the form
$$
\uRep S_t\to \uRep S_{t-n}\boxtimes \Rep S_n
\quad\text{for } t\in\kk,n\in\ZZ_{\ge0} ,
$$
that have appeared in the literature, e.g., \cite{complex-rank-1}*{Section~2.3}, and that are defined using a universal property of the categories $\uRep S_t$ by specifying a suitable Frobenius algebra object in the target category. Using a more general universal property of the cobordism categories $\Cob_{\alpha,u}$ studied in \cites{KS,KOK}, we define more general restriction functors of the form
$$
\Res\colon \Cob_{\alpha,u} \to \Cob_{\alpha-\beta,u}\boxtimes\cD .
$$
Here, $(\alpha,u)$ is a datum that can be associated to any commutative Frobenius algebra object $A$ (with algebraic handle endomorphism), and that we call \emph{Frobenius algebra datum} (\Cref{def:Frob-alg-datum}). It consists of a monic polynomial $u=u(x)$ and scalars $\alpha=(\alpha_i)_{i\ge0}$, corresponding to evaluations of closed genus $i$ surfaces, which satisfy a recurrence relation specified by $u$. The Frobenius algebra datum $(\alpha,u)$ plays the role of the parameter $t$ in $\uRep S_t$ in the generalized universal property of $\Cob_{\alpha,u}$. Our restriction functors also depend on the choice of a (non-zero) linear monoidal functor $F\:\Cob_{\beta,u}\to\cD$. There are typically two natural choices for the functor $F$: the identity functor and the specialization functor from a category of cobordisms or partitions to a representation-theoretic category.

We derive a combinatorial formula (\Cref{lem:explicit-D}) for the above restriction functors in terms of topological decompositions of cobordisms, which allows us to restrict them to functors
$$
\Res\colon \FCob_{\alpha,u} \to \FCob_{\alpha-\beta,u}\boxtimes\cD ,
$$
where $\cF$ is the choice of a \emph{cobordism type} (\Cref{def:type}), e.g., all cobordisms, cobordisms in the shape of Brauer diagrams, etc., with $F$ as before. Of particular interest to us are \emph{rigid} and \emph{symmetric} cobordism types, for which the categories $\FCob$ have the corresponding properties. We classify symmetric rigid cobordism types (\Cref{prop:classification-types}), finding exactly four such types: $\cS$ (all cobordisms), $\cH$ (even cobordisms), $\cO$ (Brauer type), $\cO'$ (partial / rook Brauer type).

We derive a criterion that is eventually of combinatorial nature to determine when these restriction functors admit adjoint ``induction'' functors. Namely, we define a subcategory $\FCob^+_u$ of cobordisms without upper or closed components, and we show:

\begin{introtheorem}[\Cref{prop:main-tool,prop:main-tool-ind}] \label{thm:intro-criterion}Assume $\cF$ is rigid and symmetric and $F$ is dominant\footnote{i.e., any object in the target is a direct summand in an object in the image.}. Then $\Res$ has a right adjoint and a left adjoint if the functor $\hat F:=\cD(F(-),\one)|_{\FCob^+_u}$ is representable. $\Res$ has a right adjoint after passing to ind-completions if $\hat F$ is representable when restricted to each member of a filtration of the source category.
\end{introtheorem}

Then we establish a series of uniform structural results for the categories $\FCob_{\alpha,u}$. For instance, we prove a tensor product decomposition (\Cref{prop:tensor-product-decomposition}, \Cref{cor:factorization}, generalizing \cite{KOK}*{Proposition 2.14}) for symmetric $\cF$ that reduces the study of the categories $\FCob_{\alpha,u}$, in some sense, to the case where $u$ is a prime power polynomial. We characterize the Frobenius algebra data for which $\FCob_{\alpha,u}$ has symmetric abelian realizations (\Cref{cor:abelian-realiziation}) and give normal forms for these categories (\Cref{cor:realization-normal-forms}, \Cref{lem:equivalences}). We determine splitting fields for $\FCob_{\alpha,u}$ for rigid symmetric $\cF$ (\Cref{thm:splitting-field}) and show generic semisimplicity when $u(x)=x-1$ (\Cref{prop:generic-semisimplicity-linear}).

Recall from \cites{Cou-hom-ker, CEOP} that an \emph{abelian envelope} $\cC^{ab}$ of a pseudo-abelian tensor category $\cC$ is an abelian tensor category containing $\cC$ as a full subcategory such that exact tensor functors out of $\cC^{ab}$ are in correspondence with faithful linear monoidal functors out of $\cC$. \emph{Weak abelian envelopes} and \emph{local abelian envelopes} are similar universal categories with weaker definitions, see \Cref{sec:local}. A pseudo-abelian tensor category has an abelian envelope if it has a weak abelian envelope, or equivalently, a unique local abelian envelope, in which it is a full subcategory. An abelian envelope $\cC^{ab}$ of $\cC$ is said to have the \emph{quotient property} if any object of $\cC^{ab}$ is a quotient of one from $\cC$. For instance, if an abelian envelope has enough projectives, then it has the quotient property. 
There is a direct connection between the restriction functors we study and abelian envelopes:

\begin{introtheorem}[\cite{AbEnv1}*{Theorems~5.11, 5.13 and Corollary~6.2}, \Cref{thm:envelope-from-adjoint}]
    In the situation of \Cref{thm:intro-criterion}, if $\Res$ has a right adjoint and additionally $\FCob_{\alpha-\beta,u}$ is semisimple and $\cD$ is strongly semisimple\footnote{Here \emph{strongly semisimple} means semisimple and all simple objects have one-dimensional endomorphism algebras, see \Cref{def:strongly-semisimple}.}, then $\FCob_{\alpha,u}$ has an abelian envelope with enough projectives. If a version of the above criterion involving a filtration of $\FCob_{\alpha,u}$ holds, then $\FCob_{\alpha,u}$ has an abelian envelope with the quotient property.
\end{introtheorem}

We establish various fundamental results on (local) abelian envelopes of the categories $\FCob_{\alpha,u}$. For any cobordism type $\cF$ and $t\in\kk$, set $\cF_t:=\FCob_{(t,t,\dots),x-1}$. This specialization recovers the corresponding category of partition diagrams, i.e., cobordisms that only differ by the genera of their components are identified; for instance, $\cS_t=\uRep S_t$. 

\begin{introtheorem} \label{thm:intro-c} Assume $\kk$ has characteristic $0$, $\cF$ is a rigid symmetric cobordism type, $(\alpha,u)$ is a Frobenius algebra datum, and $s,t\in\kk$. The following statements hold:
\begin{enumerate}
\item[(1)] $\cS_t$ and $\cH_t$ have abelian envelopes with enough projectives (\Cref{cor:envelope-S,cor:envelope-H}).
\item[(2)] $\cO_t$ and $\cO'_t$ have abelian envelopes with the quotient property. More generally, $\FCob_{\alpha,u}$ has this property for $\cF\in\{\cO,\cO'\}$ and $u$ linear (\Cref{cor:envelope-linear-O-Op}).
\item[(3)] The abelian envelope of $\cO'_0$ is equivalent to the category of representations of the $\cO_{-2}^{ab}$-group $\mathbb G_a(V)\rtimes\sfO(V)$, where $V=[1]\in\cO_{-2}^{ab}$, with the canonical structure morphism described in \Cref{cor:group-Op0}.
\item[(4)] $\FCob_{(s,t,0,\dots),x^2}$ does not have an abelian envelope, but has at least $|\kk|$ distinct local abelian envelopes (\Cref{prop:local-env}).
\item[(5)] If $u$ has a repeated irreducible factor, then $\FCob_{\alpha,u}$ does not have an abelian envelope with the quotient property (\Cref{no-go-abenv}).
\item[(6)] $\HCob_{(s,0,\dots),x}$ does not have an abelian envelope with the quotient property (\Cref{lem:nogo-special-cases} and \Cref{lem:equivalences}(a)).
\end{enumerate}
\end{introtheorem}

A crucial observation that was already noted in the literature is that the notion of (local) abelian envelopes for braided categories does not depend on the braiding.

\begin{introtheorem}[\Cref{prop:braided-local-envelopes}; see also \cite{CEO-tensor-ideals}*{Proof of Lemma~2.1.6}]
Any (local) abelian envelope of a symmetric or braided pseudo-tensor category is automatically symmetric or braided, respectively, and the collections of (local) abelian envelopes with or without a braiding coincide.     
\end{introtheorem}

The existence of abelian envelopes for $\cS_t=\RepSt$ and $\cO_t=\RepOt$ has been known since \cites{CO-ab,Cou-monab}, but we provide new proofs using restriction functors. In contrast to our recent proof for $\cS_t$ in \cite{AbEnv1}, we do not assume here, but show directly that the restriction functors exist and have adjoints.
The existence of an abelian envelope for $\cH_t=\RepHt$ has been established in \cite{AbEnv1}, but we give a new proof and improve the result by showing that the abelian envelope has enough projectives. The same follows by a suitable identification from the recent results in \cite{FHH} whose proof is based on an earlier version of this paper, see \Cref{rem:envelope-H-wreath-products}. In the recent project \cite{F-Mader}, the existence of abelian envelopes for certain diagrammatically defined categories and others is established also using monoidal adjunctions as in \cite{AbEnv1}, but restriction functors are not studied there.
The results on abelian envelopes in the cases $\cO'_0$, $\HCob_{(0,0,\dots),x}$, and $\FCob_{(s,t,0,\dots),x^2}$ seem to be new.

Our results also apply to Frobenius Brauer categories in the sense of \cites{SSS,SS}. In characteristic $0$, the additive and idempotent completion of the Frobenius Brauer category for the dual numbers $\kk[\epsilon]/(\epsilon^2)$ with parameter $t/2$ is equivalent to $\OCob_{(0,t,0,\dots),x^2}$ (see \Cref{rem:frobenius-brauer}). Hence, for every $t$, this category has at least $|\kk|$ distinct local symmetric abelian envelopes by \Cref{prop:local-env}.

\medskip

We conclude this introduction with a discussion of the open questions regarding the bigger picture that motivated this project, the new open questions arising from this project, and the insights into all these questions that can be derived from this project.  
\begin{question} \emph{Which underlying mechanism ensures the existence of an abelian envelope of a diagrammatic or $\oplus$-pseudo-diagrammatic pseudo-tensor category?} Here, by diagrammatic we mean the categories discussed in this paper and close variations thereof. The $\oplus$-pseudo-diagrammatic pseudo-tensor categories, as introduced in \cite{AbEnv1}, are a more general class of pseudo-tensor categories with distinguished bases (consisting of ``diagrams'') of the morphism spaces in a generating full monoidal subcategory that behave well under tensor products and factorization through the tensor unit. They are shown in [op.cit.] to have an exactness property necessary for the existence of an abelian envelope. The categories $\FCob_{\alpha,u}$ can be seen to be $\oplus$-pseudo-diagrammatic (\Cref{lem:FCob-pseudo-diagrammatic}). However, \Cref{thm:intro-c}(4) shows that $\oplus$-pseudo-diagrammatic pseudo-tensor categories do not always have an abelian envelope, even in characteristic $0$ and in cases where functors to abelian tensor categories exist (see \Cref{cor:abelian-realiziation}), because the \emph{spectrum}, i.e., the collection of local abelian envelopes can have multiple points. This naturally leads to the next question.
\end{question}

\begin{question} \emph{What is the spectrum of a (pseudo-)diagrammatic pseudo-tensor category?}  Is it exactly $\kk$ in the cases in \Cref{thm:intro-c}(4)? A possible approach towards these questions, besides the characterizations of the spectrum in \cite{Cou-hom-ker}, is to consider the universal rigid abelian categories constructed in \cite{BVK}.
\end{question} 

\begin{question} \emph{Are there examples of categories $\FCob_{\alpha,u}$ that have abelian envelopes without the quotient property?} Until the recent results in \cite{FGH}, it was conjectured that all abelian envelopes have the quotient property. The counterexample in [op.cit.] is not of the form $\FCob_{\alpha,u}$, and we do not find such counterexamples in this project. On the other hand, we do not know of a reason why they should not exist. 
\end{question}

\bigskip\par\noindent\textbf{Use of AI.} This project was started several years ago. The fundamental theory of restriction and its connection to abelian envelopes including many of the results in this paper were obtained without using AI, and the paper was written by hand. We did use Claude Opus~4.7 and Fable~5 to find \Cref{prop:basis}, \Cref{cor:group-Op0}, and \Cref{lem:alg-B}. We also used GPT Astra~6.2 for final editing and proof-reading.

\bigskip\par\noindent\textbf{Acknowledgments.} J.~F.~thanks Kevin Coulembier and Nate Harman for useful discussions.
J.F.~also thanks the Max Planck Institute for Mathematics Bonn for the excellent conditions provided while some of this article was written. 
J.F.'s Claude license was provided by the 2024 Max Planck--Humboldt Research Award (Max Planck Society / Alexander von Humboldt Foundation) bestowed on Geordie William\-son and hosted by Catharina Stroppel.
J.F.~was supported by the Hausdorff Center for Mathematics Bonn.

\tableofcontents

\section{Background}

We fix a field $\kk$.

\subsection{Pseudo-tensor categories} \label{bg:pseudo}
We recall basic notions relating to various kinds of categories following \cites{EGNO,CEOP}.

A monoidal category is called \emph{left rigid / right rigid / rigid} if it has left / right / both left and right duals. Our convention, as in \cite{EGNO}, is to denote the left dual of an object $X$ by $X^*$ and its right dual by ${}^*X$, e.g., we have a coevaluation $\one\to X\o X^*$ and an evaluation $X^*\o X\to\one$ for the left dual. A rigid object $X$ comes with two pairs of adjoint functors $(-\o X)\dashv(-\o X^*)$ and $(X\o-)\dashv({}^*X\o-)$, and similar adjunctions can be formulated for objects that are only left or right rigid. 

A $\kk$-linear additive category is called \emph{pseudo-abelian} if idempotent endomorphisms split. Any abelian $\kk$-linear category is pseudo-abelian. A $\kk$-linear additive category is called \emph{semisimple} if it is abelian and any object is isomorphic to a direct sum of finitely many simple objects. For an equivalent definition of semisimple categories not using the notion of abelian categories, see \cite{Muger}*{Section~2.1}.

From any $\kk$-linear category $\cC$, one can construct a pseudo-abelian category by adding formal finite direct sums and formal images of idempotents. We call this category the \emph{pseudo-abelian envelope} and denote it $\Cps$. If $\cC$ is monoidal \slash{} rigid \slash{} symmetric, then the respective structure can be extended naturally to $\Cps$. We define the \emph{tensor product} of two pseudo-abelian categories $\cC$ and $\cD$ as $\cC\boxtimes \cD:=(\cC\times_\Bbbk\cD)^{\mathrm{ps}}$, for the naive tensor product  $\cC\times_\Bbbk\cD$, see also \cite{FLP}*{Section 2.1}.

Following \cite{CEOP}*{Section~1.1.1}, for us, a \emph{pseudo-tensor category} is a $\kk$-linear pseudo-abelian rigid monoidal category which additionally satisfies the following conditions:
\begin{itemize}
    \item it is essentially small and
    \item the endomorphism algebra of the tensor unit is one-dimensional.
\end{itemize}
A pseudo-tensor category is called a \emph{tensor category} (here, as in \cite{CEOP}\footnote{There is a typo in \cite{CEOP}*{1.1.4}: The expression ``pseudo-abelian category'' in the first sentence of the subsection should be ``pseudo-tensor category''.}) if it is abelian (note that the definition of tensor categories in \cite{EGNO} is stronger). Since every object has a left and right dual by assumption, tensoring with any object has both a left and right adjoint functor, and hence, the tensor product is biexact. 

For pseudo-tensor categories $\cD,\cD'$, we denote by $\Ten^{\text{faith}}(\cD,\cD')$ the category of faithful linear monoidal functors. For tensor categories $\cT,\cT'$, we denote by $\Ten^{\text{exact}}(\cT,\cT')$ the category of exact linear monoidal functors (these are exactly the faithful linear monoidal functors by \cite{CEOP}*{Theorem~2.4.1}). 

\begin{definition}[\cite{CEOP}*{Definition~2.1.1}] \label{ab-env} A \emph{monoidal abelian envelope}, or just \emph{abelian envelope}, of a pseudo-tensor category $\cD$ is a pair $(\cT,F)$, where $\cT$ is a tensor category and $F\in\Ten^{\text{faith}}(\cD,\cT)$ is a fully faithful functor such that for any tensor category $\cT'$, the functor
$$
(-\circ F): \Ten^{\text{exact}}(\cT,\cT')\to\Ten^{\text{faith}}(\cD,\cT')
$$
is an equivalence.
\end{definition}

We say a monoidal / $\kk$-linear additive monoidal / pseudo-abelian monoidal category $\cC$ has a \emph{generator} $X$, where $X$ is an object in $\cC$, if $\cC$ coincides with any monoidal / $\kk$-linear additive monoidal / pseudo-abelian monoidal full subcategory containing $X$, respectively.

The \emph{ind-completion} of a pseudo-tensor category $\cC$ is denoted $\Ind(\cC)$. It is the completion of $\cC$ with respect to taking filtered colimits. Concretely, it can be thought of as the ``category of filtered diagrams'' in $\cC$, that is, a category whose objects are represented by functors from small filtered categories to $\cC$. Post-composition of functors yields a functor $\Ind(F)\:\Ind(\cC)\to\Ind(\cD)$ for every functor $F\:\cC\to\cD$. We refer to \cite{AbEnv1}*{Appendix~A} for a detailed discussion of ind-completions and some of their properties that we will require.

\subsection{Categories defined using cobordisms} \label{bg:Cob}

We recall two equivalent descriptions of the categories $\Cob_{\alpha,u}$, one in terms of objects and morphisms and one in terms of a universal property, following \cite{KS} and \cite{KOK}, see also \cite{FLP}.

For any $m,m'\ge0$, let $\Cb_{m,m'}$ be the set of diffeomorphism classes of compact oriented smooth 2d surfaces $M$ whose boundary $\partial M$ is a disjoint union of $m+m'$ circles labeled by the set $\{1,\dots,m,1',\dots,m'\}$, where diffeomorphisms preserve orientations and boundary labels. We call the elements of these sets \emph{cobordisms}. The circles labeled by $\{1,\dots,m\}$ are called \emph{upper circles}, and the remaining circles \emph{lower circles}.
Let $\cC$ be the category with objects $\{[m]\}_{m\ge0}$ and with morphisms $\cC([m],[m'])=\kk\Cb_{m,m'}$, where gluing along boundary circles with the same labels by diffeomorphisms reversing the induced boundary orientations defines the composition. The identity morphisms in this category are given by disjoint unions of cylinders. Disjoint union and relabeling the boundary circles (preserving the order) define a functor $\o\colon \cC\times \cC\to \cC$ for this category. With these two operations, $\cC$ becomes a $\kk$-linear monoidal category with tensor unit $[0]$, corresponding to an empty set of boundary circles. Since cobordisms can have arbitrary closed components (without  boundary), and since there are no restrictions on the genus of cobordisms, all hom-spaces in $\cC$ are infinite-dimensional.

For instance, we define
$$
\eta:=\jtqft{11}{}, \qquad
\mu:=\jtqft{1,2,11}{}, \qquad
\varepsilon:=\jtqft{1}{}, \qquad
\Delta:=\jtqft{1,12,11}{}, \qquad
\Psi:=\jtqft{1,12,0,2,11}{},
$$ 
$$
\phi:=\mu\Delta=\jtqft{1,11}{\jtqfthandle{0.8}{0}},\qquad
\hat \phi_i := \varepsilon \phi^i \eta = \jtqft{0}{
\draw[looseness=0.9] (0,0) 
to[out=-90,in=-180] (1,-0.5)
to[out=0,in=-180] (2,-0.4)
to[out=0,in=-180] (3,-0.5)
to[out=0,in=-90] (4,0)
to[out=90,in=0] (3,0.5)
to[out=-180,in=0] (2,0.4)
to[out=-180,in=0] (1,0.5)
to[out=-180,in=90] (0,0);
\jtqfthandle{1}{0};
\jtqfthandle{3.5}{0};
\node at (2.5*\w,0) [font=\footnotesize] {$\dots$};
} .
$$

Then the infinite sets $\{\phi^i\}_{i\ge0}$ in $\cC([1],[1])$ and $\{\hat\phi_i\}_{i\ge0}$ in $\cC([0],[0])$ are each linearly independent.

Given scalars $\alpha=(\alpha_i)_{i\ge0}$ in $\kk$ and a non-zero polynomial $u=u(x)=\sum_{i\ge0} u_i x^i \in\kk[x]$, let $\cI$ be the tensor ideal in $\cC$ generated by the morphisms
\begin{equation} \label{eq:rels-Cob}
(\hat\phi_i - \alpha_i \id_{[0]})_{i\ge 0} \,,\qquad u(\phi) \,.     
\end{equation}
Then $\Cob_{\alpha,u}:=(\cC/\cI)^\text{ps}$ is a hom-finite symmetric rigid pseudo-abelian category, where the braiding is defined using $\Psi$. It is a pseudo-tensor category in the sense of \Cref{bg:pseudo} when the parameters satisfy the compatibility condition below. The composition in $\Cob_{\alpha,u}$ is still defined by gluing along boundary circles, but now any closed component of genus $i$ is replaced by a scalar factor $\alpha_i$.

The two relations in \Cref{eq:rels-Cob} together imply the relation
$$
\Big(\sum_{i\ge0} u_i \alpha_{i+j} \Big) \id_{[0]} = 0 \qquad \tforall j\ge0 .
$$
Hence, the hom-finite category $\Cob_{\alpha,u}$ can have non-zero morphisms only if the sequence $(\alpha_i)_i$ is recurring, or equivalently, the power series with coefficients $\alpha$ is a rational function.
Note that each such $u$ is divisible by a unique minimal monic polynomial which encodes the shortest recurrence relation for the sequence $\alpha$.

\begin{definition} \label{def:Frob-alg-datum}
A \emph{Frobenius algebra datum} is a pair $(\alpha,u)$ consisting of scalars $\alpha=(\alpha_i)_{i\ge0}$ in $\kk$ and a monic polynomial $u=u(x)=\sum_{i\ge0} u_i x^i$ in $\kk[x]$ such that $\sum_{i\ge0} u_i \alpha_{i+j}=0$ for all $j\ge0$.
\end{definition}

It turns out that the object $[1]$ in $\Cob_{\alpha,u}$ is a commutative Frobenius algebra object (which we call the \emph{canonical Frobenius algebra}) whose structural morphisms $(\eta,\mu,\varepsilon,\Delta)$, as above, satisfy the additional identities
\begin{equation}
\label{eq:identities-Frob}
\varepsilon(\mu\Delta)^i\eta = \alpha_i
\quad\tforall i\ge0 ,\qquad
u(\mu\Delta) = 0 .
\end{equation}
We say a Frobenius algebra $A$ \emph{has Frobenius algebra} datum $(\alpha,u)$ whenever its structural morphisms $(\eta,\mu,\varepsilon,\Delta)$ satisfy \Cref{eq:identities-Frob}. Then $\Cob_{\alpha,u}$ is the universal symmetric pseudo-tensor category with a braiding defined by $\Psi$ and with a commutative Frobenius algebra with Frobenius algebra datum $(\alpha,u)$. That is, the category of $\kk$-linear symmetric monoidal functors from $\Cob_{\alpha,u}$ to any symmetric pseudo-tensor category $\cD$ is equivalent to the category of commutative Frobenius algebra objects in $\cD$ whose structural morphisms satisfy \Cref{eq:identities-Frob}. This follows from \cite{KOK}*{Section~2.3} or \cite{FLP}*{Proposition~3.7}.

\subsection{Categories defined using partitions} \label{bg:RepSt}

Fix a scalar $t\in\kk$. An important special case of the categories discussed in \Cref{bg:Cob} is the category $\cS_t := \Cob_{\alpha,u}$ for $\alpha=(t,t,\dots)$ and $u(x)=x-1$. It is easy to see that $(\alpha,u)$ defined in this way is a Frobenius algebra datum in the sense of \Cref{def:Frob-alg-datum}.

Let $f$ be any cobordism and let $f'$ be the same cobordism but with all handles removed. Then as $u(x)=x-1$, the relations \Cref{eq:rels-Cob} imply that $f=f'$ in $\cS_t$. Similarly, the relations in $\Cob_{\alpha,u}$ allow us to remove closed components from $f$ and replace them with scalars according to the parameters $(\alpha_i)_i$. Hence, we lose nothing thinking of the cobordisms without closed components in $\cS_t$ as string diagrams with a given number of upper and lower points instead of circles, which are connected by a number of strings, where string diagrams are considered equivalent if the partitions of the set of upper and lower points defined by connectedness via strings coincide. Composition in $\cS_t$ is given by gluing along the boundary points and replacing any closed components by a factor $t$. We denote the set of string diagrams (or partition diagrams) with $m$ upper and $m'$ lower points by $P_{m,m'}$.

As a specialization of the universal property of $\Cob_{\alpha,u}$ (see \Cref{bg:Cob}), $\cS_t$ is the universal symmetric pseudo-tensor category with a commutative Frobenius algebra object of dimension $t$ which is \emph{special}, that is, its structural morphisms $(\eta,\mu,\varepsilon,\Delta)$ satisfy $\mu\Delta=\id$.

Whenever $t=n\in\NN_0$, the universal property immediately implies the existence of a $\kk$-linear symmetric monoidal functor 
$$
F=F^{(\cS_n)}\:\cS_n\to\Rep S_n
$$
sending $[1]$ to the permutation representation $\kk^n$, which is a suitable Frobenius algebra in $\Rep S_n$.

Assume for the rest of the section that $\chark(\kk)=0$. Then the functor $F$ is full and essentially surjective, it induces an equivalence of $\Rep S_n$ with the quotient of $\cS_n$ by a certain tensor ideal of \emph{negligible morphisms}. This quotient is also called the \emph{semisimplification} of $\cS_n$.

Beyond $\cS_t$, we consider the subcategories $\cH_t$ and $\cO_t$ of $\cS_t$, corresponding to those partitions all of whose components are of even size (as a set of points), or of size $2$, respectively. 
For any $n\ge0$, let $H_n=S_2\wr S_n$ be the hyperoctahedral group. For any $m,n\ge0$, let $\OSp(m|2n)=\OSp(\kk^{m|2n})$ be the orthosymplectic supergroup. Similarly, we have a full and essentially surjective $\kk$-linear symmetric monoidal functor
$$
F=F^{(\cH_n)}\:\cH_n\to\Rep H_n
\qquad \tforall n\ge0
$$
sending $[1]$ to the $n$-dimensional reflection representation of $H_n$. If $\kk$ is algebraically closed, there are full $\kk$-linear symmetric monoidal functors
$$
F=F^{(\cO_{m-2n})}\:\cO_{m-2n}\to\Rep\OSp(m|2n)
\quad \tforall m,n\ge0 ,
$$
sending $[1]$ to the defining representation $\kk^{m|2n}$, with the super braiding on the target. In case $n=0$, i.e., for $\OSp(m|2n)=\sfO_m$, the functor $F^{(\cO_{m})}$ is compatible under restriction with the functors $F^{(\cH_m)}$ and $F^{(\cS_m)}$. In other words, we have a commutative diagram of symmetric linear monoidal functors as follows:

$$
\begin{tikzcd}[column sep=2cm]
\cO_n  \ar[d,"F"] \ar[r,hookrightarrow]
& \cH_n \ar[d,"F"] \ar[r,hookrightarrow]
&\cS_n \ar[d,"F"] 
\\
\Rep \sfO_n \ar[r,"\Res"]
& \Rep H_n \ar[r,"\Res"]
& \Rep S_n
\end{tikzcd}
$$

$\cS_t$ and $\cO_t$ were introduced by Deligne in \cite{Del}, they have been called \emph{(Deligne's) interpolation categories for the symmetric/orthogonal groups}, and have been denoted $\RepSt$ and $\RepOt$, respectively. Different aspects of the categories $\cS_t$ were studied in \cites{CO-blocks,CO-ab,FHL}. The categories $\cH_t$ have also been called $\RepHt$ (\cites{FM, Heidersdorf-Tyriard}), they can be viewed as interpolation categories for the hyperoctahedral groups.

Similar to $\cO_t$ and $\cH_t$, we could consider the subcategory of $\cS_t$ generated by non-crossing partitions of block size (exactly) $2$. Such categories are, by definition, pseudo-abelian completions of \emph{Temperley--Lieb categories}.

%%%%%%
\section{Diagonal functors and cobordism types} \label{sec:diagonal}

In this section, we will first consider certain diagonal functors between categories of cobordisms. These functors will then be used to define versions of restriction functors for suitable subcategories of cobordisms. We then prove criteria to ensure these restriction functors admit adjoint functors. The latter adjoint functors are then used to produce splitting objects in categories of cobordisms.

\subsection{Diagonal functors}

Recall that $\Cob_{\alpha,u}$ has the following universal property: given any symmetric pseudo-tensor category $\cD$, the category of $\kk$-linear symmetric monoidal functors from $\Cob_{\alpha,u}$ to $\cD$ is equivalent to the category of commutative Frobenius algebra objects in $\cD$ with Frobenius algebra datum $(\alpha,u)$ (see \Cref{bg:Cob}). In particular, given any such Frobenius algebra $A\in\cD$, there is a $\kk$-linear symmetric monoidal functor sending $[1]\in\Cob_{\alpha,u}$ to $A$ (see \Cref{bg:Cob}).

Now consider Frobenius data $(\alpha^{(i)},u^{(i)})$ for $i=1,2$, and let $(A_i,\eta_i,\mu_i,\varepsilon_i,\Delta_i)$ be the canonical Frobenius algebra with the respective Frobenius algebra datum in the cobordism categories $\cC_i:=\Cob_{\alpha^{(i)},u^{(i)}}$. As an object, $A_i=[1]$ for all $i$. As explained in \cite{KOK}*{Section~2.4}, the tensor product category $\cC_1\boxtimes\cC_2$ has a commutative Frobenius algebra object
$$
A := A_1\oplus A_2 = A_1\boxtimes\one \oplus \one\boxtimes A_2 
$$
whose structural morphisms are given by the corresponding structural morphisms of $A_1$, $A_2$. Its Frobenius algebra datum is $(\alpha^{(1)}+\alpha^{(2)}, u^{(1)}\vee u^{(2)})$, where we use the notation
$$
u^{(1)}\vee u^{(2)} := \lcm(u^{(1)},u^{(2)}) .
$$
This implies:

\begin{lemma}[\cite{KOK}*{Proposition~2.14, Remark~2.15}] \label{lem:functor-D} There is a faithful dominant $\kk$-linear symmetric monoidal functor  $$D\:\cC:=\Cob_{\alpha^{(1)}+\alpha^{(2)},u^{(1)}\vee u^{(2)}}\to\cC_1\boxtimes\cC_2 = \Cob_{\alpha^{(1)},u^{(1)}}\boxtimes\Cob_{\alpha^{(2)},u^{(2)}}$$ sending the canonical Frobenius algebra $A'=[1]$ in $\cC$ to $A=A_1\oplus A_2$ with its structural morphisms as defined above.
\end{lemma}

\begin{proof}
    The existence of the $\kk$-linear symmetric monoidal functor is guaranteed by the universal property of the cobordism categories.
    The functor is dominant, as $[1]$ is a tensor generator in each of the respective categories.
    Recall from \Cref{lem:explicit-D} that for $f$ without closed components, $D(f)$ is a sum over decompositions $f_1\sqcup f_2=f$. For each fixed partition of the boundary circles, the map on genus labels is a tensor power of the injection
    $$
    \kk[x]/(u^{(1)}\vee u^{(2)})\hookrightarrow\kk[x]/(u^{(1)})\oplus\kk[x]/(u^{(2)}).
    $$
    Since distinct partitions have disjoint supports in the diagram bases, the functor $D$ induces maps on the hom-spaces that are injective.
\end{proof}

We want to describe the functor $D$ explicitly on the level of morphisms.

\medskip

For $m\ge0$, we use the shorthand $\ol m:=\{1,\dots,m\}$. By definition, $D([1])=A=A_1\oplus A_2= [1]\boxtimes[0]\oplus[0]\boxtimes[1]$. Hence, denoting the cardinality of a subset $I\subset \ol m$ by $\# I$,
$$
D([m]) \cong \bigoplus_{I\sqcup J=\ol m} [\#I]\boxtimes[\#J] \qquad\tforall m\ge0 .
$$
Let 
\begin{equation}\label{eq:pi-iotas}
\pi_{I,J}\colon D([m])\to [\#I]\boxtimes[\#J]
\quad\tand\quad
\iota_{I,J}\colon [\#I]\boxtimes[\#J]\to D([m])
\end{equation}
be the structural split epimorphism and split monomorphism of the direct sum for each pair of subsets $I,J$ with $I\sqcup J=\ol m$. We set
$$
\pmorph{f\boxtimes g}{I | J}{I' | J'} := \iota_{I',J'} (f\boxtimes g) \pi_{I,J} \quad,
$$
a morphism in $(\cC_1\boxtimes\cC_2)(D([m]),D([m']))$, for any $m,m'\ge0$, $I\sqcup J=\ol m$, $I'\sqcup J'=\ol{m'}$, $f\in\cC_1([\#I],[\#I'])$, and $g\in\cC_2([\#J],[\#J'])$.

\begin{definition} For any cobordism $f\in \Cb_{m,n}$ and any decomposition $f=f_1\sqcup f_2$ as a disjoint union of (possibly empty) cobordisms with labeled boundary circles, we denote by $\upp(f_i)\subset\ol m$ and $\low(f_i)\subset\ol n$ the labels of upper and lower boundary circles contained in the cobordisms $f_i$, respectively, for $i=1,2$. We denote by $\hat f_i$ the cobordism in $\Cb_{\#\upp(f_i),\#\low(f_i)}$ given by relabeling the upper and lower boundary circles of $f_i$, preserving the order.
\end{definition}

By definition, there are exactly $2^{\#f}$ decompositions of a cobordism $f$ without closed components, where $\#f$ denotes the number of connected components of $f$.

\begin{example} The following list of decompositions is exhaustive up to swapping the two factors:
$$
\jtqft{1,3,12,0,2,11,0,13}{\jtqfthandle{2}{-0.2}}
\quad=\quad
\jtqft{1,3,12,0,2,11,0,13}{\jtqfthandle{2}{-0.2}}
\quad\sqcup\quad
\emptyset
\quad=\quad
\jtqft{1,3,12,0,2,11}{\jtqfthandle{2}{-0.2}}
\quad\sqcup\quad
\jtqft{13}{}
$$
$$
\quad=\quad
\jtqft{1,3,12,0,13}{\jtqfthandle{2}{-0.2}}
\quad\sqcup\quad
\jtqft{2,11}{}
\quad=\quad
\jtqft{2,11,0,13}{}
\quad\sqcup\quad
\jtqft{1,3,12}{\jtqfthandle{2}{-0.2}}
\quad.
$$
\end{example}

\begin{proposition} \label{lem:explicit-D} The functor $D$ is determined by the formula 
\begin{equation}
\label{eq:explicit-D}
D(f) = \sum_{f_1\sqcup f_2=f}
\pmorph{\hat f_1\boxtimes \hat f_2}{\upp(f_1) | \upp(f_2)}{\low(f_1) | \low(f_2)} ,   
\end{equation}
for all $m,n\ge0$, $f\in\Cb_{m,n}$, counting one summand for each assignment of the connected components of a representative of $f$ to the two factors.
\end{proposition}

\begin{proof} We recall that the Frobenius algebra structure morphisms in any cobordism category are 
$$ \eta=\tp{11} , \quad
 \mu=\tp{11,1,2} ,\quad
 \varepsilon=\tp{1} ,\quad
 \Delta=\tp{1,11,12} .
$$
In particular, they are all cobordisms with one component, so for $f$ one of those morphisms, the only decompositions are the trivial ones, $f=f\sqcup\emptyset=\emptyset\sqcup f$.

On the other hand, the structural morphisms of the Frobenius algebra $A=A_1\oplus A_2\in\cC_1\boxtimes\cC_2$ are given by the structural morphisms of the Frobenius algebras $A_1,A_2$. More precisely, multiplication corresponds to the morphism 
\[
(A_1 \oplus A_2)^{\otimes 2} \cong (A_1 \otimes A_1) \oplus (A_1 \otimes A_2) \oplus (A_2 \otimes A_1) \oplus (A_2 \otimes A_2) \rightarrow (A_1 \oplus A_2)
\]
given by the matrix
\[
\begin{pmatrix}
\mu_1 & 0 & 0 & 0\\
0 & 0 & 0 & \mu_2
\end{pmatrix}= \begin{pmatrix}
\mu_1 & 0 & 0 & 0\\
0 & 0 & 0 & 0
\end{pmatrix}+ \begin{pmatrix}
0 & 0 & 0 & 0\\
0 & 0 & 0 & \mu_2
\end{pmatrix}\, ,
\]
the unit $\one \rightarrow A_1 \oplus A_2$ is induced by the universal property of $\oplus$ applied to $\eta_1$ and $\eta_2$, and the counit $A_1 \oplus A_2 \rightarrow \one$ is induced by the universal property of $\oplus$ applied to $\varepsilon_1$ and $\varepsilon_2$.
This verifies \Cref{eq:explicit-D} for the structural morphisms of the canonical Frobenius algebra $A'=[1]$ in $\cC$. We can also verify it for the braidings,
as
$$
c_{A',A'}=\tp{1,12,0,2,11}
 ,\quad
c_{A,A} = \pmorph{\cross\boxtimes\emptyset}{1,2|}{1,2|} + \pmorph{\bar\boxtimes\bar}{1|2}{2|1}+\pmorph{\bar\boxtimes\bar}{2|1}{1|2} + \pmorph{\emptyset\boxtimes\cross}{|1,2}{|1,2} ,
$$
and for the identity morphism $\bar$ which is sent to the identity morphism $\pmorph{\bar\boxtimes\emptyset}{1|}{1|}+\pmorph{\emptyset\boxtimes\bar}{|1}{|1}$.

Now assume \Cref{eq:explicit-D} is correct for two cobordisms $f,g$ of arbitrary sizes. Then
\begin{align*}   
D(f\o g) = D(f)\o D(g)
&=  \sum_{f_1\sqcup f_2=f}
\pmorph{\hat f_1\boxtimes\hat f_2}{\upp(f_1)|\upp(f_2)}{\low(f_1)|\low(f_2)} \otimes
 \sum_{g_1\sqcup g_2=g}
\pmorph{\hat g_1\boxtimes \hat g_2}{\upp(g_1)|\upp(g_2)}{\low(g_1)|\low(g_2)}
\\
&=  \sum_{f'_1\sqcup f'_2=f\o g}
\pmorph{\hat f'_1\boxtimes\hat f'_2}{\upp(f'_1)|\upp(f'_2)}{\low(f'_1)|\low(f'_2)} ,
\end{align*}
as decompositions of $f\o g$ are given by pairs of decompositions of $f$ and $g$, respectively.

Similarly, assume $f,g$ are cobordisms without closed components such that $\low(f)=\upp(g)$ and gluing creates no closed components, so
$$
g f= f'
$$
for some cobordism $f'$.

We compute 
\begin{align*}
&D(gf) = D(g) D(f) 
= 
\sum_{g=g_1\sqcup g_2} \pmorph{\widehat{g_1}\boxtimes\widehat{g_2}}{\upp(g_1)|\upp(g_2)}{\low(g_1)|\low(g_2)}
\sum_{f=f_1\sqcup f_2} \pmorph{\widehat{f_1}\boxtimes\widehat{f_2}}{\upp(f_1)|\upp(f_2)}{\low(f_1)|\low(f_2)}
\\
&=\sum_{\substack{f=f_1\sqcup f_2,g=g_1\sqcup g_2,\\ \low(f_i)=\upp(g_i)\ \forall i\in\{1,2\}}} \pmorph{ (\widehat{g_1}\widehat{f_1})\boxtimes (\widehat{g_2}\widehat{f_2}) }{\upp(f_1)|\upp(f_2)}{\low(g_1)|\low(g_2)}
=\sum_{f'=f'_1\sqcup f'_2} \pmorph{\widehat{f'_1}\boxtimes\widehat{f'_2}}{\upp(f'_1)|\upp(f'_2)}{\low(f'_1)|\low(f'_2)} .
\end{align*}
The first step uses functoriality of $D$, the second step is an expansion of the definitions of $D(f)$ and $D(g)$, the third step uses that the contributions from $f$ and from $g$ multiply to zero unless they factor through the same direct summand of $D([\#\low(f)])=D([\#\upp(g)])$, and the last step uses that the set of summands of the penultimate sum is not just a subset of the set of summands of the last sum, but in fact the two coincide. This last claim follows after noting that all elements of both sets are uniquely determined by a decomposition of the set $\upp(f)$ and one of the set $\low(g)$, in a natural way.

We have now shown that the class of cobordisms for which \Cref{eq:explicit-D} holds contains the generating cobordisms as above and is closed under tensor products and those compositions that do not involve closed components. By the classical ``pants decomposition'' for cobordisms, any cobordism without closed components is in this class, so \Cref{eq:explicit-D} holds if $f$ does not have closed components.

In the general case, let $f$ be a cobordism with a set $C$ of closed components of the genera $(\ell(c))_{c\in C}$, and let $f'$ be the cobordism obtained from $f$ by removing all closed components. Then we compute
\begin{align*}
&D(f)
= \big(\prod_{c\in C} (\alpha^{(1)}+\alpha^{(2)})_{\ell(c)}\big) D(f')
=\Big(\sum_{C = C_1 \sqcup C_2}\big(\prod_{c \in C_1}( \alpha^{(1)})_{\ell(c)}\prod_{c \in C_2}( \alpha^{(2)})_{\ell(c)}\big)\Big) D(f')
\\
&= \sum_{\substack{C=C_1\sqcup C_2,\\ f'=f_1\sqcup f_2}} 
\prod_{c_1\in C_1} \alpha^{(1)}_{\ell(c_1)}
\prod_{c_2\in C_2} \alpha^{(2)}_{\ell(c_2)} 
\pmorph{\widehat f_1\boxtimes\widehat f_2}{\upp(f_1)|\upp(f_2)}{\low(f_1)|\low(f_2)}
= \sum_{f=f_1\sqcup f_2} \pmorph{\widehat f_1\boxtimes\widehat f_2}{\upp(f_1)|\upp(f_2)}{\low(f_1)|\low(f_2)} ,
\end{align*}
using distributivity in the second step, and using in the last step that the decompositions of $f$ are given by the decompositions of $f'$ combined with the decompositions of the set $C$. This shows that \Cref{eq:explicit-D} holds for any cobordism.
\end{proof}

We record that the sum in the formula for $D(f)$ has $2^{\# f}$ summands.

\begin{example} The following is an example for a cobordism of genus $0$, represented using partition diagrams:
\begin{align*}
D\left(\tp{1,12,0,2,0,3,11}\right) 
=& \pmorph{\emptyset\boxtimes\tp{1,12,0,2,0,3,11}}{|1,2,3}{|1,2}
+ \pmorph{\bar\boxtimes\tp{1,0,2,11}}{1|2,3}{2|1}
+ \pmorph{\tp{1}\boxtimes\cross}{2|1,3}{|1,2}
+ \pmorph{\bar\boxtimes\tp{1,11,0,2}}{3|1,2}{1|2} 
 \\&
+ \pmorph{\tp{1,11,0,2}\boxtimes\bar}{1,2|3}{2|1} 
+ \pmorph{\tp{1,0,2,11}\boxtimes\bar}{2,3|1}{1|2} 
+ \pmorph{\cross\boxtimes\tp{1}}{1,3|2}{1,2|}
+ \pmorph{\tp{1,12,0,2,0,3,11}\boxtimes\emptyset}{1,2,3|}{1,2|}
\end{align*}
\end{example}

\subsection{Cobordism types}
To be able to define restriction functors we introduce the notion of \emph{cobordism types}, describing subcategories of cobordism categories that are closed under diagonal functors.

\begin{definition} \label{def:type}
A collection $\cF:=(\cF_{m,n})_{m,n}$ of cobordisms $\cF_{m,n}\subset\Cb_{m,n}$ for all $m,n\ge0$ is called a \emph{cobordism type} if 
\begin{itemize}
\item $\bar\in\cF_{1,1}$, 
\item for any cobordism in $\cF$, adding or removing handles yields a cobordism in $\cF$, 
\item all closed cobordisms are in $\cF$,
\item for any two composable cobordisms in $\cF$, the cobordism obtained from gluing as in the composition (but not removing closed components) is in $\cF$,
\item for any two cobordisms in $\cF$, their tensor product is in $\cF$,
\item for any cobordism $f$ contained in $\cF$ and any decomposition $f=f_1\sqcup f_2$, both $f_1$ and $f_2$ are in $\cF$.
\end{itemize}
A cobordism type $\cF$ is called \emph{rigid} if $\tp{11,12}\in\cF_{0,2}$ and $\tp{1,2}\in\cF_{2,0}$; it is called \emph{symmetric} if $\cross\in\cF_{2,2}$; and it is called \emph{transposable} if for any cobordism $f\in\cF$, the transpose $f^T$, i.e., the cobordism obtained by swapping upper and lower points preserving their order, lies in $\cF$, too.
\end{definition}

\begin{remark} \label{rem:Cb} In other words, we can consider the symmetric rigid monoidal (but not $\kk$-linear) category $\Cb$ formed by all cobordisms, with a composition  given by gluing without removing any closed components. Then a (rigid \slash{} symmetric) cobordism type in this sense is a (rigid \slash{} symmetric) monoidal subcategory of this category closed under forming decompositions, closed under adding and removing handles, and containing all closed cobordisms. 
\end{remark}

\begin{remark} Note that rigid implies that a type is invariant under half rotations, and symmetric and rigid together imply transposable.
The rigid transposable cobordism types are a subset of the ``easy quantum groups'' studied in \cite{BanicaSpeicher-liberation}.
\end{remark}

\begin{question} Are there non-transposable rigid types?
\end{question}

We believe the answer should be `yes', but it does not seem to be easy to come up with simple examples.

\begin{example} \label{expl:types} ~
\begin{itemize}
\item Let $\cS$ be the collection of all cobordisms.

\item Let $\cH$ be the subset of $\cS$ consisting of cobordisms all of whose connected components have an even number of boundary circles.

\item Let $\cO$ be the subset of $\cS$ or $\cH$ consisting of cobordisms all of whose connected components have exactly $0$ or $2$ boundary circles.

\item Let $\cO'$ be the subset of $\cS$ consisting of cobordisms all of whose connected components have $0$, $1$, or $2$ boundary circles.

\end{itemize}
The cobordism types $\cS$, $\cH$, $\cO$ are related to symmetric, hyperoctahedral, and orthogonal groups, as discussed in \Cref{bg:RepSt}. The remaining cobordism type $\cO'$ is related to the so-called \emph{bistochastic groups}, see \cite{BanicaSpeicher-liberation}*{Proposition~2.4, Proposition~2.5}.
\end{example}

A result similar to the following is obtained in \cite{BanicaSpeicher-liberation}*{Theorem~2.6}.

\begin{proposition} \label{prop:classification-types} There are exactly four rigid symmetric cobordism types: $\cS$, $\cH$, $\cO'$, $\cO$.
\end{proposition}

\begin{proof} It is clear that all these cobordism types are symmetric and rigid.

To see these are all, we first note that any symmetric cobordism type is determined by the set of one-component cobordisms it contains. Indeed, for any cobordism of such a cobordism type, all of its components must be of the same type, too, and any cobordism whose components are of a given cobordism type is of that type, as it is the tensor product of its components, up to permutations of the upper or lower boundary circles. 

Any rigid symmetric cobordism type is even determined by the possible numbers of boundary circles a component can have, as any two connected cobordisms with the same number of boundary circles are related to each other by adding or removing handles and by a sequence of tensor products and compositions involving permutations and the cobordisms $\bar$, $\tp{1,2}$, and $\tp{11,12}$, meaning one is of a given cobordism type if and only if the other is.

Let $M_\cF\subset\NN_1$ be the set of numbers $m>0$ such that $\cF$ contains a connected cobordism with $m$ boundary circles, or equivalently, such that it contains the unique connected cobordism of genus $0$ with no upper and $m$ lower boundary circles. The above arguments yield that $M_\cF$ determines $\cF$. As by definition, $\bar\in\cF$, we always get $2\in M_\cF$.

Assume $m\in M_\cF$, for $m\ge3$. Then $\cF$ contains the unique connected cobordism $C_m$ of genus $0$ with no upper and $m$ lower boundary circles. As
$$
(\tp{1,2} \bar \dots\bar) C_m ,
$$
is a connected cobordism with $m-2$ boundary circles, a connected cobordism with either one or two boundary circles, depending on the parity of $m$, must be in $\cF$, too. 

Assume $m, m'\in M_\cF$ and $m+m'>2$, then $\cF$ contains
$$
(\underbrace{\bar\dots\bar}_{m-1}\tp{1,2}\underbrace{\bar\dots\bar}_{m'-1})(C_m\o C_{m'}) ,
$$
a connected cobordism with $m+m'-2$ boundary circles, so $m+m'-2\in M_\cF$.

Taken together, this means that if $m\in M_\cF$ for some odd $m\ge3$, then $M_\cF=\NN_1$, and if $m\in M_\cF$ for some even $m\ge4$, then $M_\cF\supset 2\NN_1$. It follows that the subsets of $\NN_1$ satisfying the above closure properties are: $\NN_1$, $2\NN_1$, $\{1,2\}$, $\{2\}$. These subsets are realized by the asserted cobordism types.
\end{proof}

\begin{definition} \label{def:FCob}
For any Frobenius algebra datum $(\alpha,u)$ and any (rigid \slash{} symmetric) cobordism type $\cF$, let $\FCob_{\alpha,u}$ be the (rigid \slash{} symmetric) pseudo-abelian monoidal subcategory of $\Cob_{\alpha,u}$ corresponding to the cobordisms in $\cF$, in the following way. Let $\cC\subset\Cb$ be the (rigid \slash{} symmetric) monoidal subcategory of $\Cb$ (as in \Cref{rem:Cb}) defined by $\cF$. Let $\kk\cC\subset\kk\Cb$ be the $\kk$-linear monoidal subcategory obtained by passing to $\kk$-linear categories, i.e., to categories with the same objects but morphisms given by the $\kk$-vector spaces spanned by the hom-sets of the original categories, with all structures extended linearly. Let $\FCob'_{\alpha,u}$ be the \emph{$2$-image} (see \Cref{definition:2image}) of $\kk\cC$ under the linear monoidal functor
$$
\kk\Cb \to \kk\Cb / \cI ,
$$
where $\cI$ is the tensor ideal associated to the Frobenius algebra datum $(\alpha,u)$ as in \Cref{bg:Cob}. Let $\FCob_{\alpha,u}$ be the pseudo-abelian completion of $\FCob'_{\alpha,u}$, with the structure of a pseudo-abelian $\kk$-linear monoidal category inherited from $\Cob_{\alpha,u}$.
\end{definition}

Then $\FCob_{\alpha,u}$ is rigid \slash{} symmetric if $\cF$ is. This implies $\FCob_{\alpha,u}$ is a pseudo-tensor category in the sense of \Cref{bg:pseudo} if $\cF$ is rigid.

\begin{lemma} \label{lem:functor-D-type} For any (symmetric) cobordism type $\cF$, the functor $D$ from \Cref{lem:functor-D} restricts to a faithful dominant $\kk$-linear (symmetric) monoidal functor
$$
\FCob_{\alpha^{(1)}+\alpha^{(2)}, u^{(1)}\vee u^{(2)}}
\to
\FCob_{\alpha^{(1)},u^{(1)}}\boxtimes \FCob_{\alpha^{(2)},u^{(2)}}.
$$
If $\cF$ is symmetric, $D$ is full if and only if $u^{(1)}$ and $u^{(2)}$ are coprime.
\end{lemma}

\begin{proof} This follows directly from \Cref{lem:explicit-D} using the closure properties of $\cF$. The assumed compatibility between the parameters ensures that the functor is well-defined, i.e., respects the relations. Moreover,
$D$ is dominant as $D([1])\cong [1]\boxtimes[0]\oplus[0]\boxtimes[1]$.
Faithfulness follows from \Cref{lem:functor-D}.

If the polynomials are coprime, the inverse functor in the proof of \Cref{prop:tensor-product-decomposition} gives fullness. Conversely, a preimage of the projection of $D([1])$ onto $[1]\boxtimes[0]$ would be given, modulo diagrams factoring through $[0]$, by a polynomial $p(\phi)$ with $p\equiv1\pmod{u^{(1)}}$ and $p\equiv0\pmod{u^{(2)}}$, forcing $u^{(1)}$ and $u^{(2)}$ to be coprime.
\end{proof}

By abuse of notation, we will also denote the restricted functors from \Cref{lem:functor-D-type} by $D$. 

In certain cases, the functors are even equivalences, which can be used to reduce the study of cobordism categories to the case where the polynomial in the Frobenius algebra datum is a prime power. 

\begin{proposition} \label{prop:tensor-product-decomposition} Let $\cF$ be a (symmetric) cobordism type. Assume $u,v,w\in\kk[x]$ are monic polynomials such that $u=vw$ and $v,w$ are coprime. Then for any Frobenius algebra datum $(\alpha,u)$, there are Frobenius algebra data $(\beta,v)$ and $(\gamma,w)$ such that $\alpha=\beta+\gamma$ and the functor $D$ as in \Cref{lem:functor-D} is faithful. If $\cF$ is symmetric the functor gives an equivalence of linear (symmetric) monoidal categories
$$
\FCob_{\alpha,u} \simeq \FCob_{\beta,v} \boxtimes \FCob_{\gamma,w} .
$$
\end{proposition}

\begin{proof} Let $(A,\eta,\mu,\varepsilon,\Delta)$ be the canonical Frobenius algebra with underlying object $A=[1]$ in $\Cob_{\alpha,u}$. Pick $v',w'\in\kk[x]$ such that
$$
vv'+ww'=1 .
$$
Let $\phi$ be the cylinder of genus $1$. Set $e_1:=(ww')(\phi)$ and $e_2:=(vv')(\phi)$ in $\Cob_{\alpha,u}([1],[1])$. Then $e_1,e_2$ are orthogonal idempotents such that $e_1+e_2=\id_{[1]}$ in $\Cob_{\alpha,u}$.

We compute
$$
\mu([1]\o \phi) = \mu(\phi\o[1]) = \phi\mu ,\quad
([1]\o \phi)\Delta = (\phi\o[1])\Delta = \Delta\phi ,
$$
where all morphisms are given by pant-shaped cobordisms of genus $1$. This implies that $e_1,e_2$ are morphisms of non-unital associative algebras and non-counital coalgebras of the form $A\to A$ in $\Cob_{\alpha,u}$, e.g.,
$$
\mu (e_i\o e_i) = e_i^2 \mu = e_i \mu
\quad\text{for all }i=1,2 .
$$
Hence, the respective direct summands $A_i$ of $A$ are commutative Frobenius algebras with the suitable co-/restricted structural morphisms of $A$. It also follows that
$$
(e_i\phi e_i)^k =(\phi e_i)^k = \phi^k e_i \quad\text{in }\End(A_i),\quad\text{for all }i=1,2, k\ge0,
$$
which implies that $v(e_1 \phi e_1)=0=w(e_2 \phi e_2)$. It can then be checked that $(\beta,v)$ and $(\gamma,w)$, with the unique $\beta$ and $\gamma$ determined by the Frobenius algebras $A_1$ and $A_2$, respectively, are indeed Frobenius algebra data, and there is the following pair of inverse isomorphisms of Frobenius algebras
$$
A\xrightarrow{(e_1,e_2)} A_1\oplus A_2,\quad
A_1\oplus A_2\xrightarrow{(e_1,e_2)} A ,
$$ 
which implies that $\beta+\gamma=\alpha$.

Now the universal property of the cobordism categories and of the tensor product category imply that there is a unique linear symmetric monoidal functor 
$$
G\: \Cob_{\beta,v}\boxtimes\Cob_{\gamma,w} \to \Cob_{\alpha,u}
$$
sending $[1]\boxtimes[0]\mapsto A_1$ and $[0]\boxtimes[1]\mapsto A_2$. The functor $D$ from \Cref{lem:functor-D},
$$
D\: \Cob_{\alpha,u} \to \Cob_{\beta,v}\boxtimes\Cob_{\gamma,w},
$$
sends $A\mapsto ([1]\boxtimes[0]) \oplus ([0]\boxtimes[1])$. It can be verified that $GD$ sends the Frobenius algebra $A$ to $A_1\oplus A_2\cong A$, and that $DG$ sends each of the Frobenius algebras $[1]\boxtimes[0]$ and $[0]\boxtimes[1]$ to itself. Hence, $GD\cong\Id$ and $DG\cong\Id$. 

By \Cref{lem:functor-D-type}, $D$ restricts to any cobordism type $\cF$, and this restriction is faithful since $D$ is faithful on the full cobordism categories.

If $\cF$ is symmetric, i.e., $\FCob_{\alpha',u'}$ contains arbitrary permutations for all Frobenius algebra data $(\alpha',u')$, it follows that $G$ can be restricted suitably, giving functors
$$
G\: \FCob_{\beta,v}\boxtimes\FCob_{\gamma,w} \to \FCob_{\alpha,u}
 , \quad
 D\: \FCob_{\alpha,u} \to \FCob_{\beta,v}\boxtimes\FCob_{\gamma,w} ,
$$
and, as also the described inverse isomorphisms $A\cong A_1\oplus A_2$ lie in the subcategories specified by $\cF$, the isomorphisms $DG\cong\Id$ and $GD\cong\Id$ can be restricted to isomorphisms for the restricted functors. 
\end{proof}

\begin{corollary} \label{cor:factorization} 
For any symmetric cobordism type $\cF$ and any Frobenius algebra datum $(\alpha,u)$, form the prime factorization $u=\prod_i u_i^{m_i}$ with distinct monic prime polynomials $(u_i)_i$ and multiplicities $(m_i)_i$, then there are Frobenius algebra data $(\alpha^{(i)},u_i^{m_i})$ such that
$$
\FCob_{\alpha,u} \simeq \boxtimes_i\,  \FCob_{\alpha^{(i)},u_i^{m_i}}
$$
as linear symmetric monoidal categories.
\end{corollary}

When $\cF$ consists of all cobordisms, a similar result was obtained in \cite{KOK}*{Proposition 2.14, Remark 2.15}.

\subsection{Abelian realizations} The following result on abelian realizations of the generalized cobordism categories considered here is obtained using the techniques of \cite{KOK}*{Theorem~3.7}.

\begin{proposition} \label{cor:abelian-realiziation} Assume $\kk$ is algebraically closed. For any rigid symmetric cobordism type $\cF$ and any Frobenius algebra datum $(\alpha,u)$ with non-constant $u$, form the prime factorization $u=\prod_i u_i^{m_i}$ with distinct monic prime polynomials $(u_i)_i$ and multiplicities $(m_i)_i$. Then $\FCob_{\alpha,u}$ admits a linear symmetric monoidal functor to a non-zero abelian linear rigid symmetric monoidal category if and only if for all $i$,
\begin{itemize}
\item $\alpha^{(i)}_k=z^{k-1} \alpha^{(i)}_1$ for all $k\geq2$, where $z$ is the unique root of $u_i$,
\item $z=0$ or $\alpha^{(i)}_1=z\alpha^{(i)}_0$,
\item and $\alpha_1^{(i)}\in\F_p$ if $p=\chark(\kk)>0$.
\end{itemize} 
\end{proposition}

\begin{proof}
Assume $\FCob_{\alpha,u}$ admits a linear symmetric monoidal functor to a non-zero abelian linear rigid symmetric monoidal category.
Using \Cref{cor:factorization} and the natural functors $\cD:=\FCob_{\alpha^{(i)},u_i^{m_i}}\to \boxtimes_j \FCob_{\alpha^{(j)},u_j^{m_j}}$, for any $i$, we obtain linear symmetric monoidal functors from $\cD$ to a non-zero abelian linear rigid symmetric monoidal category. Such functors preserve the canonical pivotal structures. Hence, by \Cref{lem:semisimplification}(a), nilpotent endomorphisms in $\cD$ have trace $0$. As $\kk$ is algebraically closed and $u_i$ is a monic prime polynomial, it is linear with a unique root $z\in\kk$ and $\phi-z\in\End_\cD([1])$ is nilpotent, where $\phi$ is the cylinder of genus $1$. Hence, $(\phi-z)\phi^k$ is nilpotent for all $k\ge0$. This forces
$$
0 = \tr(\phi^{k+1}-z\phi^k) = \alpha^{(i)}_{k+2} - z \alpha^{(i)}_{k+1}.
$$
In positive characteristic, as $\alpha_1^{(i)}$ is the dimension of an object, it has to lie in the prime field by the argument of \cite{EHO}*{Lemma~2.2} applied to $\cD$, establishing the ``only if''-part.

Note that for $z\neq0$, the first condition and the recurrence for $u_i(x)^{m_i}=(x-z)^d$, where $d=m_i\ge1$, imply
$$
0 = \sum_{k=0}^d \binom{d}{k} (-z)^{d-k} \alpha_k^{(i)}
\quad\Rightarrow\quad
\alpha_0^{(i)} = -(-z)^{-d} \sum_{k=1}^d \binom{d}{k} (-1)^{d-k} z^{d-1} \alpha_1^{(i)}=z^{-1} \alpha_1^{(i)} .
$$

For the ``if''-part, it suffices to consider $\cF=\cS$, as we have a linear symmetric monoidal inclusion functor $\FCob_{\alpha,u}\to\Cob_{\alpha,u}$. Using the equivalence from \Cref{cor:factorization}, we may assume that $u$ is a power of a monic prime polynomial. Let us write $u(x)=(x-z)^d$ with $z\in\kk$ and $d\ge1$. If $d\ge2$, then the conditions on the Frobenius algebra datum $(\alpha,u)$ formulated above imply that $\Cob_{\alpha,u}$ has $\Cob_{\alpha,v}$ as a quotient, where $v=x^2$ if $z=0$ and $v=x-z$ otherwise. Hence we may assume $u$ is linear or $u=x^2$.

In these cases, linear symmetric monoidal functors as required are constructed in \cite{KOK}*{Proof of Theorem~3.6} to
\begin{itemize}
\item the semisimplification of $\cO_t=\underline{\operatorname{Rep}}(O_t)$ if $p=0$ and $z=0$,
\item the semisimplification of $\cS_t=\underline{\operatorname{Rep}}(S_t)$ if $p=0$ and $z\neq0$,
\item $\Vect$ if $p>0$.
\end{itemize}
These target categories are hom-finite finite length categories. Since $\kk$ is algebraically closed, their Deligne tensor product is a non-zero abelian symmetric rigid monoidal category by \cite{CEOP}*{Section~6.1.1}. This yields an abelian target category as desired. 
\end{proof}

\begin{remark}  Note that $\FCob_{\alpha,u}$ has a pivotal structure for any rigid cobordism type $\cF$, and a version of \Cref{lem:semisimplification}(a) is available for pivotal categories. Hence, in characteristic $0$, a suitable version of \Cref{cor:abelian-realiziation} can be obtained for linear pivotal monoidal functors from $\FCob_{\alpha,u}$ to abelian categories, for any rigid cobordism type $\cF$.
\end{remark}

\begin{corollary} \label{cor:realization-normal-forms} Assume $\kk$ is algebraically closed, $\cF$ is a rigid symmetric cobordism type, and $(\alpha,u)$ is a Frobenius algebra datum. The following are equivalent:

(a) $\FCob_{\alpha,u}$ admits a linear symmetric monoidal functor to a non-zero abelian linear rigid symmetric monoidal category.

(b) $\FCob_{\alpha,u}$ is equivalent, as a linear symmetric monoidal category, to a finite tensor product of categories of the form
$$
\FCob_{(t,t,\dots),(x-1)^n}, \qquad
\FCob_{(s,t,0,\dots),x^n},
$$
where $n\ge1$ and $s,t\in\kk$, with $t=0$ in the second family when $n=1$, and $t\in\F_p$ when $p=\chark(\kk)>0$.
\end{corollary}

\begin{proof}
This follows directly from \Cref{cor:abelian-realiziation} and \Cref{cor:factorization} upon noting that
$$
 \FCob_{(a^{-1}t,t,at,a^2t,\dots),(x-a)^n} \simeq \FCob_{(t,t,\dots),(x-1)^n}
 \quad\tforall a\in\kk^\times .
$$
For any commutative Frobenius algebra $(A,\eta,\mu,\varepsilon,\Delta)$ with Frobenius algebra datum $(\alpha,u)$ and for any $r\in\kk^\times$, the data $(A,r\eta,r^{-1}\mu,\varepsilon,\Delta)$ define a commutative Frobenius algebra with Frobenius algebra datum $(\beta, v)$, where
$$
\beta_i = r^{1-i} \alpha_i \quad\text{and}\quad
v(x) = r^{-\deg u} u(r x).
$$
Hence, applying the inverse rescaling to the canonical Frobenius algebra in $\Cob_{\beta,v}$ gives a linear symmetric monoidal functor $\Cob_{\alpha,u}\to\Cob_{\beta,v}$ that is given by a non-zero re-scaling on any cobordism whose components have genus less than $\deg u$, as this is true for the structural morphisms of the canonical Frobenius algebra. This means the above functor restricts to a fully faithful linear monoidal functor $\FCob_{\alpha,u}\to\FCob_{\beta,v}$, for any $\cF$. The resulting functor is essentially surjective, as any object in the target category is a direct summand in an object that is an image under the functor (using \Cref{lem:dominant_full_implies_ess_surjective}). Hence, it is an equivalence. Taking $r=a$ gives the displayed equivalence.
\end{proof}

\begin{lemma} \label{lem:equivalences} Let $(\alpha,u)$ be a Frobenius algebra datum.

(a) If $\cF\in\{\cH,\cO\}$, then
\begin{align*}
\FCob_{(s,0,\dots),x}&\simeq\FCob_{(0,0,\dots),x},\\
\FCob_{(s,t,0,\dots),x^2}&\simeq\FCob_{(0,t,0,\dots),x^2}
\end{align*}
for all $s,t\in\kk$.

(b) If $u$ is linear, then $\OCob_{\alpha,u}\simeq\cO_{\alpha_1}$.

(c) If $u$ is linear and $\alpha_0=0$, then $\OpCob_{\alpha,u}\simeq\cO'_0\simeq\OpCob_{(0,0,\dots),x}$.

(d) If $u$ is linear and $\alpha_0\neq0$, then $\OpCob_{\alpha,u}\simeq\cO_{\alpha_1-1}$.
\end{lemma}

\begin{proof}
(a) follows as no closed components of genus $0$ can arise when gluing two cobordisms of types $\cH$ or $\cO$, respectively.

(b, c) Write $u(x)=x-t$ for $t\in\kk$, then $\alpha_0 t=\alpha_1$. Now note that under the assumptions, in $\OCob_{\alpha,u}$ or $\OpCob_{\alpha,u}$, all hom-spaces have bases given by cobordisms of total genus $0$, as the linear handle relation allows us to reduce any cobordism of positive total genus to such a cobordism. Now observe that when gluing two cobordisms of total genus $0$ of type $\cO$ the only closed components that can arise are of genus $1$, while for type $\cO'$ we can get genus $0$ or $1$. Also, for both types, the only components of non-zero genus that can arise are closed components of genus $1$ (no ``proper'' handles can be created), which are evaluated to $\alpha_1$. This implies the assertions.

(d) Set $e':=\alpha_0^{-1} \tp{1,0,11}\in\End([1])$ in the category $\OpCob_{\alpha,u}$. Then $e'$ is an idempotent, so $e:=1-e'$ is one, as well. We can check that
$$
X:=\im(e), \quad
\coev_X:=(e\o e)\tp{11,12}, \quad
\ev_X:=\tp{1,2} (e\o e)
$$
define the structure of a self-dual object of dimension $\alpha_1-1$, whose (co)evaluation maps absorb the braiding. Hence, by the universal property of the Brauer category \cite{Cou-monab}*{Lemma~1.4.6}, there is a linear symmetric monoidal functor $\cO_{\alpha_1-1}\to\OpCob_{\alpha,u}$ sending $[1]\mapsto X$ and $f\mapsto e^{\o b} f e^{\o a}$ for all $a,b\ge0$, $f\in\cO_{\alpha_1-1}([a],[b])$. This functor is faithful, as any Brauer diagram is sent to the same Brauer diagram up to a linear combination of diagrams with more components. The functor is full, as for any partial Brauer diagram $g$ that is not a Brauer diagram, $g$ has at least one stub (a singleton component), and
$$
g(\id\o e\o \id) = 0
\quad\text{ or }\quad
(\id\o e\o \id)g = 0
$$
for any composition in which $e$ is adjacent to a stub. Since $\im(e')\cong\one$, we have $[1]\cong X\oplus\one$, so the functor is dominant. The functor is essentially surjective, as it is full and $\OpCob_{\alpha,u}$ is the pseudo-abelian completion of its subcategory on objects of the form $[a]$ for $a\ge0$ (\Cref{lem:dominant_full_implies_ess_surjective}).
\end{proof}

\begin{remark} \label{rem:frobenius-brauer} Assume $\chark(\kk)=0$. Comparing the definitions, we see that for all $t\in\kk$, $\OCob_{(0,t,0,\dots),x^2}$ is equivalent to the additive and idempotent completion of the Frobenius Brauer category in the sense of \cite{SSS}*{Definition~9.1} or \cite{SS}*{Definition~3.1}, for the Frobenius algebra of dual numbers $A:=\kk[\epsilon]/(\epsilon^2)$ with identity involution, with trace defined by $\tr(x+y\epsilon)=y$, and with specialization parameter $t/2$.
Under this equivalence, the cylinder of genus $1$ corresponds to a token labelled by $\epsilon$. The specialization parameter is $t/2$ because the bubble relation uses the trace of multiplication on $A$, which sends $x+y\epsilon\mapsto2x$, by \cite{SSS}*{Equations~(3.10), (9.3)}.
In particular, if $t=2(m-2n)$ for $m,n\ge0$, then there is a linear symmetric monoidal functor $\OCob_{(0,t,0,\dots),x^2}\to\Rep\OSp(A^{m|2n})$, where $\OSp(A^{m|2n})$ is the orthosymplectic supergroup of the standard $A$-valued form on $A^{m|2n}$, sending $[1]$ to $A^{m|2n}$ by \cite{SSS}*{Theorem~10.1}.
\end{remark}

\begin{lemma} \label{no-go-abenv} Assume $\cF$ is a rigid symmetric cobordism type, $(\alpha,u)$ is a Frobenius algebra datum such that $\FCob_{\alpha,u}$ has an abelian envelope with the quotient property. Then $u$ is a product of distinct monic irreducible polynomials. 
\end{lemma}

\begin{proof} We will show that for any Frobenius algebra datum $(\alpha,u)$ such that $u$ has a repeated irreducible factor, $\cC:=\FCob_{\alpha,u}$ cannot have an abelian envelope with the quotient property. To see this, by \cite{CEOP}*{Corollary~2.4.6}, it suffices to find a morphism $f\:X\to Y$ in $\cC$ such that for all $U\in\cC$, $\nu\:\one\to U$, $g\:Y\to U\o X$ with $\nu\neq0$,\footnote{The assumption $\nu\neq0$ is explicit in the cited corollary, but seems to be missing in the formulation of \cite{CEOP}*{Theorem~3.2.3}.}
$$
\nu\o f \neq (U\o f) g f .
$$
Note that, if this holds for all $U\in\cC$, then it also holds for all objects in the abelian envelope by the assumed quotient property, which ensures that any object of the abelian envelope is a subobject in one from $\cC$. 
In our situation, it even suffices to consider $U=[m]$, for $m\ge0$, as any object in $\cC$ is a direct sum of objects that are direct summands of objects of this form.

Let $w=w(x)$ be a polynomial such that in $\kk[x]/(u(x))$, $\ol w\neq0$ and $\ol{w}^2 = 0$. This exists by our assumption on $u$. Set $X:=Y:=[1]$, $f:=w(\phi)$, where $\phi$ is the cylinder of genus $1$. We want to show
$$
\nu\o f \neq ([m]\o f) g f
$$
for any $g\in\Hom([1],[m+1])$ and $0\neq\nu\in\Hom([0],[m])$. Indeed, assume $g$ is a cobordism in which the upper boundary circle is connected to the last lower boundary circle, then $([m]\o f) g f$ factors via $w(\phi)^2=0$. So $([m]\o f) g f$ for a general morphism as above is a linear combination of cobordisms in which the last upper and lower circles are not connected. In particular, this cannot be $\nu\o f$.
\end{proof}

\begin{lemma} \label{lem:nogo-special-cases} The category $\HCob_{(0,0,\dots),x}$ does not have an abelian envelope with the quotient property.
\end{lemma}

\begin{proof} This can be shown using the same ideas as in \Cref{no-go-abenv}, now using $f=\tp{2,1,11,12}\in\End([2])$. Consider $m\ge0$, $g\in\Hom([2],[m+2])$, $0\neq\nu\in\Hom([0],[m])$. Let $S\subset\Hom([2],[m+2])$ be the subspace spanned by those cobordisms in which the last upper boundary circle is connected to at least one of the first $m$ lower boundary circles. We claim that $([m]\o f)gf\in S$. Indeed, it suffices to show that $([m]\o f)g'f\in S$ for any (morphism given by a) cobordism $g'$ in $\Hom([2],[m+2])$. Assume one of the two upper boundary circles in $g'$ is connected to one of the first $m$ lower boundary circles, then $([m]\o f)g'f\in S$. If not, then these two upper boundary circles in $g'$ are connected to each other, or to one of the two last lower boundary circles in $g'$ each. In both cases, $([m]\o f)g'f=0\in S$. This shows the claim. The claim implies the assertion, as $\nu\o f\not\in S$.
\end{proof}
    
\section{Restriction functors}  \label{sec:restriction}

\subsection{Restriction} Next, we will use the functors $D$ and the cobordism types, both as discussed in \Cref{sec:diagonal}, to define restriction-type functors and to derive criteria for the existence of adjoint induction-type functors. 
Assume
\begin{itemize}
\item $(\alpha,u)$ and $(\beta,u)$ are Frobenius algebra data, 
\item $\cF$ is a cobordism type in the sense of \Cref{def:type}, and 
\item $F\:\FCob_{\beta,u}\to\cD$ is a $\kk$-linear monoidal functor to a pseudo-abelian $\kk$-linear monoidal category $\cD$.
\end{itemize}

The assumptions in particular imply that $(\alpha+\beta,u)$ is a Frobenius algebra datum.

\begin{definition} \label{def:restriction-functor} 
For the above data, we define the functor $\Res$ as the composition 
$$
\Res:=\Res_{\cF,\alpha,\beta,u,F}:= \Big(
\FCob_{\alpha+\beta, u}
\xrightarrow{D}
\FCob_{\alpha,u}\boxtimes\FCob_{\beta,u}
\xrightarrow{\Id\boxtimes F}
\FCob_{\alpha,u}\boxtimes\cD \Big).
$$
\end{definition}

\begin{remark} \label{rem:restriction-properties} Note that $\Res$ is faithful whenever $\cD\neq0$, dominant if $F$ is, and symmetric if $F$ and $\cF$ are. For faithfulness, after evaluating closed components in the source, the matrix component with all boundary circles in the first factor identifies, on diagram bases, with $f\mapsto f\boxtimes\id_\one$.
\end{remark}

As $D([n])\cong\bigoplus_{I\sqcup J=\ol n} [\#I]\boxtimes[\#J]$, we have a decomposition 
$$
\Res([n]) \cong \bigoplus_{I\sqcup J=\ol n} [\#I]\boxtimes F([\#J])
$$
for all $n\ge0$. Let us still denote by $\iota_{I,J}$ and $\pi_{I,J}$ the structural injections and projections of this direct sum decomposition, see~\eqref{eq:pi-iotas}.

\begin{definition} \label{def:F-plus-infty} For any cobordism type $\cF$ in the sense of \Cref{def:type}, let $\cF_+\text{-}\Cob_{\alpha,u}$ be the pseudo-abelian completion of the $\kk$-linear monoidal subcategory of $\FCob_{\alpha,u}$ with objects $[n]$, $n\ge0$, and morphisms spanned by cobordisms in $\cF$ with no upper or closed components (i.e., cobordisms such that every component has a lower boundary circle). Similarly, define $\cF_-\text{-}\Cob_{\alpha,u}$ using cobordisms with no lower or closed components (i.e., cobordisms such that every component has an upper boundary circle).
\end{definition}

\begin{remark} \label{rem:subcat-infty} 
The subcategories $\cF_+\text{-}\Cob_{\alpha,u}$ and $\cF_-\text{-}\Cob_{\alpha,u}$ of $\FCob_{\alpha,u}$ do not depend on $\alpha$ any longer, as no closed components can arise in the composition of morphisms in these subcategories. In other words, if $(\alpha,u)$ and $(\beta,u)$ are Frobenius data, then $\cF_+\text{-}\Cob_{\alpha,u} \simeq \cF_+\text{-}\Cob_{\beta,u}$ and $\cF_-\text{-}\Cob_{\alpha,u} \simeq \cF_-\text{-}\Cob_{\beta,u}$.
\end{remark}

\begin{definition} \label{def:Cob-plus-infty}
Since the subcategories $\cF_+\text{-}\Cob_{\alpha,u}$ and $\cF_-\text{-}\Cob_{\alpha,u}$ do not depend on $\alpha$, we also denote them by $\FCob_u^+$ and $\FCob_u^-$, respectively.
\end{definition}

Note that $[n]$ is an object and $\id_{[n]}$ is an idempotent in $\FCob^+_u$ and $\FCob^-_u$ for any cobordism type $\cF$ and any $n\ge0$, independent of $\cF$ and $u$.

\begin{lemma} \label{lem:trafo-pi-prime} In the situation of \Cref{def:restriction-functor}, there is a natural transformation $\pi'$ as in the diagram
$$
\begin{tikzcd}[column sep=2cm]
\FCob^+_u 
    \ar[d,rightarrow]
    \ar[r,"F"]
& \cD \ar[d,hookrightarrow,"\one\boxtimes(-)"]
\\
\FCob_{\alpha+\beta, u}
    \ar[r,"\Res"]
    \ar[ru,Rightarrow,"\pi'",shorten <=30pt,shorten >=30pt]
& \FCob_{\alpha,u}\boxtimes\cD
\end{tikzcd}
$$
determined by $\pi'_{[n]}=\pi_{\emptyset,\ol n}$ for all $n\ge0$.
\end{lemma}

\begin{proof} Let $f$ be a cobordism without upper or closed components, with $n$ upper and $n'$ lower boundary circles. Then using \Cref{lem:explicit-D}, we compute
$$
\pi_{\emptyset,\ol{n'}} \Res(f) = ([0]\boxtimes F(f)) \pi_{\emptyset,\ol n} .
$$
This implies that $\pi'$ as asserted exists, with $\pi'_{\im(e)}=\pi_{\emptyset,\ol n} \Res(e)=([0]\boxtimes F(e))\pi_{\emptyset,\ol n}$ for all $n\ge0$ and for all idempotent endomorphisms $e$ of $[n]$ in $\FCob^+_u$.
\end{proof}

\begin{remark} One can similarly show that there is a natural transformation $\iota'\colon\one\boxtimes F(-)\Rightarrow\Res$, where the functors are restricted to $\FCob^-_u$. Or one could define $\FCob^0_u$ using cobordisms without upper, lower or closed components, then both $\pi'$ and $\iota'$ exist on $\FCob^0_u$, and $\pi'\iota'$ is the identity transformation.
\end{remark}

\subsection{Induction} \label{sec:induction}

We now come to induction functors, which are adjoints of the restriction functors we defined previously.

\begin{definition} \label{def:typeed-cob} For all $M\in\NN_0\cup\{\infty\}$, let $\FCob_{\alpha,u}^{\le M}$ be the pseudo-abelian full subcategory of $\FCob_{\alpha,u}$ generated by the objects $\{[m]: m \in\NN_0, m\le M\}$, and similarly, let $(\FCob^+_u)^{\le M}$ be the pseudo-abelian full subcategory of $\FCob^+_u$ generated by the objects $\{[m]: m \in\NN_0, m\le M\}$.
For the associated graded categories below, set $\FCob_{\alpha,u}^{\le-1}=\{0\}$.
\end{definition}

The following abstract argument will be our source of induction functors. We fix for the rest of this subsection $\cF,\alpha,\beta,u,F$ as in \Cref{def:restriction-functor}.

\begin{lemma} \label{lem:for-main-tool} Assume $\cF$ is symmetric. For $M\in\NN_0\cup\{\infty\}$, assume the functor $\cD(F(-),\one)|_{(\FCob^+_u)^{\le M}}$ is representable by an object $X\in(\FCob_u^+)^{\le M}$. Then the functor
$$
(\FCob_{\alpha,u}\boxtimes\cD)(\Res(-), \one)|_{\FCob_{\alpha+\beta,u}^{\le M}}
$$
is representable by $X$, as well.
\end{lemma}

\begin{proof} 
By our assumptions, there is a $p\in\cD(F(X),\one)$ such that for all $m\le M$,
$$ 
\psi := pF(-)\: \FCob^+_u ([m],X) \to \cD(F([m]),\one) 
$$
is bijective. 
It suffices to show that for each $0\le m\le M$, the linear map
$$
\gamma:= (\one\boxtimes p) \pi'_X \Res(-) \: \FCob_{\alpha+\beta,u}([m], X)
\to (\FCob_{\alpha,u}\boxtimes\cD)(\Res([m]), \one)
$$
is bijective. 

For any cobordism $f$, let $\deg(f)\in\NN_0$ be the number of upper components, that is, components with an upper but no lower boundary circle. Using this degree, we define a filtration on the hom-spaces in any category of the form $\FCob_{\alpha',u'}$. In other words, a morphism lies in the $k$-th filtered subspace, for $k\ge0$, if it can be expressed as a linear combination involving only cobordisms with at most $k$ upper components.\footnote{In particular, $\deg(f)$ does not depend on the closed components of $f$.} This also defines a filtration on all hom-spaces of $\FCob_{\alpha,u}\boxtimes\cD$, where the hom-spaces in $\cD$ do not contribute to the filtered degree.

We claim that $\gamma$ is a filtered linear map. To see this, note that for any cobordism $f$, by \Cref{eq:explicit-D}, $\pi'_X \Res(f)$ is a morphism from a direct sum of objects, each component of which is a linear combination $\sum_i g_i\boxtimes h_i$, where $g_i$ are cobordisms with no lower components and at most $\deg(f)$ upper components, and $h_i$ are morphisms in $\cD$.

As $\gamma$ is filtered, it suffices to show that its associated graded linear map is bijective. Pick a finite direct sum $Z=\bigoplus_i [n_i]$, with $n_i\ge0$ and an idempotent $e\in\End_{\FCob^+_u}(Z)$ such that $\im(e)\cong X$. Using this isomorphism, we may assume $X=\im(e)$.
Consider a cobordism $f\in\cF_{m,n_i}$ with no closed components, viewed as a morphism $[m]\to Z$ via the direct sum inclusion. Let $f=f_1\sqcup f_2$ be the unique decomposition in which $f_1$ contains exactly all upper components of $f$. Among all decompositions, this is the only one for which the first factor has degree $\deg f$ and no lower boundary circles. Hence, viewing $f_2$ as a morphism to $Z$ in the same way, we compute
$$
\gr(\gamma)(e f) = f_1\boxtimes p F(e f_2) = f_1\boxtimes\psi(e f_2) .
$$
As $\cF$ is symmetric, arbitrary pairs $f_1,f_2$ as above can be combined according to any prescribed partition $\ol m=I\sqcup J$ of the upper boundary circles. Collecting all upper components is inverse to this combining on cobordism bases, giving a direct sum decomposition that commutes with $e$, since post-composition by morphisms in $\FCob_u^+$ preserves upper components. Under this decomposition, $\gr(\gamma)$ is the direct sum of the maps $\id\otimes\psi$. Now the assumptions on $\psi$ imply that $\gr(\gamma)$ is bijective, as desired.
\end{proof}

\begin{proposition} \label{prop:main-tool}  Assume $\cF$ is rigid and symmetric, $F$ is dominant, and $\cD(F(-),\one)|_{\FCob_u^+}$ is representable by an object $X\in\FCob_u^+$. Then $\Res$ admits a right adjoint functor sending $\one\mapsto X$ and a left adjoint functor sending $\one\mapsto X^*$.
\end{proposition}

\begin{proof} From \Cref{lem:for-main-tool} with $M=\infty$, we get that
$$
(\FCob_{\alpha,u}\boxtimes\cD)(\Res(-), \one)|_{\FCob_{\alpha+\beta,u}}
$$
is representable by $X$. Now the assertion follows from \cite{AbEnv1}*{Corollary~5.5}.
\end{proof}

\begin{proposition} \label{prop:main-tool-ind} Assume $\cF$ is rigid and symmetric, $F$ is dominant, and $\cD(F(-),\one)|_{(\FCob_u^+)^{\le M}}$ is representable by an object $X_M\in (\FCob_u^+)^{\le M}$, for all $M\ge0$.
Then there is a diagram
$$
X_0 \to X_1 \to \dots
$$
in $\FCob_{\alpha+\beta,u}$ such that $\Ind(\Res)$ admits a right adjoint functor sending $\one\mapsto\colim_M (X_M)$.
\end{proposition}

\begin{proof}
This follows from \Cref{lem:for-main-tool} using \cite{AbEnv1}*{Lemma~5.8}.
\end{proof}

\begin{remark} Note that these criteria for the existence of adjoints are independent from $\alpha$, i.e., the induction functors exist for all $\alpha$ such that $(\alpha,u)$ is a Frobenius algebra datum, under the above conditions.
\end{remark}

\begin{lemma} Assume $F\:\FCob^+_u\to\cD$ is a linear functor. Set $X:=[0]\oplus[1]\oplus\dots\oplus[M]$, an object in $(\FCob_u^+)^{\le M}$, for all $M\ge0$. Then $\cD(F(-),\one)|_{(\FCob^+_u)^{\le M}}$ is representable under any of the following conditions:

(a) $\cD(F(X),\one)$ is finitely generated projective as a right $\End(X)$-module.

(b) $\cD$ is hom-finite and semisimple, and $\End(F(X))$ is projective as a right $\End(X)$-module.
\end{lemma}

\begin{proof}
(a) is a reformulation of representability: as $\cA:=(\FCob^+_u)^{\le M}$ is a hom-finite Krull--Schmidt category and $X$ contains any indecomposable object of $\cA$ as a direct summand, $\cA$ is equivalent to the category of finitely generated projective right $\End(X)$-modules, which is naturally a subcategory of the (presheaf) category of linear functors from $\cA^{op}$ to all $\kk$-vector spaces, which is equivalent to the category of right $\End(X)$-modules. Its representable functors correspond to the finitely generated projective modules.

(b) If $\cD$ is semisimple, then $\End(F(X))$ is semisimple, so in particular, the right module $\cD(F(X),\one)$ is projective. If $\End(F(X))$ is projective as a right $\End(X)$-module, then $\cD(F(X),\one)$ is projective as a right $\End(X)$-module, which is (a).

\end{proof}

\section{Semisimplicity}

In many cases (see, e.g., \cite{AbEnv1}*{Theorem~B}), the existence of abelian envelopes can be deduced using a monoidal adjunction between the category under consideration and a semisimple category. We have constructed monoidal adjunctions in \Cref{sec:induction}. In this section, we prove results that ensure the semisimplicity of some of the categories involved in these adjunctions. 

\subsection{Splitting fields for cobordism categories}
We apply the theory of split Krull--Schmidt categories in \Cref{sec:KrullSchmidt} to categories of cobordisms. 

Recall from \Cref{prop:classification-types} that there are  four rigid symmetric cobordism types: $\cS$, $\cH$, $\cO'$, $\cO$. We will show:

\begin{theorem} \label{thm:splitting-field} Assume $\cF$ is a rigid symmetric cobordism type and $(\alpha,u)$ is a Frobenius algebra datum. Then $\kk$ is a splitting field for $\FCob_{\alpha,u}$ if and only if $u$ splits into linear factors over $\kk$.
\end{theorem}

We record some consequences of this result.

\begin{corollary} \label{cor:abs-semisimple} In the situation of \Cref{thm:splitting-field}, assume $u$ splits into linear factors over $\kk$ and $F:\FCob_{\alpha,u}\to\cD$ is a dominant full $\kk$-linear functor to a semisimple $\kk$-linear category $\cD$. Then $\cD$ is strongly semisimple.
\end{corollary}

\begin{proof}
    This follows using \Cref{lem:quotient-strongly-semisimple}.
\end{proof}

In particular, the above applies to all linear polynomials $u$. For $t\notin\NN_0$, semisimplicity of $\cH_t$ over $\CC$ follows from \cite{FM}*{Theorem~1.1} and extends to any field of characteristic $0$ by descent to $\QQ(t)$ and extension of scalars. We obtain the following corollary for free:

\begin{corollary} \label{cor:abs-semisimple-examples} The categories $(\cS_t)_{t\in\kk\setminus\NN_0}$, $(\cO_t)_{t\in\kk\setminus\ZZ}$, $(\cH_t)_{t\in\kk\setminus\NN_0}$, $(\Rep S_n)_{n\in\NN_0}$, $(\Rep H_n)_{n\in\NN_0}$ (of representations of the hyperoctahedral groups) are strongly semisimple over any field $\kk$ of characteristic $0$. If $\kk$ is of characteristic $0$ and algebraically closed, then this also holds for $(\Rep \sfO_n)_{n\in\NN_0}$ and $(\Rep \Sp_{2n})_{n\in\NN_0}$.
\end{corollary}

To prove \Cref{thm:splitting-field}, we start with the cases other than $\cH$.

\begin{lemma} \label{lem:idempotents-cases-a} For $\cF$ one of $\cS$, $\cO'$, $\cO$, any Frobenius algebra datum $(\alpha,u)$ such that $u$ splits into linear factors over $\kk$, and any $m\ge0$, the endomorphism algebra $A:=\End([m])$ in $\FCob^{\le m}_{\alpha,u}/\FCob^{\le m-1}_{\alpha,u}$ has the property that $eAe/\rad(eAe)\cong\kk$ for any primitive idempotent $e\in A$.
\end{lemma}

\begin{proof} For $\cF$ one of $\cS$, $\cO$, $\cO'$, we compute
$$
A\cong B^{\o m}\rtimes S_m
$$
where $B:=\End_{\FCob^{\le 1}_{\alpha,u}/\FCob^{\le 0}_{\alpha,u}}([1])\cong \kk[x]/(u(x))$ and $S_m$ is the group formed by permutation diagrams. Indeed, as soon as a cobordism $f\in\cF_{m,m}$ has a component with exactly one boundary circle, or with two upper boundary circles, or with two lower boundary circles, then it factors through an object of $\FCob^{\le m-1}_{\alpha,u}$ and hence vanishes in the quotient. The assertion that $eAe/\rad(eAe)\cong\kk$ for any primitive idempotent $e$ of $A$, for these concrete algebras $A$, was established in \cite{FLP}*{Corollary~7.24, Lemma~7.25}.
\end{proof}

\begin{corollary} \label{cor:splitting-case-a} The ``if'' implication of \Cref{thm:splitting-field} holds for $\cS$, $\cO$, $\cO'$.
\end{corollary}

\begin{proof}
    This follows from \Cref{lem:idempotents-cases-a} using \Cref{lem:splitting-field-from-idempotents}.
\end{proof}

For the rest of the subsection, we consider $\cF=\cH$.

\begin{construction}\label{construction:cobex}
We construct an auxiliary category.
Let $\Cbex$ be the category whose objects are given by the elements of the free monoid generated by the two symbols $[1]$ and $[1']$, with multiplication symbol given by $\o$. We refer to the number of symbols used to express a word $A$ in this free monoid by $\wordlength( A )$.
The morphisms of $\Cbex$ from an object $A$ to an object $B$ are given by all cobordisms with $\wordlength( A )$ many upper circles and $\wordlength( B )$ many lower circles, composition and identities are given as in the category $\Cb$.
We have a full and faithful embedding
$$
\Cb \rightarrow \Cbex
$$
which identifies the object $[n]$ with $[1]^{\o n}$ and which maps a cobordism to itself. This embedding is an equivalence of categories as the category $\Cbex$ merely adds isomorphic copies of objects to $\Cb$.

Next, let $\cC\subset \Cbex$ be the subcategory which has the same objects as $\Cbex$, and a cobordism $f$ lies in $\cC$ if and only if every component $c$ of $f$ satisfies the following property (P): the number of boundary circles of $c$ labeled by $[1]$ has to be an even number (whereas the number of boundary circles labeled by $[1']$ can be arbitrary). It is easy to see that $\cC$ is closed under composition, since gluing two components which both satisfy (P) along any subset of their boundary circles (where a boundary circle labeled by $[1]$ can only be glued to another boundary circle labeled by $[1]$, and likewise for the label $[1']$) still satisfies (P), and composition can be modeled by a succession of such gluing steps.

Now let $\kk$ be a field as before and let $(\alpha,u)$ be a Frobenius algebra datum.
Let $\HCobex'$ be the $2$-image (see \Cref{definition:2image}) of the composite functor
$$
\kk\cC \to \kk\Cbex \simeq \kk \Cb \rightarrow \Cob_{\alpha,u}.
$$
Note that $\HCobex'$ is a $\kk$-linear category.
Concretely, its objects are the same as the objects of $\cC$, and the morphisms are $\kk$-linear combinations of cobordisms in $\cC$, where we consider two such linear combinations as equal if they are equal under the equivalence relation of cobordisms provided by the category $\Cob_{\alpha,u}$.

Last, we define our auxiliary category as
$$
\HCobex := (\HCobex')^\text{ps}.
$$
\end{construction}

\begin{remark}\label{remark:FHCobemb}
We have a full and faithful embedding
$$
\HCob \rightarrow \HCobex
$$
which identifies the object $[n]$ with $[1]^{\o n}$ and which maps a cobordism to itself. In this sense, we regard $\HCobex$ as an extension of $\HCob$.
\end{remark}

\begin{proposition} \label{prop:end-algs-gr-FHCobex}
We define a filtration of $\HCobex$ in the sense of \Cref{sec:KrullSchmidt} by
$$
\cC_n := \Kar(  \big\{ A \in \HCobex' \mid \wordlength(A) \leq n \big\}^{\oplus} ) \subseteq \HCobex
$$
for $n \geq -1$. Then
$$
\End_{\cC_{n}/\cC_{n-1}}([1]^{\o m} \otimes [1']^{\o m'}) \cong (B^{\o m}\rtimes S_m) \otimes_{\kk} (B^{\o m'}\rtimes S_{m'})
$$
where $m, m' \geq 0$, $m + m' = n$, $B \cong \kk[x]/(u(x))$ for all $n \geq 0$.
\end{proposition}
\begin{proof}
Let $n \geq 0$.
Let $f \in \End_{\cC_n}( [1]^{\o m} \otimes [1']^{\o m'} )$ be a cobordism without closed components.
Let $c$ be a component of $f$ which has both incoming and outgoing boundary circles.
If $c$ has an even number of incoming boundary circles labeled by $[1]$, then it also has an even number of outgoing boundary circles labeled by $[1]$, and it follows that this component factors via $[1']$ in $\cC_n$.
If $c$ has an odd number of incoming boundary circles labeled by $[1]$, then it also has an odd number of outgoing boundary circles labeled by $[1]$, and it follows that this component factors via $[1]$ in $\cC_n$.
It follows that if $r$ is the number of components of $f$ which have both incoming and outgoing boundary circles, then $f$ factors via an object $A \in \HCobex'$ with $\wordlength(A) = r$.
We note that $r$ is bounded by $n$, and if $r < n$, then $f$ is zero in $\cC_{n}/\cC_{n-1}$.
It follows that the set $\cB$ of cobordisms without closed components such that $r = n$ spans $\End_{\cC_n/\cC_{n-1}}( [1]^{\o m} \otimes [1']^{\o m'} )$.
Moreover, the faithful functor
$$
\cC_n \subseteq \HCobex \rightarrow \Cob_{\alpha,u}
$$
induces a faithful functor
$$
\cC_n/ \cC_{n-1} \rightarrow \Cob_{\alpha,u}/ \Kar( \{ [0],\dots,[n-1] \}^{\oplus} ).
$$
(Indeed, in both categories the ideal of morphisms factoring through shorter words is spanned by cobordisms with fewer than $n$ components meeting both boundaries: composition cannot increase that number, and the preceding factorization proves the converse.) For $n=0$, the subcategory in the denominator is understood to be $\{0\}$.
Thus, we get an embedding of algebras
$$
\End_{\cC_n/\cC_{n-1}}( [1]^{\o m} \otimes [1']^{\o m'} ) \hookrightarrow \End_{\Cob_{\alpha,u}/ \Kar( \{ [0],\dots,[n-1] \}^{\oplus} )}( [n] ) \cong (B^{\o n}\rtimes S_n)
$$
where the last isomorphism is described in \cite{FLP}*{Proposition~7.4 and proof of Proposition~9.10}.
It easily follows that the image identifies with $(B^{\o m}\rtimes S_m) \otimes_{\kk} (B^{\o m'}\rtimes S_{m'})$, as for any $f \in\cB$, every component of $f$ has exactly one outgoing and one incoming boundary circle, each with the same label.
\end{proof}

\begin{corollary} \label{cor:splitting-case-b}
Let $(\alpha,u)$ be a Frobenius algebra datum such that $u$ splits into linear factors over $\kk$. Then $\kk$ is a splitting field of $\HCobex$. In particular, $\kk$ is a splitting field of $\HCob$.
\end{corollary}

\begin{proof} 
As $\HCob$ embeds into $\HCobex$, the first assertion implies the second.

To apply \Cref{lem:splitting-field-from-idempotents}, take $X_n:=\bigoplus_{m+m'=n}[1]^{\o m}\o[1']^{\o m'}$. In $\cC_n/\cC_{n-1}$, hom-spaces between distinct summands are zero, since a surviving cobordism has $n$ components meeting both boundaries and each such component preserves its label. Thus $\End(X_n)$ in this quotient is the product of the algebras $A_{m,m'}$ below.

To prove the first assertion, by \Cref{lem:splitting-field-from-idempotents}, it suffices to show that for all $m,m'\ge0$, the algebras $A_{m,m'}:=\End_{\cC_n/\cC_{n-1}}([1]^{\o m}\o[1']^{\o m'})$ have the property that $\kk$ is a splitting field of $\proj(A_{m,m'})$, the category of finitely generated projective left $A_{m,m'}$-modules. Indeed, the latter property is equivalent to the property that $eA_{m,m'}e/\rad(eA_{m,m'}e)\cong\kk$ for any primitive idempotent $e$ in $A_{m,m'}$.

Now \Cref{prop:end-algs-gr-FHCobex} shows that $A_{m,m'}\cong A_m \o_\kk A_{m'}$ for $A_m:=B^{\o m}\rtimes S_m$. Hence, $\proj(A_{m,m'})\simeq\proj(A_m)\boxtimes\proj(A_{m'})$. It follows from \cite{FLP}*{Corollary~7.24, Lemma~7.25} that $\kk$ is a splitting field of categories of the form $\proj(A_m)$ for $m\ge0$. Hence, $\kk$ is a splitting field for the tensor product category $\proj(A_{m,m'})$ by \cite{FLP}*{Theorem~5.11}.
\end{proof}

\begin{proof}[Proof of \Cref{thm:splitting-field}] 
\Cref{cor:splitting-case-a} and \Cref{cor:splitting-case-b} together yield the ``if'' implication. Conversely, for each of the four types,
$$
\End_{\FCob^{\le1}_{\alpha,u}/\FCob^{\le0}_{\alpha,u}}([1])\cong\kk[x]/(u).
$$
By \Cref{lem:splitting-graded}, if $\kk$ is a splitting field for $\FCob_{\alpha,u}$, every residue field $\kk[x]/(p)$ for an irreducible factor $p$ of $u$ is $\kk$. Thus all of these factors are linear.
\end{proof}

\begin{remark} Assume $(\alpha,u)$ is a Frobenius algebra datum such that $u$ has a non-zero constant term. Then the full embedding 
$$
\HCob \rightarrow \HCobex
$$
of \Cref{remark:FHCobemb} is already an equivalence of categories.

Indeed, write $u(x) = v(x)x - c$ for some non-zero constant $c \in \kk$ and polynomial $v(x) \in \kk[x]$. Consider $\Delta\: [1'] \rightarrow [1] \otimes [1]$, $\mu\: [1] \otimes [1] \to [1']$, the morphisms in $\HCobex$ given by cobordisms with one component, each, $\phi\:[1']\to[1']$, the cylinder with a handle, and
$$
\sigma := c^{-1}v(\phi) \circ \mu\: [1] \otimes [1] \rightarrow [1'].
$$
Then
$$
    \sigma \circ \Delta = c^{-1}v(\phi)\mu\Delta = c^{-1}v(\phi)\phi = c^{-1}(u(\phi) + c\cdot \id_{[1']}) = \id_{[1']}.
$$
This means that the object $[1']$ is isomorphic to a direct summand of the object $[2] = [1] \otimes [1]$, which implies that the above embedding is essentially surjective. 
\end{remark}

\subsection{Generic semisimplicity} We will later need that the parameters $\alpha$ for categories of the form $\FCob_{\alpha,u}$ can often be chosen such that the categories are semisimple. This will be proved now.

For any cobordism type $\cF$ and $t\in\kk$, set
$$
\cF_t:=\FCob_{(t,t,\dots),x-1}.
$$

We start by noting that the categories $\FCob_{\alpha,u}$, for rigid $\cF$, have a spherical pivotal structure given by the cup- / cap-shaped cobordisms that coincides with the canonical pivotal structure given by the symmetric rigid structure if $\cF$ is symmetric rigid.

\begin{proposition} \label{prop:nilpotent-trace-0} Assume $\kk$ is of characteristic $0$, $u\in\kk[x]$ is monic with only simple non-zero roots over the algebraic closure of $\kk$ and with $0$ of multiplicity at most $2$, and $\cF$ is a rigid cobordism type.
Then nilpotent endomorphisms have trace $0$ in $\FCob_{\alpha,u}$, for all Frobenius algebra data $(\alpha,u)$.
\end{proposition}

\begin{proof} If $\ol{\kk}$ is the algebraic closure of $\kk$ and $\cC^{\ol{\kk}}$ is the $\ol{\kk}$-linear symmetric monoidal category obtained by extension of scalars from a $\kk$-linear symmetric monoidal category $\cC$, then nilpotent endomorphisms in $\cC$ lift to nilpotent endomorphisms in $\cC^{\ol{\kk}}$ and the traces of the lifted morphisms agree with the original ones. Hence, we may assume $\kk$ is algebraically closed.

The multiplicity assumptions on $u$ ensure that every Frobenius algebra datum $(\alpha,u)$ satisfies the conditions of \Cref{cor:abelian-realiziation}. Hence $\Cob_{\alpha,u}$ admits a linear symmetric monoidal functor to a non-zero abelian linear rigid symmetric monoidal category (for $u=1$, use $\Cob_{\alpha,u}\simeq\Vect$). In particular, this functor is pivotal. As also the embedding $\FCob_{\alpha,u}\hookrightarrow\Cob_{\alpha,u}$ is pivotal, the assertion follows from \Cref{lem:semisimplification}(a).
\end{proof}

\begin{proposition} \label{prop:generic-semisimplicity-linear} Assume $\cF$ is a rigid transposable cobordism type and $\kk$ is a splitting field of characteristic $0$ for $\cF_t$, for all $t\in\kk$. Then there is a set $S$ of algebraic integers in $\kk$ such that $\cF_t$ is semisimple for all $t\in\kk\setminus S$. 
\end{proposition}

\begin{proof} Since by \Cref{prop:nilpotent-trace-0}, nilpotent endomorphisms in $\cF_t$ have trace $0$, the category is semisimple if its negligible morphisms are all trivial by \Cref{lem:semisimplification}(b), using that $\kk$ is a splitting field of $\cF_t$. The negligible morphisms being trivial corresponds to the non-vanishing of the determinants $d_{m,m'}$ of the trace pairings
$$\Hom([m],[m'])\o_\kk\Hom([m],[m'])\to\kk, \quad
f\o g\mapsto \tr(g^T f) ,$$
for all $m,m'\ge0$, where $(\cdot)^T$ denotes the operation that transposes cobordisms, i.e., swaps their upper and lower boundary circles. The Gram matrix of this trace pairing with respect to the basis given by cobordisms has polynomials in $t$ with integer coefficients as its entries.
It remains to see that $d_{m,m'}\in\ZZ[t]$ is monic for all $m,m'\ge0$. Using rigidity and identifying the respective bases formed by cobordisms, we see that $d_{m,m'}=d_{0,m+m'}$, so it suffices to consider $d_{0,m}$ for all $m\ge0$.

To describe $d_{0,m}$, let $B$ be the set of cobordisms in $\cF_{0,m}$ with no closed components and whose components are all of genus $0$. $B$ is a basis in $\Hom([0],[m])$. We observe that for any $f,g\in B$, the number $n_{f,g}$ of components of the closed cobordism $g^T f$ before evaluation satisfies
\begin{flalign} \label{eq:n-f-g}
n_{f,g} \le \min(\#f,\#g)-\epsilon_{f,g} ,
\end{flalign}
where $\#f$, $\#g$ denote the number of components of $f$ and $g$, respectively, and where $\epsilon_{f,g}$ is $1$ if $\#f=\#g$ and $f\neq g$, and $0$ otherwise. Indeed, this number of components cannot exceed the number of components of each of $f$ or $g$, and if $f,g$ have the same number of components, but are not the same cobordism, then $g^T f$ has strictly fewer components than each of them.

Since \Cref{eq:n-f-g} gives $2n_{f,g}<\#f+\#g$ for $f\neq g$, the product $t^{\sum_{f\in B}\#f}$ of the diagonal entries is the unique term of maximal degree in the determinant expansion. In particular, this determinant is monic.
\end{proof}
 
\begin{corollary} \label{cor:generic-semisimplicity-linear}
In particular, $\cF_t$ is generically strongly semisimple for any rigid transposable cobordism type over any algebraically closed field of characteristic $0$, or for any rigid symmetric cobordism type over any field of characteristic $0$.
\end{corollary}

\begin{proof}
    This follows from \Cref{prop:generic-semisimplicity-linear} and \Cref{thm:splitting-field}.
\end{proof}

\begin{example} For $\kk=\mC$ and $\cS_t=\uRep(S_t)$, we have $u(x)=x-1$. Then \Cref{cor:generic-semisimplicity-linear} shows that $\cS_t$ is strongly semisimple for any $t$ outside of a set of algebraic integers. This was shown in \cite{CO-blocks}*{Theorem~3.15}. In fact, it is known that $\cS_t$ is semisimple even for all $t\in\CC\setminus\ZZ_{\ge0}$.
\end{example}

\subsection{Adjoints and abelian envelopes} 

Recall from \cite{CEOP}*{Definition~3.1.1} that a non-zero morphism $u\:U\to\one$ in a linear rigid monoidal category $\cC$ is called \emph{permutable} if for any object $A\in\cC$, the cospan 
$$
\one\xrightarrow{\coev_A} A\o A^*\xleftarrow{A\o u\o A^*} A\o U\o A^*
$$
has a cone such that the morphism to $\one$ is non-zero.

\begin{lemma} \label{lem:permutable} Let $F\:\cC\to\cD$ be a faithful linear functor from an additive linear category to an abelian linear category. Assume $F$ has a pro-left-adjoint. 

(a) Then any cospan $C=\big(X\xrightarrow{f}Z\xleftarrow{g}Y\big)$ in $\cC$ with $F(g)$ an epimorphism has a cone such that the morphism to $X$ is an epimorphism. 

(b) If additionally $\cD$ is a tensor category, $\cC$ is rigid monoidal, and $F$ is monoidal, then any non-zero morphism to the tensor unit is permutable in $\cC$.

(c) The statement (b) also holds if $F$ has an ind-right-adjoint instead of a pro-left-adjoint.
\end{lemma}

\begin{proof} (a) Let $FX \xleftarrow{\ti g} Q' \xrightarrow{\ti f} FY$ be a pullback of the image of $C$ under $F$. Then $\ti g$ is an epimorphism, as $F(g)$ is one. Let $G$ be a left adjoint of $\operatorname{Pro}(F)$, let $\varepsilon$ be the counit of this adjunction. As $\operatorname{Pro}(F)$ is faithful, the components of $\varepsilon$ are epimorphisms. Set $Q:=GQ'$, a pro-object of $\cC$, $g':=G(\ti g)$, $f':=G(\ti f)$. Being the image of an epimorphism under a left adjoint functor, $g'$ is an epimorphism. By naturality of $\varepsilon$,
$$
X \xleftarrow{\varepsilon_X g'} Q
  \xrightarrow{\varepsilon_Y f'} Y
$$
is a cone of $C$. Write $Q=\lim_{i\in I}Q_i$.
Since $X,Y,Z$ are constant pro-objects, there is a $k\in I$ and morphisms $a_k:Q_k\to X$, $b_k:Q_k\to Y$
representing $\varepsilon_X g'$ and $\varepsilon_Y f'$,
with $fa_k=gb_k$. The morphism $a_k$ is an epimorphism,
since the epimorphism $\varepsilon_X g'$ factors through it.
This proves (a).

Now (b) follows from (a), as in a tensor category, the tensor unit is simple (\cite{CEOP}*{1.1.6}), so $A\o u\o A^*$ is an epimorphism for any object $A$ and any non-zero morphism $u$ to the tensor unit.

(c) follows, as in the case of an ind-right-adjoint, we get that for any non-zero $u\:\one\to U$ and any object $A$, the span
$$
\one \xleftarrow{\ev_A} A^*\o A \xrightarrow{A^*\o u\o A} A^*\o U\o A
$$
has a cocone such that the morphism from $\one$ is non-zero, which is equivalent to permutability using rigidity.
\end{proof}

\begin{theorem} \label{thm:envelope-from-adjoint}
    If $\cC$ is a pseudo-tensor category that is pseudo-diagrammatic or $\oplus$-pseudo-diagrammatic in the sense of \cite{AbEnv1} (or satisfies the weaker condition $\cU=\cU^{ex}$ from \cite{CEOP}), and there is a linear monoidal functor $F$ from $\cC$ to a tensor category such that $F$ admits a pro-left-adjoint or an ind-right-adjoint, then $F$ is faithful and $\cC$ has an abelian envelope with the quotient property.
\end{theorem}

\begin{proof}
    This follows from \cite{CEOP}*{Theorem~3.2.1} using \Cref{lem:permutable} for the assumption on permutability, \cite{AbEnv1}*{Proposition~3.10} for the assumption $\cU=\cU^{ex}$ (if not explicitly assumed), and \cite{AbEnv1}*{Corollary~5.10} for the assumption on splitting ind-objects. Indeed, if $R$ is the ind-right-adjoint and $I\in\Ind(\cD)$ is an injective object with a monomorphism $\one\hookrightarrow I$, where $\cD$ is the target, then $R(I)$ is a non-zero left and right splitting ind-object, using that tensoring with $I$ is exact and $I\o Y$ and $Y\o I$ are injective for every $Y\in\cD$. Moreover, since $\cU=\cU^{ex}$, every non-zero $u\:U\to\one$ is a coequalizer and hence an epimorphism, also in $\Ind(\cC)$ since filtered colimits of the injections $\cC(u,X)$, $X\in\cC$, are injective. Since $\Ind(F)$ is a left adjoint, $F(u)$ is an epimorphism and hence non-zero. Thus $F$ is faithful by rigidity. A pro-left-adjoint yields an ind-right-adjoint by rigidity.
\end{proof}

The above result applies to the case of interest to us due to the following observation.

\begin{lemma} \label{lem:FCob-pseudo-diagrammatic} The pseudo-tensor categories $\FCob_{\alpha,u}$ are $\oplus$-pseudo-diagrammatic in the sense of \cite{AbEnv1}.
\end{lemma}

\begin{proof} We take cobordisms without closed components and with all genera less than $\deg u$ as distinguished bases in the hom-spaces between objects of the form $[m]$. The tensor product clearly induces an injective map from any pair of these bases to the basis for the tensor products. If a tensor product of two such cobordisms factors via the tensor unit, then each of the cobordisms factors via the tensor unit in $\Cob_{\alpha,u}$, and the cobordisms needed for these factorizations are all still in $\cF$, as each of them can be obtained by removing components from the tensor product, and $\cF$ is closed under removal of components.
\end{proof}

%

%

%
%

%
%
%

%

%
%

%
%
%
%
%

%

%
%

%

%%%%%%%%%%%%%%%%%%%%%%%%%%%%%%

\section{Representing objects} \label{sec:representing-objects}

From now on, $\kk$ will be a field of characteristic $0$.

\subsection{Type \texorpdfstring{$\cS$}{S}} \label{sec:proofs-S}

\begin{proposition} \label{prop:rep-object-S} For all $n\in\ZZ_{\ge0}$, the specialization functor $\cS_n\to\Rep S_n$ (see \Cref{bg:RepSt}) satisfies the representability assumption of \Cref{prop:main-tool} on $\cS^+$.
\end{proposition}

Recall from \Cref{bg:RepSt} that we view partition diagrams as special cases of cobordisms (of total genus $0$, and with no closed components), and that the set of partition diagrams with $m$ upper and $n$ lower points is denoted $P_{m,n}$.

Let $\cS^+$ and $\cS^-$ denote the subcategories of $\cS_t$ given by partitions with no upper components and no lower components, respectively, for all $t\in\kk$, as described in \Cref{rem:subcat-infty}. These subcategories do not depend on $t$. 

For all partitions $f$, we define linear combinations of partitions recursively by 
$$
x(f) := f - \sum_{f'>f} x(f') 
$$
where $f'>f$ shall indicate that $f'$ is a proper coarsening of $f$, i.e., $f'$ is obtained by merging at least two components from $f$ (where the genus of the merged component is the sum of the genera of the components merged).

For any $k\ge0$, we set
$$
x_k := x(\id_{[k]})
,\quad
e_k := \frac{1}{k!} \sum_{\s\in S_k} \s
\quad\in \cS^+([k],[k]), \cS^-([k],[k]).
$$
These are commuting idempotent endomorphisms, as $\sigma x(\id_{[k]})=x(\sigma)=x(\id_{[k]})\sigma$, for all $\sigma\in S_k$, so $x_k e_k$ is an idempotent endomorphism.

\begin{definition} \label{def:Xn}
For all $k\ge0$, we define $X_k := \im(x_k e_k) \subset_{\oplus} [k]$, an object in $\cS^+$ and in $\cS^-$.
\end{definition}

First let us recall some basic facts about the categories $\cS_t$, for $t\in\kk$:

\begin{lemma} \label{lem:facts-St}
\begin{enumerate}
\item[(a)] $([k]\o\tp{1}) x_{k+1} ([k]\o\tp{11})=(t-k) x_k$ in $\cS_t$ for all $k\ge0$.

\item[(b)] $x_{m'} f=0$ in $\cS_t$ for every $m,m'\ge0$ and any partition $f\in P_{m,m'}$ with a component with two lower points.

\item[(c)] For all $m,m'\ge0$, $t\in\kk$, $\cS_t([m],[m'])$ has a basis given by 
$$
\{x(g):g\in P_{m,m'}\},
$$
and for $n\in\NN_0$, the functor $F\colon\cS_n\to\Rep(S_n)$ sends $x(g)$ to $0$ for all partition diagrams $g$ with $\#g>n$, and restricts to an isomorphism
$$
\cS_n([m],[m'])\supset \tspan\{x(g):g\in P_{m,m'},\#g\le n\}
\xrightarrow{\cong} \Rep(S_n)(F([m]),F([m'])) ,
$$
where $\# g$ denotes the number of components of $g$.

\end{enumerate}
\end{lemma}

\begin{proof} 
(a) This follows directly from the identity 
$$x_{k+1}=\bigg(\id_{[k+1]}-\sum_{1\le j\le k} f_j\bigg)(x_k\o[1]),$$
where $f_j$ is represented by the partition diagram $\id_{[k+1]}$ with an added string connecting the $j$-th and $(k+1)$-th upper (or lower) points. The latter identity can be computed from the definition of $x(f)$, it can also be found in \cite{Flake-Laugwitz}*{Equation~(3.29)}.

(b) This is \cite{Flake-Laugwitz}*{Claim in Proof of Lemma~3.13}.

(c) This is \cite{CO-blocks}*{Theorem~2.6}.
\end{proof}

We prepare a technical lemma used in the subsequent proof.

\begin{definition} \label{def:p-q}
Let $q_k\in P_{k,0}$ be the unique partition with $k$ components, $k$ upper points, and no lower points, and set $p_k:=q_k x_k e_k\in\cS^-(X_k,\one)$.
\end{definition}

Note that 
\begin{equation} \label{eq:p-n}
p_k = q_k x_k ,
\end{equation}
as $q_k \sigma=q_k$ for all $\sigma\in S_k$, using that $x_k$ and $e_k$ commute.

\begin{lemma} \label{lem:helper-psi-S} For any $\theta\in\kk$ and integers $m,k\ge0$ such that $\theta\not\in\{0,1,\dots,k-1\}$, let $g\in P_{m,k}$ be a partition every component of which has exactly one lower point. Let $f\in P_{m,0}$ be the unique partition with $m$ upper points obtained by removing all lower points of $g$. Then there is a non-zero scalar $r\in\kk$ such that
$$
p_k g = r x(f)
\qquad\text{ in } \cS_\theta .
$$
\end{lemma}

\begin{proof} Let $\tilde f$ be a partition with $m$ upper points, $\#f$ lower points, and $\#f$ components, each obtained from a component of $f$ with an added lower point. A direct computation yields
$$
q_{\#f} x_{\#f} \tilde f = q_{\#f} x(\tilde f) = x(f) .
$$
We use in the first step that the terms of $x_{\#f}$ correspond to coarsenings of the identity, and post-composing $\tilde f$ with these produces (exactly all) coarsenings of $\tilde f$. Similarly, we use in the second step that post-composing with $q_{\#f}$ induces a bijection between all coarsenings of $\tilde f$ and of $f$. 

Now we can write $g:=\sigma(\tilde f\o (\tp{11})^{\o(k-\#f)})$, for some permutation $\sigma\in S_k$, and we compute
\begin{align*}
p_k g
&= q_k x_k e_k \sigma (\tilde f\o (\tp{11})^{\o(k-\#f)})
\\
& = q_k x_k (\tilde f\o(\tp{11})^{\o(k-\#f)})
\\
& = (q_{\#f}\o (\tp{1})^{\o(k-\#f)}) x_k (\tilde f\o(\tp{11})^{\o(k-\#f)})
= r q_{\#f} x_{\#f} \tilde f
= r x(f) 
\end{align*}
with $r:=(\theta-(k-1))(\theta-(k-2))\dots(\theta-\#f)\neq0$. Here, we use that $e_k \sigma=e_k$ together with \Cref{eq:p-n} in the second step and \Cref{lem:facts-St}(a) in the fourth step. 
\end{proof}

\begin{lemma} \label{lem:work-RepSt} 
\begin{enumerate}
    \item[(a)] For any $\theta\in\kk$ and integers $m,k\ge0$ such that $\theta\not\in\{0,1,\dots,k-1\}$, the linear map
$$ 
\varphi\: \cS^+([m],X_k) \to \cS_\theta([m],\one), \quad f\mapsto p_k f, 
$$
is injective and its image is spanned by $\{x(f)\}$, for all $f\in P_{m,0}$ with $\#f\le k$.

\item[(b)] For all $Y\in\cS^+$, the linear map
$$ 
\psi\: \cS^+(Y,X_n) \to (\Rep S_n)(F(Y),\one), \quad f\mapsto F(p_n f),
$$
is bijective and natural in $Y$.
\end{enumerate}
\end{lemma}

\begin{proof} (a) Fix $m,k,\theta$ as in the assertion. Let the symmetric group $S_k$ act on the set of partitions
$$
\{ f \in P_{m,k} : \text{each component of $f$ has $1$ lower point} \}
$$
by permuting the lower points, and let $C^+$ be a set of orbit representatives. 

Consider the following collections of morphisms:
\begin{align*}
B:=\big(x_k e_k g: g\in C^+\big) 
	\quad&\subset M:= \cS^+([m],X_k) ,
\\
B':=\big(x(f): f\in P_{m,0}, \#f\le k\big)
	\quad&\subset M':= \cS_\theta([m],\one) .    
\end{align*}

We claim that $B$ is a spanning set of $M$ and $(\varphi(b))_{b\in B}$ are linearly independent. Indeed, by definition, the set $\{x_k e_k g\}$ is a spanning set of $M$, where $g$ ranges over those partitions in $P_{m,k}$ each component of which has at least one lower point. Now, if $g\in P_{m,k}$ has distinct lower points in the same component, then $x_k g=0$ by \Cref{lem:facts-St}(b). Also, if $g,g'\in P_{m,k}$ are related by a permutation of lower points, then $e_k g=e_k g'$. Hence, $B$ is a spanning set of $M$.

To see that the images under $\varphi$ of the elements of $B$ are linearly independent, we use \Cref{lem:helper-psi-S} telling us that for any $g\in C^+$, $p_k g=\varphi(x_k e_k g)$ agrees with $x(f)$ up to a non-zero scalar factor, where $f$ is the unique partition with $m$ upper points obtained from $g$ by removing the lower points. Also $g\in C^+$ is determined by the partition $f$. This proves the claim, which implies that $\varphi$ is injective.

To describe the image of $\varphi$, note that we have already established that it is contained in the span of $B'$, using \Cref{lem:helper-psi-S}. Now consider $f\in P_{m,0}$ with at most $k$ components. Let $g$ be a partition with $m$ upper points and $k$ lower points such that each component has exactly one lower point and $f$ is recovered when removing the lower points. Then by \Cref{lem:helper-psi-S}, $p_k g$ equals $x(f)$ up to a non-zero scalar factor. This shows that the span of $B'$ is the image of $\varphi$.

(b) For $Y=[m]$, this follows from part (a) using \Cref{lem:facts-St}(c). The formula $\psi(f)=F(p_n)F(f)$ makes $\psi$ natural in $Y$, so bijectivity extends to finite direct sums and direct summands.
\end{proof}

\begin{proof}[Proof of \Cref{prop:rep-object-S} for type $\cS$]
This is \Cref{lem:work-RepSt}(b).
\end{proof}

\begin{corollary} \label{cor:envelope-S} For any field $\kk$ of characteristic $0$ and any $t\in\kk$, the category $\cS_t$ has an abelian envelope with enough projectives.
\end{corollary}

\begin{proof}
For $t\notin\NN_0$, the category is strongly semisimple by \Cref{cor:abs-semisimple-examples}. For $t\in\NN_0$, set $n=t+1$. By \Cref{prop:rep-object-S,prop:main-tool}, the restriction functor
$$
\cS_t\to\cS_{-1}\boxtimes\Rep S_n
$$
has left and right adjoints. Its target is semisimple by \Cref{cor:abs-semisimple-examples,lem:tensor-product-semisimple}. Since $\cS_t$ is $\oplus$-pseudo-diagrammatic, the assertion follows from \cite{AbEnv1}*{Theorem~5.11 and Corollary~6.2}.
\end{proof}

\begin{remark} For the special case of the Deligne categories $\cS_t$, restriction functors as in \Cref{def:restriction-functor} for $F=\Id$ and $F$ the specialization functors were considered in \cite{complex-rank-1}*{Section~2.3} and \cite{Del}. The existence of the abelian envelope of $\cS_t$ was conjectured in \cite{Del}*{Conjecture~8.21.2}, where a construction of a candidate category was given. Deligne's conjecture was proved in \cite{CO-ab}*{Theorem~1.2}, and a crucial step already in this proof consisted of constructing splitting objects (\cite{CO-ab}*{Proposition~4.1}).
\end{remark}

\begin{remark} \label{rem:maps-r-St} 
It follows from \Cref{prop:main-tool} that the image of the tensor unit under the right adjoint of the restriction functor $\cS_t\to\cS_{t-n}\boxtimes\Rep S_n$ is $X_n$.
Similarly, it follows from \Cref{prop:main-tool-ind} that the image of the tensor unit under the right adjoint of the ind-completion of the restriction functor $\cS_t\to\cS_{t-\theta}\boxtimes\cS_\theta$, for $\theta\in\kk\setminus\ZZ_{\ge0}$, is given by the colimit in $\Ind(\cS_t)$ of a diagram
$$
X_0 \xrightarrow{r_0} X_1 \xrightarrow{r_1} \dots
$$
in $\cS_t$. By \cite{AbEnv1}*{Lemma~5.8} and its proof, we can take for $r_k$ the unique morphism in $\cS^+(X_k,X_{k+1})$ satisfying $p_{k+1}r_k=p_k$ in $\cS_\theta$ (\Cref{lem:work-RepSt}(a)). Indeed, by naturality of $\pi'$ this gives $P_{k+1}\Res(r_k)=P_k$ with $P_j:=(\one\boxtimes p_j)\pi'_{X_j}$.

We can verify that these morphisms can be taken to be
$$
r_k := (\theta-k)^{-1} x_{k+1} e_{k+1} (\underbrace{\bar\dots\bar}_k \tp{11}) x_k e_k 
= (\theta-k)^{-1} \stringdiag{
\jxbox{4}{$x_k e_k$} \\
\jxbar \jxdots{2} \jxbar \jxudash \\
\jxbox{5}{$x_{k+1} e_{k+1}$}
} 
\quad\in\cS^+(X_k,X_{k+1}).
$$
Indeed,
$$
p_{k+1} r_k
= (\theta-k)^{-1} \stringdiag{
\jxbox{4}{$x_k e_k$} \\
\jxbar \jxdots{2} \jxbar \jxudash \\
\jxbox{5}{$x_{k+1} e_{k+1}$} \\
\jxldash \jxdots{2} \jxldash \jxldash
} 
= (\theta-k)^{-1} \stringdiag{
\jxbox{4}{$x_k e_k$} \\
\jxbar \jxdots{2} \jxbar \jxudash \\
\jxbox{5}{$x_{k+1}$} \\
\jxldash \jxdots{2} \jxldash \jxldash 
} 
= \stringdiag{
\jxbox{4}{$x_k e_k$} \\
\jxldash \jxdots{2} \jxldash
} 
= p_k
$$
(the target of all these morphisms being the tensor unit $[0]$ represented by no points), using that $\stringdiag{
\jxbox{4}{$\sigma$} \\
\jxldash \jxdots{2} \jxldash
}=\tp{1}\dots\tp{1}$ for all $\sigma\in S_{k+1}$ in the second step, and using \Cref{lem:facts-St}(a) in the third step.
\end{remark}

\begin{remark} One might ask if the specialization functors $\cF_n\to\Rep G_n^{(\cF)}$ (i.e., not restricted to the $\cF^+$-subcategories) themselves have right adjoints, at least after passing to ind-completions, which would simplify matters significantly. However, any such functor that is not faithful has neither an ind-right-adjoint nor a pro-left-adjoint, by \Cref{thm:envelope-from-adjoint}, since these cobordism categories are $\oplus$-pseudo-diagrammatic. In particular, this applies to $\cS_n\to\Rep S_n$ and $\cH_n\to\Rep H_n$ for every $n\in\NN_0$: they kill the non-zero basis elements $x(g)$ with $\#g>n$ by \Cref{lem:facts-St}(c) and \Cref{lem:facts-Ht}(c).
\end{remark}

%%%%%%%%%%%%%%%%%%%%%%%%%%%%%%%%%%%%%%%%%%%%%%%%%%%%%%%%%%%%%
\subsection{Type \texorpdfstring{$\cH$}{H}} \label{sec:proofs-H} We will prove:

\begin{proposition} \label{prop:rep-object-H} For all $n\in\ZZ_{\ge0}$, the specialization functor $\cH_n\to\Rep H_n$ (see \Cref{bg:RepSt}) satisfies the representability assumption of \Cref{prop:main-tool} on $\cH^+$.
\end{proposition}

Recall that $\cF=\cH$ is the collection of cobordisms all of whose components have an even number of boundary circles (see \Cref{expl:types}). 

\begin{remark} \label{rem:functor-sn-hn} It will be helpful to record that there is a fully faithful linear symmetric monoidal functor
$$
H\: \cS_t \rightarrow \cH_t, \quad
f
\mapsto (\tp{1,11,12}\dots \tp{1,11,12}) f (\tp{11,1,2}\dots\tp{11,1,2})
= \stringdiag{
\jxpoints{2}{2}{2}
\jxfork \jxdots{2}  \jxfork \\
\jxbox{6}{$f$} \\
\jxforkdown \jxdots{2} \jxforkdown \\
\jxpoints{2}{2}{2}
},
$$
for any partition $f$. On objects, $H([m])$ is the image of the idempotent $(\tp{2,1,11,12})^{\o m}$ on $[2m]$; this is the identity of $H([m])$ in the displayed formula.
\end{remark}

Let $\cH^+$ and $\cH^-$ denote the subcategories of $\cH_t$ given by partitions with no upper components and no lower components, respectively, for all $t\in\kk$. Again, these subcategories do not depend on $t$ (see \Cref{rem:subcat-infty}).

For any $\s\in S_n$, let $\s^{(2)}\in\cH_t([2n],[2n])$ denote the image of $\s$ under the algebra embedding of $\kk S_n$ defined on elementary transpositions by
$$
(i, i+1)\mapsto \underbrace{\bar\dots\bar}_{2i-2} \tp{1,13,0,2,14,0,3,11,0,4,12} \underbrace{\bar\dots\bar}_{2n-2i-2} 
\quad\tforall 1\le i\le n-1.
$$
In other words, $\s^{(2)}$ is obtained from the usual permutation string diagram by replacing each strand by a pair of parallel strands.

For any $k\ge0$, we set
$$
x'_k := H(x_k) = x(\underbrace{\tp{2,1,11,12}\dots\tp{2,1,11,12}}_k)
,\quad
e'_k:=(k!)^{-1}\sum_{\sigma\in S_k} \sigma^{(2)} \quad \in\cH^+([2k],[2k]), \cH^-([2k],[2k]) .
$$
We can express
\begin{equation} \label{eq:x-prime-x}
x'_k 
= (\tp{1,11,12})^{\o k} x_k (\tp{11,1,2})^{\o k}
=  
\stringdiag{
\jxpoints{2}{2}{2}
\jxfork \jxdots{2}  \jxfork \\
\jxbox{6}{$x_k$} \\
\jxforkdown \jxdots{2} \jxforkdown \\
\jxpoints{2}{2}{2}
}
\end{equation}
for all $k$, with $x_k$ as in \Cref{sec:proofs-S}. 

Note that $x'_k, e'_k$ are commuting idempotents, as $x'_k\sigma^{(2)}=H(x(\sigma))=\sigma^{(2)}x'_k$, for all $\sigma\in S_k$.

\begin{definition} \label{def:X-prime-2n}
For all $k\ge0$, define $X'_k:=\im(x'_k e'_k)\subset_\oplus[2k]\in\cH^+,\cH^-$.
\end{definition}

\begin{remark} For any $t\in\kk$, the natural embedding functor $\iota \colon \cH_t\hookrightarrow \cS_t$ allows us to view $X'_n$ as an object in $\cS_t$. This object is isomorphic to the object $X_n$ from \Cref{def:Xn}, with isomorphisms induced on the summands by the partitions $(\tp{11,1,2})^{\o n}$ and $(\tp{1,11,12})^{\o n}$ (see \Cref{eq:x-prime-x}). However, for $n>0$ these partitions are clearly not in $\cH_t$.

More generally, this argument yields an isomorphism between the composition $\iota H$ and the identity functor on $\cS_t$, where $H$ is the functor from \Cref{rem:functor-sn-hn}. In other words, the embedding functor $\iota$ splits $H$.
\end{remark}

We recall basic facts about the categories $\cH_t$, for $t\in\kk$. 

For any $m,m'\ge0$, let $P'_{m,m'}\subset P_{m,m'}$ be the set of partition diagrams all of whose components have an even number of points.
By a \emph{$12$-pair}, we mean a set of the form $\{2i-1,2i\}$ for some $i\ge1$. 

\begin{lemma} \label{lem:facts-Ht}
\begin{enumerate}
\item[(a)] $([2k]\o\tp{1,2}) x'_{k+1} ([2k]\o\tp{11,12})=(t-k) x'_k$ in $\cH_t$ for all $k\ge0$.

\item[(b)] $x'_n f=0$ for every $m\ge0$ and partition $f\in P'_{m,2n}$ with a component with two lower points that do not form a $12$-pair.

\item [(c)] For all $m,m'\ge0$, $t\in\kk$, $\cH_t([m],[m'])$ has a basis given by
$$\{x(g):g\in P'_{m,m'}\},
$$
and for $n\in\NN_0$, the functor $F\colon\cH_n\to\Rep(H_n)$ sends $x(g)$ to $0$ for all partition diagrams $g$ with $\#g>n$, and restricts to an isomorphism 
$$
\cH_n([m],[m'])\supset\tspan\{x(g):g\in P'_{m,m'},\#g\le n\}\xrightarrow{\cong}\Rep(H_n)(F([m]),F([m']))
.
$$

\end{enumerate}
\end{lemma}

\begin{proof}
(a) Using \Cref{eq:x-prime-x} and \Cref{lem:facts-St}(a), the left-hand side can be computed as
$$
\stringdiag{
\jxpoints{2}{2}{2}
\jxbar\jxbar\jxdots\jxbar\jxbar \jxcap \\
\jxfork \jxspace{2} \jxfork \jxfork \\
\jxbox{8}{$x_{k+1}$} \\
\jxforkdown \jxspace{2} \jxforkdown \jxforkdown \\
\jxbar\jxbar\jxdots\jxbar\jxbar \jxcup \\
\jxpoints{2}{2}{2}
}
=\stringdiag{
\jxpoints{2}{2}{2}
\jxbar\jxbar\jxdots\jxbar\jxbar \\
\jxfork \jxspace{2} \jxfork \jxudash \\
\jxbox{8}{$x_{k+1}$} \\
\jxforkdown \jxspace{2} \jxforkdown \jxldash \\
\jxbar\jxbar\jxdots\jxbar\jxbar \\
\jxpoints{2}{2}{2}
}
=(t-k)\stringdiag{
\jxpoints{2}{2}{2}
\jxfork \jxdots{2}  \jxfork \\
\jxbox{6}{$x_k$} \\
\jxforkdown \jxdots{2} \jxforkdown \\
\jxpoints{2}{2}{2}
} .
$$
This is the right-hand side.

(b) For any $f$ as described, the composition $(\tp{11,1,2})^{\o n}f$ is a multiple of a partition in $P_{m,n}$ that has a component with two lower points. Hence, using \Cref{eq:x-prime-x}, any composition $x'_n f$ as described factors in $\cS_t$ through a composition $x_n f'$, where $f'\in P_{m,n}$ has a component with two lower points. Now $x_n f'$ is zero by \Cref{lem:facts-St}(b).

(c) As the specialization functor $F$ is computed just as for $\cS_t$ in \Cref{sec:proofs-S}, its kernel contains $x(g)$ for any $g\in P'_{m,m'}$ with $\#g>n$ by \Cref{lem:facts-St}(c), and the set of linear maps $\{F(x(g))\}$, for $g\in P'_{m,m'}$ with $\#g\le n$, is (still) linearly independent. As $F$ is full (see \Cref{bg:RepSt}), the assertion follows.
\end{proof}

We will require another technical lemma as an analog of \Cref{lem:helper-psi-S}:

\begin{definition} \label{def:p-q-prime}
We set  $q'_n:=(\tp{1,2})^{\o n}\in \cH^-([2n],[0])$ and $p'_k:=q'_k x'_k e'_k\in\cH^-(X'_k,\one)$.
\end{definition}

\begin{lemma} \label{lem:helper-psi-H} For any $\theta\in\kk$ and $m,k\ge0$ such that $\theta\not\in\{0,1,\dots,k-1\}$, let $g\in P'_{m,2k}$ be a partition every component of which has exactly one $12$-pair as lower points. Let $f\in P'_{m,0}$ be the unique cobordism on $m$ upper points obtained by removing the lower points of $g$. Then there is a non-zero scalar $\alpha\in\kk$ such that
$$
p'_k g = \alpha x(f)
$$
in $\cH_\theta$.
\end{lemma}

\begin{proof} We first note that the described partition $f$ is indeed in $P'_{m,0}$, as every component of $g$ has to have an even number of upper points.

Let $\tilde f$ be a partition with $m$ upper points, $k$ lower points, and $k$ components, obtained by adding one lower point to each component of $f$ and then adding $k-\#f$ lower singleton components. Then we can write
$$
g = (\underbrace{\tp{1,11,12}\dots\tp{1,11,12}}_k) \sigma \tilde f
$$
with some permutation $\sigma\in S_k$. We compute
$$
p'_k (\underbrace{\tp{1,11,12}\dots\tp{1,11,12}}_k)
= p_k, 
$$
which implies 
$$
p'_k g 
= p_k \sigma \tilde f 
= p_k \tilde f 
= \alpha x(f) ,
$$
for some non-zero scalar $\alpha$, using \Cref{lem:helper-psi-S}.
\end{proof}

\begin{lemma} \label{lem:work-RepHt}
(a) For any $\theta\in\kk$ and integers $m,k\ge0$ such that $\theta\not\in\{0,1,\dots,k-1\}$, the linear map
$$ 
\varphi\: \cH^+([m],X'_k) \to \cH_\theta([m],\one), \quad f\mapsto p'_k f,
$$
is injective and its image is spanned by $\{x(f)\}$, for all $f\in P'_{m,0}$ with $\#f\le k$.

(b) For all $Y\in\cH^+$, the linear map
$$ 
\psi\: \cH^+(Y,X'_n) \to (\Rep H_n)(F(Y),\one), \quad f\mapsto F(p'_n f),
$$
is bijective and natural in $Y$.
\end{lemma}

\begin{proof} 
(a) The proof is similar to that of \Cref{lem:work-RepSt}, now using \Cref{lem:facts-Ht}. 

By a \emph{permutation of $12$-pairs}, we mean a bijection $\s\:\ZZ_{\ge1}\to\ZZ_{\ge1}$ that preserves all $12$-pairs as ordered sets, i.e., $\s(2i-1)$ is odd and $\s(2i)=\s(2i-1)+1$, for all $i\ge1$.

Let $S^+\subset S_{2k}$ be the subgroup of such permutations inside $S_{2k}$ acting naturally on $\{1,\dots,2k\}\subset\ZZ_{\ge1}$. Let $C^0\subset P'_{m,2k}$ be the set of partitions $f$ such that the lower points of each component of $f$ form a $12$-pair. Then $S^+$ acts on $C^0$
by permuting the lower points. Let $C^+$ be a set of orbit representatives.

Now consider the collections of morphisms 
\begin{align*}
B :=\big( x'_k e'_k g: g\in C^+ \big)
\quad&\subset M:=\cH^+([m],X'_k) ,
\\
B' := \big( x(f) : f \in P'_{m,0},\#f\le k\big)
\quad&\subset M':=\cH_\theta([m],\one) .
\end{align*}

We claim that $B$ is a spanning set of $M$ and $(\varphi(b))_{b\in B}$ are linearly independent. Indeed, by definition, the set $\{x'_k e'_k g\}$, for all $g\in P'_{m,2k}$ with no upper components, is a spanning set of $M$. Put $b_k:=(\tp{2,1,11,12})^{\o k}$. Since $x'_k b_k=x'_k$ and $b_k$ commutes with $e'_k$, we may first replace $g$ by $b_k g$, so that each lower $12$-pair lies in one component. Now, if $g\in P'_{m,2k}$ has a component with two distinct lower points that do not form a $12$-pair, then $x'_k g=0$ by \Cref{lem:facts-Ht}(b). Also, if $g,g'\in P'_{m,2k}$ are related by a permutation of lower $12$-pairs, then $e'_k g=e'_k g'$. Hence, $B$ is a spanning set of $M$.

To see that the images under $\varphi$ of the elements of $B$ are linearly independent, we use \Cref{lem:helper-psi-H} telling us that for any $g\in C^+$, $p'_k g=\varphi(x'_k e'_k g)$ agrees with $x(f)$ up to a non-zero scalar factor, where $f$ is the unique partition with $m$ upper points induced by $g$. Also $g\in C^+$ is determined by the partition $f$. This proves the claim, which implies that $\varphi$ is injective.

To describe the image of $\varphi$, note that we have already shown that it is contained in the span of $B'$, using \Cref{lem:helper-psi-H}. Now consider $f\in P'_{m,0}$ with at most $k$ components, let $g$ be a partition with $m$ upper and $2k$ lower points such that each component has exactly one $12$-pair of lower points and $f$ is recovered as the partition of the upper points. Then by \Cref{lem:helper-psi-H}, $p'_k g$ equals $x(f)$ up to a non-zero scalar factor. This shows that the image of $\varphi$ is as asserted.

(b) For $Y=[m]$, this follows from part (a) using \Cref{lem:facts-Ht}(c). The formula $\psi(f)=F(p'_n)F(f)$ makes $\psi$ natural in $Y$, so bijectivity extends to finite direct sums and direct summands.
\end{proof}

\begin{proof}[Proof of \Cref{prop:rep-object-H} for type $\cH$] This is
\Cref{lem:work-RepHt}(b).
\end{proof}

\begin{corollary} \label{cor:envelope-H} For any field $\kk$ of characteristic $0$ and any $t\in\kk$, the category $\cH_t$ has an abelian envelope with enough projectives.
\end{corollary}

\begin{proof}
For $t\notin\NN_0$, the category is strongly semisimple by \Cref{cor:abs-semisimple-examples}. For $t\in\NN_0$, set $n=t+1$. By \Cref{prop:rep-object-H,prop:main-tool}, the restriction functor
$$
\cH_t\to\cH_{-1}\boxtimes\Rep H_n
$$
has left and right adjoints. Its target is semisimple by \Cref{cor:abs-semisimple-examples,lem:tensor-product-semisimple}. Since $\cH_t$ is $\oplus$-pseudo-diagrammatic, the assertion follows from \cite{AbEnv1}*{Theorem~5.11 and Corollary~6.2}.
\end{proof}

\begin{remark} \label{rem:envelope-H-wreath-products} For type $\cH$, \cite{AbEnv1}*{Proposition~7.5, Corollary~7.6} establish the existence of an abelian envelope with the quotient property for every $t$ over any field of characteristic~$0$. A version for general finite wreath products is developed in \cite{FHH}. One can specialize the latter results and use an equivalence from \cite{Heidersdorf-Tyriard}*{Theorem~5.15}, to see that the abelian envelopes for $\cH_t$ discussed above have enough projectives. As explained in the introduction of \cite{FHH}, their proof strategy is based on an early version of the present paper.
\end{remark}

\begin{remark} \label{rem:maps-r-Ht}
As done in \Cref{rem:maps-r-St} for type $\cS$, we can identify the image of the tensor unit under the right adjoint of $\cH_t\to\cH_{t-n}\boxtimes\Rep H_n$ as $X'_n$ and its image under the right adjoint of the ind-completion of $\cH_t\to\cH_{t-\theta}\boxtimes\cH_\theta$, for $\theta\in\kk\setminus\ZZ_{\ge0}$, as the colimit in $\Ind(\cH_t)$ of the diagram
$$
X'_0\xrightarrow{r'_0} X'_1\xrightarrow{r'_1}\dots ,
$$
with
$$
r'_k := 
 (\theta-k)^{-1} \stringdiag{
\jxbox{6}{$x'_k e'_k$} \\
\jxbar\jxbar \jxdots{2} \jxbar\jxbar \jxcap \\
\jxbox{8}{$x'_{k+1} e'_{k+1}$}
} 
\quad\in\cH^+(X'_k,X'_{k+1}).
$$
Now this follows from the computation
$$
p'_{k+1} r'_k
= (\theta-k)^{-1}\stringdiag{
\jxbox{6}{$x'_k e'_k$} \\
\jxbar\jxbar \jxdots{2} \jxbar\jxbar \jxspace{1} \jxcap \\
\jxbox{9}{$x'_{k+1} e'_{k+1}$} \\
\jxbar\jxbar \jxdots{2} \jxbar\jxbar \jxspace{1} \jxcup \\
\jxbox{6}{$q'_k$} 
} 
= p'_k
$$
in $\cH_\theta$, using \Cref{lem:facts-Ht}(a). Here we apply \Cref{prop:main-tool-ind} with $X_M=X'_{\lfloor M/2\rfloor}$, since an even partition of $m\le M$ points has at most $\lfloor M/2\rfloor$ components (\Cref{lem:work-RepHt}(a)). Passing to the even stages does not change the colimit.
\end{remark}

\begin{remark} Regarding \Cref{rem:maps-r-St,rem:maps-r-Ht}, note that different choices of the functor $F$ provide slightly different proofs for the fact that the categories $\cS_t$ or $\cH_t$ have abelian envelopes. The choice $F=\Id$ does not use (knowledge on) the specialization functors $F_n^{(\cF)}$, but does use the ind-completion. Using the functors $F_n^{(\cF)}$, one does not need the ind-completion.
\end{remark}

%%%%%%%%%%%%%%%%%%%%%%%%%%%%%%%%%%%%%%%%%%%%%%%%%
\subsection{Type \texorpdfstring{$\cO$}{O}} \label{sec:proofs-O} We continue to assume that $\kk$ has characteristic $0$.
We consider the categories $\cO_t$ (see \Cref{bg:RepSt}), whose hom-spaces are spanned by (unoriented) Brauer diagrams. We use the dominant $\kk$-linear symmetric monoidal specialization functor
$$
F_1\:\cO_1\to\Rep \sfO_1 .
$$
The restriction functor obtained from $F_1$ is
$$
\Res_1\: \cO_t \to \cO_{t-1}\boxtimes\Rep \sfO_1 .
$$
Note that $\sfO_1\cong S_2$, the finite group of order $2$.

We fix some notations. 
Let $\cO^+$ and $\cO^-$ denote the subcategories of $\cO_t$ given by partitions with no upper components and no lower components, respectively, for all $t\in\kk$. Again, these subcategories do not depend on $t$ (see \Cref{rem:subcat-infty}).

Let $S^{2k}[1]$ be the $2k$-th symmetric power of the object $[1]$ in $\cO_t$, i.e., the image of the idempotent endomorphism
$$
s_k := \frac{1}{(2k)!} \sum_{\s\in S_{2k}} \s 
\quad\in\cO_t([2k],[2k]).
$$
Note that $s_k$ and $S^{2k}[1]$ are in $\cO^+$ and in $\cO^-$.

The aim of this section is to show the following result: 

\begin{theorem} \label{thm:Ot} There is a diagram
$$
 S^0[1] \xrightarrow{h_0} 
 S^2[1] \xrightarrow{h_1} \dots
$$
in $\cO_t$ with colimit $X$ in $\Ind(\cO_t)$ such that the ind-completion of the functor $\Res_1$ (as above) has a right adjoint sending $\one\mapsto X$.
\end{theorem}

We prepare a proof of \Cref{thm:Ot} using \Cref{prop:main-tool-ind}. 

\begin{definition} For all $k\ge0$, define
$$
p''_k := \Big(\underbrace{\tpcup\dots\tpcup}_k\Big) s_k
= \stringdiag{ \jxbox{6}{$s_k$} \\ \jxcup \jxdots{2} \jxcup }
\quad \in \cO^-(S^{2k}[1],\one) . 
$$
\end{definition}

\begin{lemma} \label{lem:helper-O}  For all $0\le m\le 2k$, the linear map
$$
\cO^+([m],S^{2k}[1]) \to (\Rep \sfO_1)(F([m]), \one),
\quad f\mapsto F(p''_k f) , 
$$
is bijective.
\end{lemma}

\begin{proof}  Both hom-spaces in the assertion are zero if $m$ is odd, so assume $m$ is even.

We claim that the first hom-space is one-dimensional and spanned by
$$
g := s_k \Big(\underbrace{\bar\dots\bar}_m \underbrace{\tpcap\dots\tpcap}_{k-m/2}\Big) .
$$
Indeed, in any partition diagram $f\in\cO^+([m],[2k])$, there can be no upper component, so up to a permutation of lower points, the first $m$ upper points are connected to the first $m$ lower points. Hence, up to a permutation of lower points, the remaining components are arcs between adjacent lower points. This shows the claim. 

As $F([1])$ is a one-dimensional vector space on which a generator of $\sfO_1$ acts by $-1$, $F([m])$ is the one-dimensional trivial $\sfO_1$-module. Hence, the second hom-space in the assertion is one-dimensional, and it suffices to show $F(p''_k g)\neq0$.
Indeed,  
$$
F\Big(p''_k g \Big(\underbrace{\tpcap\dots\tpcap}_{m/2}\Big)\Big)
= F\Big(
\stringdiag{\jxcap \jxdots \jxcap \\
\jxbox{6}{$s_k$} \\
\jxcup \jxdots \jxcup }
\Big)
= F\Big(
\stringdiag{\jxcap \jxspace{2} \jxcap \\
\jxcup \jxdots \jxcup }
\Big)
= 1 \neq 0,
$$ 
completing the proof.
\end{proof}

\begin{proof}[Proof of \Cref{thm:Ot}]
This follows from \Cref{lem:helper-O} using \Cref{prop:main-tool-ind} with $X_M=S^{2k}[1]$, $k=\lfloor M/2\rfloor$, and passing to the cofinal subsequence of even stages. For $m=2k+1$ both hom-spaces vanish by parity.
\end{proof}

\begin{remark} It can be verified that the maps $h_k$ in \Cref{thm:Ot} can be taken to be
$$
h_k := s_{k+1} (\underbrace{\bar\dots\bar}_{2k} \tp{11,12}) s_{k} = \stringdiag{
\jxbox{6}{$s_k$} \\
\jxbar\jxbar \jxdots{2} \jxbar\jxbar \jxcap \\
\jxbox{8}{$s_{k+1}$}
} 
\quad\in\cO^+(S^{2k}[1],S^{2k+2}[1]).   
$$
Indeed, using that in $\Rep \sfO_1$, $F(\cross)=F(\bar\bar)$, and hence, $F(s_\ell)=F(\id_{[2\ell]})$ for all $\ell\ge0$, we compute:
$$
F(p''_{k+1} h_k)
= F\Big(
\stringdiag{ \jxbox{6}{$s_k$} \\ \jxbar\jxbar \jxdots \jxbar\jxbar \jxcap \\ \jxbox{8}{$s_{k+1}$} \\ \jxcup \jxdots \jxcup \jxcup }
\Big)
= F\Big(
\stringdiag{ \jxbox{6}{$s_k$} \\ \jxbar\jxbar \jxdots \jxbar\jxbar \jxcap \\ \jxcup \jxspace{2} \jxcup \jxcup }
\Big)
= F(p''_k) .
$$ 
This implies the assertion on the $h_k$.
\end{remark}

\begin{corollary} \label{cor:envelope-O} For any field $\kk$ of characteristic $0$ and any $t\in\kk$, the category $\cO_t$ has an abelian envelope with the quotient property.
\end{corollary}

\begin{proof}
As $\cO_t$ is semisimple for all $t\not\in\ZZ$ by \Cref{cor:abs-semisimple-examples}, we may assume $t\in\ZZ$ for the rest of the proof.

To show the assertion on splitting objects, consider any $M\ge 1$ with $t+2M\ge1$. First work over an algebraic closure $\ol{\kk}$. Note that for all $m,n\ge0$ and $r,s\ge0$ such that $r+s<2(m+1)(n+1)$,
$$
F\: \cO_{m-2n}([r],[s]) \to (\Rep\OSp(m|2n))(F([1])^{\o r}, F([1])^{\o s})
$$
is an isomorphism by \cite{Zhang-2nd-fund-th-inv-th-orthosym}*{Theorem~5.12} or \cite{Coulembier-tensor-invariants}*{Theorem~8.1.1(i)}. This applies, in particular, to $m=0$, $n=M$, and $0\le r,s\le M$. But as $\Rep\OSp(m|2n)=\Rep\OSp(0|2M)$ is semisimple in these cases, the pseudo-abelian subcategory
$$
\cO^{\le M}_{-2M} =
\langle [0],[1],\dots,[M] \rangle \subset \cO_{-2M}
$$
is semisimple. The diagram bases identify the scalar extension of $\End(\bigoplus_{r=0}^M[r])$ over $\kk$ with the corresponding algebra over $\ol{\kk}$. Since semisimplicity of finite-dimensional algebras descends under field extensions, $\cO^{\le M}_{-2M}$ is semisimple over $\kk$ as well. Note that $\Rep\sfO_1=\Rep S_2$ is even strongly semisimple over $\kk$.

Set $N:=t+2M$. Iterating $\Res_1$ from \Cref{thm:Ot} $N$ times gives a functor
$$
R_M\: \cO_t\to\cO_{-2M}\boxtimes(\Rep\sfO_1)^{\boxtimes N}
$$
whose ind-completion has a right adjoint. The image of $\cO_t^{\le M}$ lies in $\cO_{-2M}^{\le M}\boxtimes(\Rep\sfO_1)^{\boxtimes N}$, which is semisimple by \Cref{lem:tensor-product-semisimple}. Now the existence of splitting objects and of the abelian envelope follow from \cite{AbEnv1}*{Theorem~5.13}.
\end{proof}

\begin{remark} For $t\in\ZZ$ over any field of characteristic $0$, Coulembier proved that $\cO_t$ has an abelian envelope in \cite{Cou-monab}*{Theorem~4.2.3}, using \cite{Cou-monab}*{Theorem~2.3.1} and explicit splitting objects obtained using projective representations of orthosymplectic supergroups. The quotient property follows in this case from \cite{CEOP}*{Theorem~3.2.1}.
\end{remark}

%%%%%%%%%%%%%%%%%%%%%%%%%%%%%%%%%%%%%%%%%%%%%%%%%
\subsection{Type \texorpdfstring{$\cO'$}{O'}} \label{sec:proofs-Op}

For $t\ne0$, \Cref{lem:equivalences}(d) gives $\cO'_t\simeq\cO_{t-1}$, so $\cO'_t$ has an abelian envelope with the quotient property by \Cref{cor:envelope-O}.

It remains to consider the case $t=0$.

\begin{lemma} \label{cor:univ-prop-Op0} For any pseudo-abelian linear symmetric monoidal category $\cC$ with symmetric braiding $\Psi$, any self-dual object $X\in\cC$ of dimension $0$ with (co-)evaluation $\ev_X\:X\o X\to\one$, $\coev_X\:\one\to X\o X$, and any $\nu\:\one\to X$ such that
$$
\ev_X \Psi_{X,X} = \ev_X,\quad
\Psi_{X,X} \coev_X = \coev_X,\quad
\ev_X (\nu\o\nu) = 0 ,
$$
there is a linear symmetric monoidal functor, unique up to monoidal natural isomorphism, $\Omega\:\cO'_0\to\cC$ sending $[1]\mapsto X$,
$$
\tp{1,2} \mapsto \ev_X ,\quad
 \tp{11,12} \mapsto \coev_X ,\quad
 \tp{1,12,0,2,11} \mapsto \Psi_{X,X},\quad
 \tp{11} \mapsto\nu ,\quad
 \tp{1} \mapsto \ev_X(X\o\nu) .\quad
$$
\end{lemma}

\begin{proof} Let $\cC'_0$ be the full subcategory of $\cO'_0$ on the objects $[a]$, for $a\ge0$. It suffices to construct $\Omega$ as a linear symmetric monoidal functor on $\cC'_0$, as $\cO'_0$ is the pseudo-abelian completion of the latter. The specified maps generate the category, giving uniqueness.

In the proof we will use a linear operation on hom-spaces $(\cdot)^T:\Hom([a],[b])\to\Hom([b],[a])$ of categories constructed from cobordisms. It is given by swapping upper and lower boundary circles. In $\cC$, we use the transpose defined by the self-duality of $X$.

By the mapping property of the Brauer category, see \cite{Cou-monab}*{Lemma~1.4.6}, there is a functor $\Omega_0$ from the subcategory of $\cO_0$ on the objects $[a]$, for $a\ge0$, to $\cC$, sending
$$
[1]\mapsto X, \quad
\tp{1,2} \mapsto \ev_X ,\quad
\tp{11,12} \mapsto \coev_X ,\quad
\tp{1,12,0,2,11} \mapsto \Psi_{X,X}.
$$
By definition, the morphisms in $\cC'_0$ are linear combinations of cobordisms without closed components of the shape of a partial Brauer diagram whose components have genus $0$. Let $C$ be the class of such cobordisms. Any $f\in C$ can be uniquely factorized as
$$
f = f_- f_0 f_+ ,
$$
where $f_0$ is (a cobordism of total genus $0$ in the shape of) a Brauer diagram and
$$
f_+=f_+(\tp{1,11},\tp{1}), \quad
f_-=f_-(\tp{1,11},\tp{11})
$$
are tensor product words in the specified morphisms.
We define $\Omega$ by setting
$$
\Omega(f) := f_-(\id_X,\nu) \Omega_0(f_0) f_+(\id_X, \nu') ,
$$
with $\nu':=\ev_X(\nu\o X)=\ev_X(X\o\nu)$ by naturality of $\Psi$ and $\ev_X\Psi_{X,X}=\ev_X$.

By this definition, $\Omega$ agrees with $\Omega_0$ for actual Brauer diagrams, and in particular, identities are sent to identities and permutations are sent to the corresponding braidings. The definition also implies that for all $f,g\in C$ such that the respective compositions are well-defined,
\begin{equation}
\Omega(f\o g) = \Omega(f)\o\Omega(g),
\label{eq:Om-tensor}
\end{equation}
\begin{equation}
\Omega(f^T) = \Omega(f)^T,
\label{eq:Om-T}
\end{equation}
\begin{equation}
\Omega(f g) = \Omega(f)\Omega(g)\quad
\text{if $f$ or $g$ is a permutation},
\label{eq:Om-permutation}
\end{equation}
\begin{equation}
\Omega(f g) = \Omega(f)\Omega(g)\quad
\text{if $g$ is a tensor word in $\tp{1,11}$, $\tp{1}$},
\label{eq:Om-upper}
\end{equation}
\begin{equation}
\Omega(f g) = \Omega(f)\Omega(g)\quad
\text{if $f$ is a tensor word in $\tp{1,11}$, $\tp{11}$}.
\label{eq:Om-lower}
\end{equation}
Moreover, we can verify that
\begin{equation}
\Omega(f (\tp{11}\o\id)) = \Omega(f)\Omega(\tp{11}\o\id)\quad
\text{if $f$ has exactly one component},
\label{eq:Om-comp1}
\end{equation}
where $\id$ is the identity on $[0]$ or $[1]$, depending on $f$, by checking the three possible choices for $f$, using the assertions.

We claim that in fact for any composable $f,g\in C$,
\begin{equation}
\Omega(fg)=\Omega(f)\Omega(g)
\label{eq:fg} .
\end{equation}
Fix composable $f',g'\in C$. To show \Cref{eq:fg} for $f=f'$ and $g=g'$, since \Cref{eq:fg} holds for Brauer diagrams, we may use an induction and assume that \Cref{eq:fg} holds for all composable $f,g\in C$ such that the total number of stubs in $f,g$ is less than that in $f'$, $g'$, or it is equal and the total number of upper or lower points for $f,g$ is less than that for $f',g'$.

We may also assume $g'$ has no upper stubs and $f'$ has no lower stubs by \Cref{eq:Om-upper} and \Cref{eq:Om-lower}. If $f'$ and $g'$ do not have any stubs, we are done. If $f'$ has an upper stub, then \Cref{eq:Om-T} can be used to reduce the problem to the situation where $g'$ has a lower stub. So let us assume this is the case. By \Cref{eq:Om-permutation}, we may replace $(f',g')$ by $(f'\rho^{-1},\rho g')$ for a permutation $\rho$ moving a lower stub of $g'$ to the first position.

So we can pick permutations $\sigma_1,\sigma_2$ and $g''\in C$ such that
$$
g' = (\tp{11}\o\id) \sigma_1  g'' \sigma_2 .
$$
Similarly, we can pick permutations $\tau_1,\tau_2$ and $f_1,f_2\in C$ such that
$$
f' = \tau_1 (f_1\o f_2) \tau_2 ,
$$
where $f_1$ has exactly one component and $\tau_2(1)=1$. If $f_1$ is an upper stub, the resulting sphere evaluates to zero and \Cref{eq:fg} follows from \Cref{eq:Om-comp1}. Otherwise,
\begin{align*}
\Omega(f'g') &\underset{}=
\Omega(\tau_1 (f_1\o f_2) \tau_2 (\tp{11}\o \id) \sigma_1 g'' \sigma_2) \\
&\underset{\tau_2(1)=1}=
\Omega(\underbrace{\tau_1 ((f_1(\tp{11}\o\id))\o f_2) \tau'} \underbrace{\sigma_1  g'' \sigma_2}) \\
&\underset{\text{induction}}=
\Omega(\tau_1 ((f_1(\tp{11}\o\id))\o f_2) \tau') \Omega(\sigma_1 g'' \sigma_2) \\
&\underset{\eqref{eq:Om-permutation},\eqref{eq:Om-tensor},\eqref{eq:Om-comp1}}=
\Omega(\tau_1 (f_1\o f_2)) \Omega((\tp{11}\o\id) \tau') \Omega(\sigma_1 g'' \sigma_2) \\
&\underset{\eqref{eq:Om-permutation}, \tau_2(1)=1}=
\Omega(\tau_1 (f_1\o f_2)) \Omega(\tau_2) \Omega(\tp{11}\o\id) \Omega(\sigma_1 g'' \sigma_2)
\underset{\eqref{eq:Om-permutation},\eqref{eq:Om-lower}}=
\Omega(f') \Omega(g') .
\end{align*}
Here, $\tau'$ is the permutation that is obtained by removing the first strand from $\tau_2$, and the induction hypothesis is used for the factorization indicated by the curly brackets.

This shows the claim, which together with our previous observations implies the assertion.
\end{proof}

\begin{definition} \label{def:X-Op0} In this subsection, write $s_n:=\frac{1}{n!}\sum_{\sigma\in S_n}\sigma$, so that $S^n[1]=\im(s_n)$. We let
$X$ be the colimit of the filtered diagram
$$
X:= \colim(S^0[1]\xrightarrow{\theta_0} S^1[1]\xrightarrow{\theta_1} \dots)
$$
in $\Ind(\cO'_0)$, where
$$
\theta_n := \stringdiag{
\jxbox{5}{$s_n$} \\
\jxudash \jxbar \jxdots \jxbar \\
\jxbox{5}{$s_{n+1}$}
} - \frac{n}{2 b_n} \stringdiag{
\jxbox{7}{$s_n$} \\
\jxcap \jxldash \jxbar \jxdots \jxbar \\
\jxbox{7}{$s_{n+1}$}
} ,
$$
for $(b_n)_{n\ge0}$ the sequence $(1,1,2,1,2,3,\dots)$ -- or any sequence of positive integers in which every positive integer occurs infinitely many times. For $n=0$, the second summand is understood to be zero.
\end{definition}

As we will show below that a fixed functor is representable by $X$, the isomorphism class of $X$ does not depend on the choice of the sequence $(b_n)_n$.

For any $m\ge0$, define
$$ I_m=\{ (I,J,g,a,b): I, J\subset\{1,\dots,m\},I\cap J=\emptyset, g\in P^{\cO}_{\#I,0}, a,b\ge0
\} .
$$
For $(I,J,g,a,b)$, let $f_{I,J,g,a,b}\in P^{\cO'}_{m,a+2b+\#J}$ be the partial Brauer diagram that has the matching (i.e., proper Brauer diagram) $g$ on the upper points $I$, that has stubs at the upper points $\{1,\dots,m\}\setminus I\setminus J$ and at the first $a$ lower points, that has caps on the next $2b$ lower points, and that connects the points in $J$ with the remaining $\#J$ lower points in this order.
We view $f_{I,J,g,a,b}$ as a morphism with target $S^{a+2b+\#J}[1]$ in $\cO'_0$ after post-composing with $s_{a+2b+\#J}$:
$$
f_{I,J,g,a,b}\:[m]\to S^{a+2b+\#J}[1] ,
$$
and we can associate to it a morphism with target $X$ in $\Ind(\cO'_0)$:
$$
\ol f_{I,J,g,a,b} := ([m] \xrightarrow{f_{I,J,g,a,b}} S^{a+2b+\#J}[1] \to X) .
$$

\begin{proposition} \label{prop:basis} The set of $\ol f_{I,J,g,0,0}$, for $(I,J,g,0,0)\in I_m$, is a basis of $\Ind(\cO'_0)([m],X)$ for all $m\ge0$.
\end{proposition}

\begin{proof} We compute for $a,b\ge0$ and any $\sigma\in S_n$:
$$
\stringdiag{
\jxudash \jxrepeat{a} \jxcap \jxrepeat{b} \jxbar \jxdots \jxbar \\
\jxbox{9}{$\sigma$} \\
\jxudash \jxbar \jxdots[6] \jxbar \\
\jxbox{9}{$s_{n+1}$}
}
= \stringdiag{
\jxudash \jxrepeat{a+1}
\jxspace{1} \jxcap \jxrepeat{b} \jxbar \jxdots \jxbar \\
\jxbox{10}{$s_{n+1}$}
}
$$
and
$$
\resizebox{\linewidth}{!}{$\displaystyle
\stringdiag{
\jxudash \jxrepeat{a} \jxcap \jxrepeat{b} \jxbar \jxdots \jxbar \\
\jxbox{9}{$\sigma$} \\
\jxcap \jxldash \jxbar \jxdots[4] \jxbar \\
\jxbox{9}{$s_{n+1}$}
}
= \begin{cases}
0
& \sigma^{-1}(1)\in\{1,\dots,a\}
\\
\stringdiag{
\jxudash \jxrepeat{a+1}
\jxspace{1} \jxcap \jxrepeat{b} \jxbar \jxdots \jxbar \\
\jxbox{10}{$s_{n+1}$} \\
\jxblankline
}
& \sigma^{-1}(1)\in\{a+1,\dots,a+2b\}
\\
\stringdiag{
\jxudash \jxrepeat{a}
\jxcap \jxrepeat{b+1} \jxspace{1} \jxbar \jxdots \jxldash \jxrepeat{\text{at position } p} \jxspace{5} \jxdots \jxbar \\
\jxbox{19}{$s_{n+1}$}
}
& p:=\sigma^{-1}(1) - (a+2b) > 0
\end{cases} .
$}
$$
This implies, with $n=a+2b+\#J$,
$$
\theta_{a+2b+\#J} f_{I,J,g,a,b}
 = (1-\frac{b}{b_n}) f_{I,J,g,a+1,b}
  - \frac{1}{2b_n} \sum_{p\in J} f_{I,J\setminus\{p\},g,a,b+1}
   ,
$$
in other words,
\begin{equation}
\ol f_{I,J,g,a,b}
 = (1-\frac{b}{b_n}) \ol f_{I,J,g,a+1,b}
  - \frac{1}{2b_n} \sum_{p\in J} \ol f_{I,J\setminus\{p\},g,a,b+1}
   . \label{eq:hom-ind}
\end{equation}

As $s_n$ is a symmetrizer, the set of $\ol f_{I,J,g,a,b}$ for $(I,J,g,a,b)\in I_m$ spans the hom-space $\Ind(\cO'_0)([m],X)$. For any set $J$, set
$$
M_J := \kspan\{\ol f_{I,J',g,a,b}: (I,J',g,a,b)\in I_m, \#J'<\#J,\ b>0\} .
$$
Now for $b>0$, iterating \Cref{eq:hom-ind} up to a stage $\ell\ge n$ with $b_\ell=b$ (which exists by our choice of the sequence $(b_n)_n$) shows that $\ol f_{I,J,g,a,b}\in M_J$. An induction in $\#J$ shows then that $\ol f_{I,J,g,a,b}=0$ if $b>0$.
\Cref{eq:hom-ind} also shows that
$$
\ol f_{I,J,g,a,0} - \ol f_{I,J,g,a+1,0}
\in M_J .
$$
Using an induction in $\#J$, this implies that the set of $\ol f_{I,J,g,0,0}$ with $(I,J,g,0,0)\in I_m$ spans the hom-space in question.
At every stage, the basis elements with $b=0$ have distinct coordinates indexed by $(I,J,g)$. By \Cref{eq:hom-ind}, the transition maps preserve each of these coordinates with coefficient $1$, while terms with $b>0$ never contribute to a coordinate with $b=0$. Thus no non-zero linear combination of the proposed basis elements becomes zero at a later stage, proving linear independence.
\end{proof}

Now consider the object $V:=[1]$ in (the pseudo-abelian version of) the usual Brauer category $\cO_{-2}$.  Denote $\one^\vee:=\one$. Consider also the object $W:=\one\oplus V\oplus\one^\vee$ together with the morphisms
$$
\ev_W\: W\o W\tto (\one\o\one^\vee) \oplus (\one^\vee\o\one) \oplus (V\o V)\xrightarrow{(\cong,\cong,\tp{1,2})} \one ,
$$
$$\coev_W\: \one\xrightarrow{(\cong,\cong,\tp{11,12})}
(\one\o\one^\vee) \oplus (\one^\vee\o\one) \oplus (V\o V)
\hookrightarrow W\o W ,
$$
$$
\nu_W\:\one\hookrightarrow W,
$$
where all epimorphisms and monomorphisms are the structural mappings of the direct sum.

\begin{proposition} \label{prop:representable} These data define a linear symmetric monoidal functor $\Omega\:\cO'_0\to\cO_{-2}$ as in \Cref{cor:univ-prop-Op0}. $\Omega$ has a right adjoint upon passing to ind-completions that sends $\one\mapsto X$ (as in \Cref{def:X-Op0}).
\end{proposition}

\begin{proof} We check the hypotheses of \Cref{cor:univ-prop-Op0} by direct computations. Indeed, $\ev_W$ and $\coev_W$ are compatible with the usual braiding of $\cO_{-2}$, they make $W$ a self-dual object of dimension $0$, for instance,
$$
\ev_W \coev_W = \id+\id+ (\dim(V)) \id = 0 .
$$
Moreover,
$$
\ev_W (\nu_W\o\nu_W) = 0
$$
as desired. Now \Cref{cor:univ-prop-Op0} establishes the existence of $\Omega$ as asserted such that
$$
\tp{1,2} \mapsto \ev_W ,\quad
 \tp{11,12} \mapsto \coev_W ,\quad
 \tp{1,12,0,2,11} \mapsto \Psi_{W,W},\quad
 \tp{11} \mapsto \nu_W ,\quad
 \tp{1} \mapsto \ev_W(W\o\nu_W) .
$$

Since $[1]$ is a direct summand of $\Omega([1])$, $\Omega$ is dominant. To show that $\Ind(\Omega)$ has a right adjoint, by \cite{AbEnv1}*{Lemma~5.7} it suffices to verify that the functor $\cO_{-2}(\Omega(-),\one)$ is representable by $X$, i.e., that there is a morphism $p\in\Ind(\cO_{-2})(\Omega(X),\one)$ such that, for all $m\ge0$, the linear map
\begin{equation}
p \Omega(-)\: \Ind(\cO'_0)([m],X) \to \cO_{-2}(\Omega([m]),\one)
\label{eq:map}
\end{equation}
is bijective.

Set $\nu^\vee:=(W\to\one)$, the canonical projection to the first summand. Set $p_i:=(\nu^\vee)^{\o i} s_i\: S^iW\to \one$ for all $i\ge0$. We compute
$$
\nu^\vee \Omega(\tp{11}) = \nu^\vee \nu_W = \id_\one ,\quad
(\nu^\vee\o\nu^\vee) \Omega(\tp{11,12}) = (\nu^\vee\o\nu^\vee) \coev_W = 0,
$$
hence,
$$
p_{i+1}\Omega(\theta_i) = p_i.
$$
Let $p\in\Ind(\cO_{-2})(\Omega(X),\one)$ be the morphism defined by the sequence $(p_i)_{i\ge0}$. We claim that the map in \Cref{eq:map} is bijective for this choice of $p$.

By \Cref{prop:basis}, a basis of the hom-space on the left-hand side in \Cref{eq:map} is given by the set $\{\ol f_{I,J,g,0,0}\}$ for $(I,J,g,0,0)\in I_m$. We label the summands of the direct sum
$$
W^{\o m} = (\one\oplus V\oplus\one^\vee)^{\o m}
\cong \bigoplus_{I',J'\subset\{1,\dots,m\},I'\cap J'=\emptyset} \underbrace{\one^{\o\#J'}\o V^{\o\#I'}\o (\one^\vee)^{\o m-\#I'-\#J'}}_{=:W_{I',J'}}
$$
and write
$$
h_{I,J,g}:=(W^{\o m}\to W_{I,J} \cong V^{\o\#I}\xrightarrow{g} \one) .
$$
Then $p_{\#J}\Omega(f_{I,J,g,0,0})$ equals $h_{I,J,g}$ plus a linear combination of the $h_{I',J',g'}$ with $\#I'<\#I$: choosing the $V\o V$ summand in every factor of $\ev_W$ gives $h_{I,J,g}$, while each mixed scalar summand decreases the number of $V$ factors. The set of the $h_{I,J,g}$ for $(I,J,g,0,0)\in I_m$ is a basis of the hom-space on the right-hand side in \Cref{eq:map}. Thus the change-of-basis matrix is triangular with diagonal entries $1$, proving the claim and, hence, the assertion.
\end{proof}

\begin{proposition} \label{prop:Op0} The category $\cO'_0$ has an abelian envelope with the quotient property.
\end{proposition}

\begin{proof} Let $F_m(\cO'_0)$ and $F_m(\cO_{-2})$ be the pseudo-abelian subcategories in the specified categories generated by the objects $[0],[1],\dots,[m]$, for all $m\ge0$. As $\Omega([1])\cong\one\oplus[1]\oplus\one$,  $\Omega(F_m(\cO'_0))\subset F_m(\cO_{-2})$ for all $m$.

We showed in the proof of \Cref{cor:envelope-O} that iterating $\Res_1$ $2m-2$ times gives a linear symmetric monoidal functor
$$
G_m\:\cO_{-2}\to\cO_{-2m}\boxtimes(\Rep\sfO_1)^{\boxtimes(2m-2)},
$$
for all $m\ge2$, such that $\Ind(G_m)$ has a right adjoint and the full pseudo-abelian subcategory generated by $G_m(F_m(\cO_{-2}))$ is semisimple. Hence using \Cref{prop:representable}, $\Ind(G_m\Omega)$ has a right adjoint and sends $F_m(\cO'_0)$ to a semisimple category, for all $m\ge2$.

Hence, any morphism in $F_m(\cO'_0)$ is split by tensoring with the image of $\one$ under the right adjoint of $\Ind(G_m\Omega)$. Since $\cO'_0$ is $\oplus$-pseudo-diagrammatic, it has an abelian envelope with the quotient property by \cite{AbEnv1}*{Theorem~5.13}.
\end{proof}

\begin{corollary} \label{cor:envelope-linear-O-Op} For any field $\kk$ of characteristic $0$, any $\cF\in\{\cO,\cO'\}$, and any Frobenius algebra datum $(\alpha,u)$ with $u$ linear, $\FCob_{\alpha,u}$ has an abelian envelope with the quotient property.
\end{corollary}

\begin{proof}
By \Cref{lem:equivalences}(b--d), these categories are equivalent to $\cO_{\alpha_1}$, $\cO_{\alpha_1-1}$, or $\cO'_0$. The assertion follows from \Cref{cor:envelope-O,prop:Op0}.
\end{proof}

\begin{corollary} \label{cor:group-Op0} The abelian envelope of $\cO'_0$ is equivalent to the category of representations of the $\cO_{-2}^{ab}$-group
$$
G:=\operatorname{Stab}_{\sfO(W)}(\nu_W)\cong\mathbb G_a(V)\rtimes\sfO(V)
$$
in the sense of \cite{incompressible}*{Section~4}, where $V=[1]$, $W$ and $\nu_W$ are as in \Cref{prop:representable}, and $\mathbb G_a(V)$ is the additive group of $V$. The structure map is the canonical map $\pi(\cO_{-2}^{ab})\to\sfO(V)$ followed by its inclusion in $G$.
\end{corollary}

\begin{proof}
In the proof of \Cref{prop:representable}, the images under $\Omega$ of the partial Brauer diagrams $[m]\to\one$ are the members with $J=\emptyset$ of a linearly independent family. Thus $\Omega$ is faithful on $\cO'_0([m],\one)$, and hence faithful by rigidity. Its composite with $\cO_{-2}\hookrightarrow\cO_{-2}^{ab}$ extends to an exact symmetric functor $(\cO'_0)^{ab}\to\cO_{-2}^{ab}$ by the universal property of the abelian envelope.

The inclusion $\cO_{-2}\hookrightarrow\cS_{-2}$ likewise extends to an exact faithful functor $\cO_{-2}^{ab}\to\cS_{-2}$, where $\cS_{-2}$ is semisimple and hence its own abelian envelope. Since $\cS_{-2}$ is semisimple with finite-dimensional hom-spaces, $\cO_{-2}^{ab}$ is artinian, i.e., hom-finite and a finite length category. It now follows from the quotient property and \cite{CEOP}*{Proposition~2.5.4} that $(\cO'_0)^{ab}$ is equivalent to the category of representations of a $\cO^{ab}_{-2}$-group $G$ which is given by the (monoidal) automorphisms of $i\circ\Omega$, where $i\:\cO_{-2}\hookrightarrow\cO_{-2}^{ab}$ is the inclusion.

By \Cref{cor:univ-prop-Op0}, this reconstructed group $G$ consists precisely of the isometries of $W$ fixing $\nu_W$. Its map to $\sfO(V)$ splits by $A\mapsto\id_\one\oplus A\oplus\id_{\one^\vee}$. Writing $\langle-,-\rangle$ for the form on $V$, the kernel consists of the isometries
$$
(a,v,b)\longmapsto\big(a-\langle u,v\rangle-\tfrac12 b\langle u,u\rangle,\ v+bu,\ b\big)
$$
of $W=\one\oplus V\oplus\one^\vee$, parametrized by the additive group of $V$. Conjugation is the natural action of $\sfO(V)$, yielding the asserted semidirect product.
\end{proof}

%%%%%%%%%%%%%%%%%%%%%%%%%%%%%%%%%%%%%%%%%%%%%%%%%%%%%%%%%%%%%

\section{Local abelian envelopes} \label{sec:local}

We recall some notions and results from \cite{Cou-hom-ker}. Let $\Ten$  be the $2$-category of tensor categories over $\kk$ with exact linear monoidal functors, let $\Rmon$ be the $2$-category of essentially small additive rigid monoidal $\kk$-linear categories with $\End(\one)\cong\kk$ (\cite{Cou-hom-ker}*{Section~1.3.1}) and \emph{faithful} linear monoidal functors. Then by \cite{Cou-hom-ker}*{Theorem~A}, for any $\cC\in\Rmon$, the $2$-functor
$$
\Rmon(\cC,-)\:\Ten\to\Cat
$$
(omitting the natural forgetful $2$-functor $\Ten\to\Rmon$) is multi-representable.

Spelled out, this means that there is a set $\Spec\cC$, tensor categories $\cT_\gamma$ and $F_\gamma\in\Rmon(\cC,\cT_\gamma)$, for all $\gamma\in\Spec\cC$, such that for any tensor category $\cT$ and any $F\in\Rmon(\cC,\cT)$, there is a unique $\gamma\in\Spec\cC$ and some $G\in\Ten(\cT_\gamma,\cT)$ such that $F\cong GF_\gamma$. More precisely, the functor $(\gamma,G)\mapsto GF_\gamma$ from $\coprod_{\gamma\in\Spec\cC}\Ten(\cT_\gamma,\cT)$ to $\Rmon(\cC,\cT)$ is an equivalence. The functors $F_\gamma$ and the categories $\cT_\gamma$ are called \emph{local abelian envelopes} of $\cC$. If $\Spec\cC$ is a singleton set, the unique local abelian envelope is called the \emph{weak abelian envelope}. Comparing the universal properties, it follows that $\cC$ has an abelian envelope (in the sense of \Cref{ab-env}) if and only if $\Spec\cC$ is a singleton set and the corresponding weak abelian envelope is given by a full functor. In general, $\Spec\cC$ might be empty, i.e., $\cC$ might not have faithful linear monoidal functors to tensor categories (see \Cref{expl:no-envelope} below).

\medskip

Analogously, one can define \emph{symmetric} or \emph{braided} local abelian envelopes by replacing $\Rmon$ and $\Ten$ above by the corresponding categories of symmetric or braided kinds of categories. Interestingly, the various kinds of envelopes agree whenever they are defined, as was observed already in \cite{CEO-tensor-ideals}*{Proof of Lemma~2.1.6}.

\begin{proposition} \label{prop:braided-local-envelopes}
Let $\cC$ be a symmetric or braided pseudo-tensor category. For every local abelian envelope $F_\gamma\:\cC\to\cT_\gamma$, $\cT_\gamma$ admits a unique symmetric / braided structure making $F_\gamma$ a symmetric / braided functor. With these structures, $F_\gamma$ is a  symmetric / braided local abelian envelope. In particular, the corresponding spectra and the notions of weak abelian envelope and abelian envelope agree.
\end{proposition}

\newcommand\Sh{\operatorname{Sh}}
\newcommand\Noy{\operatorname{Noy}}

\begin{proof}
By \cite{Cou-hom-ker}*{Theorem~5.2.2 and its proof}, $\Ind(\cT_\gamma)$ can be realized as 
$$
\Sh(\Noy\cC,\cR_\gamma),
$$
where $\Noy\cC$ is the kernel category obtained by freely adjoining kernels to $\cC$, $\cR_\gamma$ is a monoidal Grothendieck topology on $\Noy\cC$, and $\Sh(\Noy\cC,\cR_\gamma)$ is the corresponding localization.

The braiding on $\cC$ extends to $\Noy\cC$ by \cite{Cou-hom-ker}*{Section~4.2.1}, and then to $\PSh(\Noy\cC)$ by Day convolution. Monoidal sheafification transports this braiding to the displayed sheaf category, and restriction gives the required braiding on $\cT_\gamma$. These operations preserve symmetry; see \cite{Cou-hom-ker}*{Section~5.4.1} and \cite{CEO-tensor-ideals}*{Proof of Lemma~2.1.6}.

By \cite{Cou-hom-ker}*{Theorem~5.3.1(G')}, every object of $\cT_\gamma$ is a quotient of $\ker F_\gamma(f)$ for some morphism $f$ in $\cC$. This implies there is a unique braiding on $\cT_\gamma$ that makes $F_\gamma$ braided. Assume $G\:\cT_\gamma\to\cT$ is an exact monoidal functor to a braided tensor category such that $GF_\gamma$ is braided. This means the restriction of $G$ to the image of $F_\gamma$ has a braided structure, which by the same argument can be extended to a braided structure of $G$. Consequently, the monoidal universal property restricts to the braided one, and similarly to the symmetric one. The assertions about spectra and (weak) abelian envelopes follow.
\end{proof}

\begin{example} \label{expl:no-envelope} Let $\cC$ be a symmetric pseudo-tensor category with a nilpotent endomorphism of non-zero trace. Then its symmetric spectrum is empty by \Cref{lem:semisimplification}(a), so by \Cref{prop:braided-local-envelopes}, it has no local abelian envelopes, even in the purely monoidal sense.
\end{example}

\subsection{Local abelian envelopes from cobordisms}

In this section, for any cobordism type $\cF$ and $s,t\in\kk$, set
$$
\tF_{s,t}:=\FCob_{(s,t,0,\dots),x^2}.
$$

We have seen in \Cref{no-go-abenv} that for rigid symmetric $\cF$ the categories $\tF_{s,t}$ do not have abelian envelopes with the quotient property. The following shows that, at least for symmetric rigid cobordism types in characteristic $0$, in fact, they do not have abelian envelopes, but do have local abelian envelopes, namely at least one for each element of $\kk$. Recall that $\phi$ denotes the cylinder of genus $1$.

\begin{theorem} \label{prop:local-env} Assume $\chark(\kk)=0$. For any symmetric rigid cobordism type  $\cF$ and any $s,t\in\kk$, using the symmetric structures from \Cref{prop:braided-local-envelopes}, the assignment $\gamma\mapsto\dim\im F_\gamma(\phi)$ induces an epimorphism
$$
\Spec\tF_{s,t}\tto \kk .
$$

\end{theorem}

We prepare the proof with an auxiliary construction.

\begin{definition} \label{def:algebra-B} Let $\cC$ be a symmetric tensor category and $A$ a special (in the sense that $\mu_A \Delta_A=\id_A$) commutative Frobenius algebra in $\cC$. For any integer $d\ge2$ and $s\in\kk$ consider the tuple $B_{A,d,s}$ consisting of the following data:
$$
A^{\oplus d} ,\quad
\eta := \stringdiag{\jxlabel{~} \\ \jxudash \\ \jxlabel{0}},\quad
\mu := \sum_{i+j=k} \stringdiag{\jxlabel{i} \jxlabel{j} \\ \jxfork \\ \jxlabel{k}},
$$ $$
\varepsilon := \stringdiag{\jxlabel{d-1} \\ \jxldash \\ \jxlabel{~}} + s \stringdiag{\jxlabel{0} \\ \jxldash  \\ \jxlabel{~}} , \quad
\Delta :=  \sum_{i+j=k+d-1} \stringdiag{\jxlabel{k} \\ \jxforkdown \\ \jxlabel{i} \jxlabel{j}} 
- s \stringdiag{\jxlabel{0} \\ \jxforkdown \\ \jxlabel{d-1} \jxspace{1} \jxlabel{d-1}}  .
$$
Here, the summation indices $i,j,k$ are in the range $\{0,\dots,d-1\}$ and all diagrams represent the corresponding Frobenius algebra structure maps of $A$, pre- and post-composed with tensor products of the direct sum projections $A^{\oplus d}\tto A$ and inclusions $A\hookrightarrow A^{\oplus d}$, respectively, according to the labeling at the endpoints of the lines in the diagrams, where $0$ and $d-1$ denote the first and last copy of $A$, respectively.
\end{definition}

\begin{lemma} \label{lem:alg-B} The tuple $B_{A,d,s}$ specified in \Cref{def:algebra-B} defines a commutative Frobenius algebra with Frobenius algebra datum $((s\dim(A),d\dim(A),0,\dots),x^2)$ and with $\dim\im(\mu\Delta)=\dim(A)$ if $d\neq0$ in $\kk$.
\end{lemma}

\begin{proof} This can be checked using direct computations and the definitions. Note that 
$$
\mu\Delta = d \stringdiag{ \jxlabel{0} \\ \jxbar \\ \jxlabel{d-1} } ,
$$ whose image is given by (the last copy in $A^{\oplus d}$ of) $A$ if $d\neq0$ in $\kk$.
\end{proof}

\begin{example} For $\cC=\Vect$ and $A=\kk$, $B_{A,d,0}$ recovers the usual Frobenius algebra structure on $\kk[x]/(x^d)$. 
\end{example}

\begin{proof}[Proof of \Cref{prop:local-env}] 

By \Cref{prop:braided-local-envelopes}, any faithful linear symmetric monoidal functor $D:\tF_{s,t}\to\cT$ to a symmetric tensor category factors as $D\cong GF_\gamma$ with $G$ exact and symmetric. Hence $\dim\im D(\phi)=\dim\im F_\gamma(\phi)$, since $G$ preserves images and symmetric categorical dimensions. It therefore suffices to construct, for each $\theta\in\kk$, such a functor $D_\theta:\tF_{s,t}\to\cD_\theta$ with $\dim\im D_\theta(\phi)=\theta$.
It suffices to consider the case $\cF=\cS$, as $\tF_{s,t}$ has a faithful linear symmetric monoidal inclusion functor to $\tS_{s,t}$. We will construct $D_\theta$ for the choice $\cD_\theta:=\cS_{t_1}^{ab}\boxtimes \cS_{t_2}^{ab}$, for parameters $t_1,t_2\in\kk$ that are to be determined, using a suitable Frobenius algebra object in $\cD_\theta$.

Here $\boxtimes$ denotes the Deligne tensor product. The abelian envelopes $\cS_{t_i}^{ab}$ have finite-dimensional hom-spaces and all objects of finite length by \cite{Cou-monab}*{Section~4.2.4 and the proof of Proposition~4.2.5}. Since $\kk$ is perfect, their Deligne tensor product exists and is a tensor category by \cite{CEOP}*{Section~6.1.1}, with the symmetric structure induced from the factors. By \cite{CEOP}*{Proposition~6.1.3}, the canonical functor $\cS_{t_1}\boxtimes\cS_{t_2}\to\cD_\theta$ is fully faithful.

To construct the required Frobenius algebras, put $t_1=3\theta-t$, $t_2=t-2\theta$, and write $A_1=[1]\boxtimes[0]$, $A_2=[0]\boxtimes[1]$. Consider $B:=B_{A_1,2,c_1}\oplus B_{A_2,3,c_2}$, for $c_1,c_2\in\kk$, using \Cref{def:algebra-B}. By \Cref{lem:alg-B}, it has 
$$
\dim\im(\mu_B \Delta_B)=t_1+t_2=\theta .
$$
and Frobenius algebra datum
$$
((c_1t_1+c_2t_2,2t_1+3t_2,0,\dots),x^2)
= ((c_1t_1+c_2t_2,t,0,\dots),x^2) .
$$
Pick $c_1,c_2$ with $c_1c_2=0$ such that this Frobenius algebra datum is $((s,t,0,\dots),x^2)$. This is possible unless $\theta=t=0$ and $s\ne0$. In that case, take instead $t_1=1/2$, $t_2=-1/2$, and $B:=B_{A_1,2,0}\oplus B_{A_2,2,-2s}$, which has the required datum and $\dim\im(\mu_B\Delta_B)=0$.

It remains to show that the linear symmetric monoidal functor $D_\theta\:\tS_{s,t}\to\cD_{\theta}$ defined by the Frobenius algebra $B$ is faithful. By rigidity and as any object in $\tS_{s,t}$ is a direct summand of a finite direct sum of objects $[a]$, for $a\ge0$, it suffices to show that $D_\theta$ is faithful on the hom-spaces $\tS_{s,t}(\one,[a])$, for all $a\ge0$. In each case, one summand is of the form $B_j=B_{A_j,d,0}$ with $d\in\{2,3\}$. Let $\pi\:B\tto B_j$ be the projection of the direct sum, then it suffices to show that
$$
\pi^{\o a} D_\theta(-)\: \tS_{s,t}(\one,[a]) \to \cD_\theta(\one, B_j^{\o a}) \cong \cS_{t_j}(\one,([1]^{\oplus d})^{\o a})
$$
is injective. Let $f_{m,k}$ be the connected cobordism of genus $k$ with $0$ upper and $m$ lower boundary circles, for $k=0,1$ and $m\ge1$. Then
$$
f_{m,k} = \Delta^{(m-1)}\phi^k\eta
$$
in $\tS_{s,t}$, so we can compute that under the above map,
$$
f_{m,k} \mapsto
d^k\sum_{i_1+\dots+i_m=(d-1)(k+m-1)}
(\iota_{i_1}\o\dots\o\iota_{i_m})\Delta_A^{(m-1)}\eta_A,
$$
where $0\le i_1,\dots,i_m\le d-1$, $A:=A_j$, and $\iota_0,\dots,\iota_{d-1}:A\to B_j=A^{\oplus d}$ are the summand inclusions. Here $\Delta^{(m-1)}$ and $\Delta_A^{(m-1)}$ denote iterated comultiplications. For each component, the two genus choices give linearly independent vectors of summand labels, and distinct underlying partitions give independent basis diagrams in $\cS_{t_j}$. Thus the distinct cobordisms formed from tensor products of the $f_{m,k}$ and braidings have linearly independent images. They form a basis of $\tS_{s,t}(\one,[a])$, which completes the proof.
\end{proof}

\begin{remark} Note that a similar construction does not work for $\OpCob_{(0,0,\dots),x}$: as the tensor unit $\one$ is always a simple object, the image of the morphism $\tp{1,0,11}$ under any faithful linear symmetric monoidal functor to a tensor category will always have image $\one$. In particular, the dimension of this image is always $1$.
\end{remark}

\appendix

\section{Images of functors} \label{sec:images_of_functors}

Let $F: \cC \rightarrow \cD$ be a functor. We briefly discuss the possible notions of an \emph{image} of $F$. See \cite{baezshul}*{Section 3.1} and \cite{nlabstuff}*{Section 3} for an elaboration of the following ideas.

\begin{definition} \label{definition:2image}
The \emph{faithful image} or \emph{$2$-image} of $F$ is given by the category $\imfaithful( F )$ whose objects are the objects of $\cC$ and morphisms from $A$ to $B$ are given by
\[
\Hom_{\imfaithful}( A, B ) := \Hom_{\cC}( A, B )/ \sim
\]
where $\sim$ is the equivalence relation $f \sim g$ iff $F(f) = F(g)$.
\end{definition}

\begin{definition}
The \emph{full image or $1$-image} of $F$ is given by the category $\imfull( F )$ whose objects are the objects of $\cC$ and morphisms from $A$ to $B$ are given by
\[
\Hom_{\imfull}( A, B ) := \Hom_{\cD}( FA, FB ).
\]
\end{definition}

We have a canonical factorization of the functor $F = F_0 \circ F_1 \circ F_2$ as follows:

\begin{center}
  \begin{tikzpicture}[mylabel/.style={fill=white}]
    \coordinate (r) at (3,0);
    \coordinate (d) at (0,-2);
    
    \node (11) {$\cC$};
    \node (12) at ($(11)+(r)$) {$\cD$};

    \node (21) at ($(11) + (d)$){$\imfaithful(F)$};
    \node (22) at ($(21)+(r)$) {$\imfull(F)$};
    
    \draw[->,thick] (11) to node[above]{$F$} (12);

    \draw[->,thick] (21) to node[above]{$F_1$} (22);

    \draw[->,thick] (11) to node[left]{$F_2$}(21);
    \draw[->,thick] (22) to node[right]{$F_0$}(12);
  \end{tikzpicture}
\end{center}

From the point of view of higher category theory: $F_2$ adds new $2$-morphisms (new equalities of morphisms), $F_1$ adds new $1$-morphisms, and $F_0$ adds new $0$-morphisms (i.e., new objects).
Note that $F_2$ is full and essentially surjective, $F_1$ is essentially surjective and faithful, and $F_0$ is full and faithful.
Unlike the naive version of the image of a functor defined as the smallest subcategory generated by morphisms of the form $F(f)$ for $f$ a morphism in $\cC$, the faithful image and the full image are compatible with the notion of equivalence of categories.
There is also the notion of the \emph{essential image} of a functor in the literature, which may have different objects from the full image but is equivalent to it via $A\mapsto F(A)$.

\section{Splitting fields for Krull--Schmidt categories and semisimplification} \label{sec:KrullSchmidt}

We recall and extend a theory of splitting fields for Krull--Schmidt categories from \cite{FLP}. In particular, we record a version of semisimplification for such categories. Over algebraically closed fields, the splitting field condition is automatically satisfied and our observations specialize to well-known results.

Recall that an additive category is a \emph{Krull--Schmidt category} 
if every object $X$ has a decomposition $X \cong \bigoplus_{i = 1}^n X_i$
with $\End_{\cC}(X_i)$ a local ring for $n \geq 0$, $i = 1, \dots, n$.
A hom-finite $\kk$-linear category is Krull--Schmidt if and only if it is additive and idempotent complete \cite{FLP}*{Lemma~4.1}.

Let $\cC$ be a hom-finite $\kk$-linear Krull--Schmidt category.

\begin{definition}[\cite{FLP}*{Definition~5.5}] The field $\kk$ is called a \emph{splitting field} of $\cC$ if $$\End(X)/\rad(\End(X))\cong\kk$$ for every indecomposable $X\in\cC$.
\end{definition}

Recall from \cite{FLP}*{Section~4.3} that a \emph{filtration} of $\cC$ is an ascending chain of full Krull--Schmidt subcategories of $\cC$
$$
\{0\}=\cC_{-1}\subset \cC_0\subset\cC_1\subset\dots\subset\cC ,
$$
with $\cC = \bigcup_{i \geq 0} \cC_i$ and that given such a filtration of $\cC$, we can define the \emph{associated graded} $\kk$-linear Krull--Schmidt category 
$$
\gr(\cC) := \bigoplus_{i\ge0} \cC_i/\cC_{i-1} ,
$$
where $\cC_i/\cC_{i-1}$ has the same objects as $\cC_i$, but its hom-spaces are the quotients of the hom-spaces in $\cC_i$ by the morphisms that factor through objects in $\cC_{i-1}$.

To determine if $\kk$ is a splitting field of $\cC$ we may pass to the associated graded by the following result:

\begin{lemma} \label{lem:splitting-graded} The field $\kk$ is a splitting field of $\cC$ if and only if it is a splitting field of $\gr(\cC)$.
\end{lemma}

\begin{proof} Consider an indecomposable $X\in\cC_i$ that is not contained in $\cC_{i-1}$, for some $i\ge0$. By \cite{FLP}*{Lemma~4.13, Corollary~4.15}, the object in $\cC_i/\cC_{i-1}\subset\gr(\cC)$ corresponding to $X$ is indecomposable.
As $\End_{\gr(\cC)}(X)$ is a quotient of $\End_\cC(X)$, and as both rings are local, it follows that $\End_{\gr(\cC)}(X)/\rad( \End_{\gr(\cC)}(X) ) \cong \End_\cC(X)/\rad( \End_\cC(X) )$. The claim follows.
\end{proof}

\begin{lemma} \label{lem:splitting-field-from-idempotents} Assume $\cC$ has a filtration $\cC=\bigcup_{i\ge0} \cC_i$ and objects $X_i\in\cC_i$ such that for all $i\ge0$, any indecomposable object in $\cC_i$ is a direct summand of $X_i$ or of an object from $\cC_{i-1}$. Further assume that for all $i\ge0$ and for every primitive idempotent $e$ in $A:=\End_{\cC_i/\cC_{i-1}}(X_i)$, $eAe/\rad(eAe)\cong\kk$. Then $\kk$ is a splitting field of $\cC$.
\end{lemma}

\begin{proof}
    By \Cref{lem:splitting-graded}, it suffices to show that $\kk$ is a splitting field of the associated graded category $\gr(\cC)$ with respect to the chosen filtration. 
    Let $X$ be an indecomposable object in this associated graded category. Then there is an $i\ge0$ such that $X$ is an indecomposable object in $\cC_i/\cC_{i-1}$ and $X$ is isomorphic to a direct summand of $X_i$ in this category. Let $e$ be a primitive idempotent of $A:=\End_{\cC_i/\cC_{i-1}}(X_i)$ corresponding to this direct summand. Then $\End(X)/\rad(\End(X))\cong eAe/\rad(eAe)\cong\kk$.
\end{proof}

\begin{lemma}\label{lem:dominant_full_implies_ess_surjective}
Let $F\:\cE\to\cD$ be a dominant full $\kk$-linear functor between $\kk$-linear Krull--Schmidt categories.
If $X \in \cD$ is indecomposable, then there exists an indecomposable object $Y \in \cE$ such that $F(Y) \cong X$. In particular, $F$ is essentially surjective.
Moreover, if $\kk$ is a splitting field of $\cE$, then $\kk$ is also a splitting field of $\cD$.
\end{lemma}
\begin{proof}
Since $F$ is dominant, there exists a $Z \in \cE$ such that $X$ is a direct summand of $F(Z)$. Since $\cE$ is a Krull--Schmidt category, $Z \cong \bigoplus_{i=1}^n Y_i$ for indecomposable objects $Y_i \in \cE$, $n \geq 0$. Since $\cD$ is a Krull--Schmidt category, $X$ is already a direct summand of $F(Y_i)$ for some $i$.
Set $Y := Y_i$.
As $F$ is full, we have a surjective algebra homomorphism $\End(Y) \rightarrow \End( F(Y) )$.
As $\End(Y)$ is local, it follows that $\End( F(Y) )$ is also local. Thus, $F(Y)$ is indecomposable and we already have $F(Y) \cong X$.
Moreover, the surjective map $\End(Y) \rightarrow \End( F(Y) ) \cong \End( X )$ induces an isomorphism $\End(Y)/\rad( \End(Y) ) \cong \End( X )/\rad( \End(X) )$. Thus, if $\kk$ is a splitting field of $\cE$, then $\kk$ is also a splitting field of $\cD$.
\end{proof}

\begin{definition} \label{def:strongly-semisimple} We call a semisimple $\kk$-linear category \emph{strongly semisimple} if $\End(X)\cong\kk$ for every simple object $X$.
\end{definition}

It follows immediately that if $\kk$ is algebraically closed, then any hom-finite semisimple $\kk$-linear category is strongly semisimple. Note that any strongly semisimple category is in particular hom-finite.

\begin{corollary} \label{lem:quotient-strongly-semisimple} If $\kk$ is a splitting field of $\cC$, $\cD$ is a semisimple $\kk$-linear category, and $F\:\cC\to\cD$ is a dominant full $\kk$-linear functor, then $\cD$ is strongly semisimple.
\end{corollary}

\begin{proof}
The field $\kk$ is a splitting field of $\cD$ by \Cref{lem:dominant_full_implies_ess_surjective}.
\end{proof}

\begin{lemma} \label{lem:tensor-product-semisimple} Assume $\cC,\cD$ are semisimple hom-finite $\kk$-linear categories and $\cC$ is strongly semisimple. Then the tensor product category $\cC\boxtimes\cD$ is semisimple.
\end{lemma}

\begin{proof} By \cite{FLP}*{Theorem 5.11}, $\cC\boxtimes\cD$ is a Krull--Schmidt category given as the additive completion of the naive tensor product category $\cC\times_\kk\cD$, and its indecomposable objects are of the form $X\boxtimes Y$, with $X,Y$ indecomposable in $\cC$ and $\cD$, respectively. Then $\End(X\boxtimes Y)\cong\kk\o_\kk\End(Y)$, which is a division algebra, and for pairs of indecomposable objects $X,X'\in \cC$, $Y,Y'\in \cD$, 
$$
(\cC\boxtimes\cD)(X\boxtimes Y,X'\boxtimes Y')\cong\cC(X,X')\o_\kk\cD(Y,Y')
$$
is zero as soon as $X\not\cong X'$ or $Y\not\cong Y'$, as $\cC,\cD$ are semisimple.  Hence, the indecomposables $X\boxtimes Y$ as above are simple.
\end{proof}

We will need the following connection between semisimplicity and traces. We first recall some standard notions, e.g., from \cite{EO-semisimplification}.

Let $\cC$ be a $\kk$-linear spherical monoidal category with pivotal structure $\theta\:(-)\to(-)^{**}$ such that $\End_\cC(\one)\cong\kk$. Recall that for any object $X$ the trace of an endomorphism $f$ of an object $X$ in $\cC$ is the scalar in $\kk$ defined by the composition
$$
\tr(f) := ( \one\xrightarrow{\coev} X\o X^*\xrightarrow{f\o X^*} X\o X^*\xrightarrow{\theta_X \o X^*} X^{**}\o X^*\xrightarrow{\ev}\one ) .
$$
Recall that a morphism $f\in\cC(X,Y)$ is called \emph{negligible} if $\tr(gf)=0$ for all $g\in\cC(Y,X)$. The collection of negligible morphisms $\cN_\cC$ is a tensor ideal in $\cC$, and a $\kk$-linear pivotal monoidal quotient category $\cC/\cN_\cC$ can be constructed by forming the quotient by the negligible morphisms for each hom-space. If $\cC$ is hom-finite and pseudo-abelian, then so is $\cC/\cN_\cC$.

A canonical spherical pivotal structure exists for any symmetric rigid category. It is preserved by any symmetric monoidal functor.

\begin{lemma} \label{lem:semisimplification} (a) If $\cC$ admits a $\kk$-linear pivotal monoidal functor to a non-zero abelian $\kk$-linear rigid pivotal monoidal category, then nilpotent endomorphisms have trace $0$ in $\cC$.

(b) Assume $\cC$ is hom-finite and pseudo-abelian, $\kk$ is a splitting field of $\cC$, and nilpotent endomorphisms in $\cC$ have trace $0$. Then $\cC/\cN_\cC$ is strongly semisimple and its simple objects are exactly given by the indecomposable objects of $\cC$ of non-zero dimension.
\end{lemma}

\begin{proof} (a) As a functor as specified preserves traces, it suffices to  show that nilpotent endomorphisms have trace $0$ in abelian $\kk$-linear pivotal monoidal categories. This is well-known and can be proved as in \cite{Bru-tresses}*{Lemme~1.4.3}, for instance: assume $f$ is an endomorphism such that $f^n=0$, for some $n\ge1$, then we can form the image factorization $f=\iota\pi$ and $$
\tr(f)=\tr(\iota\pi)=\tr(\pi\iota)=\tr(f|_{\im(f)})
$$
by the cyclicity of the trace. But $(f|_{\im(f)})^{n-1}=0$, so the statement follows by induction on $n$.

(b) The same proof as in \cite{EO-semisimplification} works here, where our assumption that $\kk$ is a splitting field of $\cC$ replaces their stronger assumption that $\kk$ is algebraically closed: consider morphisms $f\in\cC(X,Y)$ and $g\in\cC(Y,X)$ between indecomposable objects $X,Y$ in $\cC$. Then we can write $gf=\lambda\id_X+n$, where $\lambda\in\kk$ and $n\in\rad(\End(X))$. In particular, $n$ is nilpotent (using hom-finiteness), so $\tr(gf)=\lambda\dim(X)$. Hence $f$ is negligible unless $\dim(X)\neq0$ and $\lambda\neq0$ for some choice of $g$, the latter implying that $f$ is an isomorphism. It follows that the object corresponding to $X$ is a zero object in $\cC/\cN_\cC$ if $\dim(X)=0$, and otherwise its endomorphism ring is $\kk$. It also follows that if $X$ and $Y$ are not isomorphic, then all morphisms between them are negligible, so there are no non-zero morphisms between the images of $X$ and $Y$ in $\cC/\cN_\cC$.
\end{proof}

%%%%%%%%%%%%%%%%%%%%%%%%%%%%%%

\bibliography{bib}
\bibliographystyle{amsrefs}%

\end{document}